\documentclass[12pt]{amsart}

\usepackage{mathtools}
\usepackage{amsmath}
\usepackage{amssymb}
\usepackage{enumitem}
\usepackage[T1]{fontenc}
\usepackage{thmtools}
\usepackage[
    bookmarksopen,
    bookmarksdepth=3,
    hidelinks,
    hypertexnames=false
]{hyperref}
\usepackage[capitalise]{cleveref}

\calclayout

\newcommand{\w}{\omega}
\newcommand{\R}{\mathbb{R}}

\newcommand{\N}{\mathbb{N}}
\newcommand{\Z}{\mathbb{Z}}
\newcommand{\E}{\mathcal{E}}
\newcommand{\X}{\mathfrak{X}}
\newcommand{\I}{\mathcal{I}}
\newcommand{\J}{\mathcal{J}}
\newcommand{\e}{\epsilon}
\renewcommand{\L}{\mathcal{L}}
\renewcommand{\i}{\iota}
\renewcommand{\S}{\mathcal{S}}
\newcommand{\del}[1]{\frac{\partial}{\partial #1}}
\newcommand\norm[1]{\left\Vert#1\right\Vert}
\newcommand\abs[1]{\left\lvert#1\right\rvert}
\newcommand{\deriveby}[2]{\frac{d}{d{#1}}\bigg\lvert_{{#1} = {#2}}}

\DeclareMathOperator{\Id}{Id}
\DeclareMathOperator{\cl}{cl}
\DeclareMathOperator{\supp}{supp}

\DeclareMathOperator{\interior}{int}

\DeclareMathOperator{\SN}{SN}

\DeclareMathOperator{\Skel}{Skel}
\DeclareMathOperator{\Hess}{Hess}
\DeclareMathOperator{\Crit}{Crit}
\DeclareMathOperator{\vectorspan}{span}

\newtheorem{theorem}{Theorem}[section]
\newtheorem{lemma}[theorem]{Lemma}

\newtheorem{corollary}[theorem]{Corollary}
\newtheorem{proposition}[theorem]{Proposition}
\newtheorem{mainTheorem}{Theorem}

\theoremstyle{remark}
\newtheorem{example}[theorem]{Example}
\newtheorem{remark}[theorem]{Remark}

\newtheorem{notation}[theorem]{Notation}

\theoremstyle{definition}
\newtheorem{definition}[theorem]{Definition}

\crefname{subsection}{subsection}{subsections}
\crefname{mainTheorem}{theorem}{theorems}
\crefformat{enumi}{#2\textup{(#1)}#3}

\numberwithin{equation}{section}
\numberwithin{figure}{section}

\usepackage{xcolor}

\usepackage{comment}

\title{Stratified subspaces as Lagrangian skeleta}
\author{Yoav Zimhony}
\address{Tel Aviv University}
\email{yoavzimhony@gmail.com}

\begin{document}

\begin{abstract}
    For a compact conical Lagrangian stratified subspace of a symplectic manifold, we construct an explicit Weinstein domain structure on a neighbourhood of it, whose skeleton is precisely the stratified subspace. Moreover, we prove that such a structure is unique up to skeleton-preserving Liouville embeddings.
\end{abstract}
\maketitle

\tableofcontents 

\section{Introduction}
\subsection{Motivation}

A Liouville domain is a compact exact symplectic manifold with boundary $(W,\w)$ together with a Liouville vector field $Z$, i.e., a vector field such that $\L_Z\w = \w$ and $Z$ points transversally out of the boundary.
For such data, the $1$-form $\i_Z\w$ induces a contact structure on $\partial W$.

Liouville domains provide a convenient setting for analysis of pseudo-holomorphic invariants: exactness prevents nonconstant sphere bubbling and disk bubbling with exact Lagrangian boundary conditions, and the contact structure together with suitable choices of additional data enable maximum principle arguments that control the escape of solutions through the boundary.
An example of such a construction is symplectic cohomology of Liouville domains \cite{viterbo_99}.

For a Liouville domain $(W,\w, Z)$, its skeleton is the subset of points that never escape through the boundary along the positive $Z$-flow (\Cref{definition:skeleton}).  Although the skeleton has zero measure, it can still be quite ``big'' --- there exist Liouville domains whose skeleta have codimension $1$ \cite{mcduff_big_skeleton}.
However, this cannot happen if $(W,\w, Z)$ admits the structure of a Weinstein domain (\Cref{definition:weinstein_domain}), i.e., there exists a sufficiently regular function $h:W\to \R$ that is Lyapunov for $Z$. When $(Z, h)$ is Morse--Smale, the skeleton is an isotropic CW-complex \cite[Section~11.4]{stein_to_weinstein}.

The negative $Z$-flow contracts $W$ into arbitrarily small neighbourhoods of the skeleton, and the complement of the skeleton can be identified with the negative symplectization of the contact boundary. Therefore, one may think of $(W,\w, Z)$ as a symplectic thickening of (a small neighbourhood of) the skeleton.

A motivating example is the following. Let $L$ be a closed manifold, and $D^*L \subset T^*L$ be the cotangent disk bundle of $L$ endowed with the canonical symplectic form $\w_{\text{can}}$ and Euler vector field $\E$, which is $\w_{\text{can}}$-dual to the canonical Liouville $1$-form. This data is Weinstein (in the sense of \Cref{definition:weinstein_domain}), and the smooth geometry of $L$ captures the Liouville geometry of $D^*L$ in the following sense:
\begin{enumerate}[label={(D\arabic*)}]
    \item \label{property:skeleton_of_D_star} The skeleton of $(D^*L, \w_{\text{can}}, \E)$ is the $0$-section $L$.
    \item\label{property:skeleton_exact} $L$ is exact with respect to the canonical Liouville $1$-form $\i_{\E}\w_{\text{can}}$.
    \item\label{property:symplectic_embedding} For any symplectic manifold $(M ,\w)$, the existence of a Lagrangian embedding $L\hookrightarrow M$ is equivalent to the existence of a symplectic embedding of some neighbourhood of $L$ in $D^*L$ into $(M, \w)$.
    \item\label{property:Liouville_embedding_of_D_star} For any Liouville domain $(W, \w, Z)$, the existence of an embedding $L\hookrightarrow W$ such that $\i_Z\w\Big\lvert_{TL}$ is exact is equivalent to the existence of a \emph{Liouville embedding} (\Cref{definition:Liouvile_embedding}) $\phi:\left(D^*L, \w_{\text{can}}, \E\right) \hookrightarrow (W, \w, Z)$.
    \item \label{property:uniqueness_of_D_star} Every Weinstein structure $(D^*L, \w_{\text{can}}, Z)$ with skeleton $L$ is Weinstein homotopic to  $(D^*L, \w_{\text{can}}, \E)$ \cite[Theorem~3.27(ii)]{alvarez2020positive}. In particular, the contact structure on $\partial D^*L$ induced by $Z$ is isomorphic to the one induced by $\E$.
\end{enumerate}

The following question is natural (\cite[Problem~1.3]{weinstein_revisited}, \cite[Question~(3)]{Shendes_answer_mathoverflow}): find conditions under which a \emph{singular} Lagrangian subspace $A$ of a symplectic manifold admits a Weinstein structure on a neighbourhood of it, with properties analogous to \ref{property:skeleton_of_D_star}--\ref{property:uniqueness_of_D_star}, relating its Liouville geometry to the geometry of $A$. 
The existence of such a Weinstein structure on a neighbourhood of $A$ is known in some special cases, for example: when $A$ is a Lagrangian Whitney sphere with a positive self-intersection \cite{Lagrangians_near_Whitney_sphere}, a Lagrangian pinwheel with attached Lagrangian spheres \cite{semi_local_brendel}, a mutation configuration \cite{PASCALEFF2020106850}, or a chain of transversally intersecting Lagrangian spheres \cite{Double_bubble_plumbings}.

\subsection{Results}
In this paper we work with a broad class of singular Lagrangian subspaces, namely \emph{conical Lagrangian stratified subspaces} (\Cref{definition:conical_lagrangian}), which includes all previously mentioned singular Lagrangians.
For subspaces in this class, we construct explicit Weinstein structures near them, with properties analogous to \ref{property:skeleton_of_D_star}--\ref{property:Liouville_embedding_of_D_star}. It turns out that in our setting \ref{property:skeleton_exact}--\ref{property:Liouville_embedding_of_D_star} follow from \ref{property:skeleton_of_D_star}, which we establish in the following theorem:

\begin{mainTheorem}\label{thm:liouville_around_stratified}
    Let $(M,\w)$ be a symplectic manifold and let $(A, \S)$ be a compact conical Lagrangian stratified subspace of it.
    Then there exist a neighbourhood $W$ of $A$ in $M$ with a smooth boundary, a vector field $Z \in \X(W)$, and a function $h:W \to \R$, such that $(W, \w, Z, h)$ is a Weinstein domain and $A$ is its Lagrangian skeleton.
\end{mainTheorem}

Property \ref{property:skeleton_of_D_star} is part of the statement of \Cref{thm:liouville_around_stratified}; an analog of property \ref{property:skeleton_exact} follows from \ref{property:skeleton_of_D_star} and  \Cref{remark:Liouvile_domain_skeleton_is_exact}; analogs of \ref{property:symplectic_embedding} and \ref{property:Liouville_embedding_of_D_star} follow from \ref{property:skeleton_of_D_star}, \cite[Theorem~A]{karshon2025weinstein}, and \Cref{proposition:exact_skeleton_liouville_embedding}, where a (stratified) embedding is assumed to respect the restrictions of the symplectic forms at the singular parts, in the sense of \cite{karshon2025weinstein}.

We do not know whether our construction satisfies an analog of property \ref{property:uniqueness_of_D_star}, i.e., that for $(A, \S)$ and $(W, \w, Z, h)$ as in \Cref{thm:liouville_around_stratified}, every other Weinstein structure $(W', \w, Z', h')$ with the same skeleton $A$ is Weinstein homotopic to $(W, \w, Z, h)$. 
We do not even know if $(W', \w, Z')$ is \emph{Liouville isomorphic} to $(W, \w, Z)$, in the sense of \cite[Section~2(a)]{biased_view_of_symplectic_cohomology}; see \Cref{remark:no_liouville_isomorphism}. 

The following theorem is a weaker ``uniqueness'' result, which holds for a larger class of isotropic stratified subspaces:

\begin{mainTheorem}\label{thm:liouville_uniqueness}
    Let $(M,\w)$ be a symplectic manifold and let $(A, \S)$ be an isotropic Whitney~(B) stratified subspace of it. Let $W$ be a neighbourhood of $A$ and let $Z_1, Z_2\in \X\left(W\right)$ be vector fields whose local flows preserve $A$ and which satisfy $\L_{Z_1}\w = \L_{Z_2}\w = \w$. 
    Then there exists an open neighbourhood of $A$ in $W$ in which $\i_{Z_1 - Z_2}\w$ is exact. 
    Moreover, the primitive can be chosen such that it vanishes on $A$.
\end{mainTheorem}

In particular, given two Liouville domains and a suitable identification between their conical Lagrangian skeleta, there exist skeleton-preserving Liouville embeddings in both directions; see \Cref{theorem:skeleton_preserving_embeding_equivalence} for the precise statement.
These embeddings induce bijections between the Hamiltonian isotopy classes of closed exact Lagrangians in the interiors (\Cref{proposition:skel_equiv_same_exact_lag}), and moreover, quasi-equivalences between the Fukaya categories consisting of Lagrangian branes supported on compact exact Lagrangian submanifolds of the interiors (\Cref{remark:fukaya_category_quasi_equivalence}).

\subsection{Outline}
In \Cref{section:liouvile_weinstein_domains} we define Liouville and Weinstein domains and establish technical results on collar neighbourhoods of their boundaries.
In \Cref{section:weighted_euler_like_vector_fields} we give an overview of graded bundles, weightings of order $2$ along submanifolds, and weighted Euler-like vector fields.
In \Cref{section:isotropic_weighting} we specialize to the isotropic weighting along an isotropic submanifold and Euler-like vector fields adapted to the symplectic form.
In \Cref{section:Lagrangian_stratified_subspaces} we define conical Lagrangian stratified subspaces and use their geometry to construct such vector fields tangent to the strata.
In \Cref{section:inductive_construction} we prove \Cref{thm:liouville_around_stratified}, by ascending recursion on the dimension of strata.
In \Cref{section:uniqueness_around_skeleta} we prove \Cref{thm:liouville_uniqueness} and some consequences of it.

\subsection{Acknowledgements}
The author thanks Yael Karshon and Sara B. Tukachinsky for many useful discussions and suggestions, and Rei Henigman for useful comments on the introduction. The author is partly supported by the Milner Foundation and by the Israel Science Foundation grants 2793/21 and 3811/26.

\subsubsection{AI Disclosure}
The proof strategy of \Cref{lemma:whitney_b_zero_on_strata_exactness} was suggested by ChatGPT Astra 6, following a discussion with the author regarding a previous weaker version. The previous version assumed, in addition, that the stratified subspace is a neighbourhood smooth weak  deformation retract, as is the case for conical Lagrangian stratified subspaces. See \Cref{remark:alternate_proof_of_exact_swhitney_b}.
The rest of the arguments are the author's, as is the writing.
The author takes full responsibility for the mathematical content of this paper. 
\section{Liouville and Weinstein domains}\label{section:liouvile_weinstein_domains}
\subsection{Liouville and Weinstein domains}

We use the following notation. For a manifold $M$, writing $M^m$ means that $\dim{M} = m$. For a vector field $X\in \X(M)$, its flow at time $t$ is denoted by $\Phi_X^t$.

\begin{definition}
    Let $(W,\w)$ be a compact symplectic manifold with boundary. A \textbf{Liouville structure on $(W, \w)$} is a vector field $Z$ on $W$, called a \textbf{Liouville vector field}, such that $\L_Z\w = \w$ and $Z$ points transversally out of the boundary.

    A \textbf{Liouville domain} is such data $\left(W, \w, Z\right)$.
\end{definition}

\begin{remark}
    For a Liouville domain $(W,\w, Z)$, the vector field $Z$ is backward-complete, i.e, its flow $\Phi^t_Z: W \to W$ is defined for all $t\leq 0$.
\end{remark}

\begin{definition}
    Let $(W,\w,Z)$ be a Liouville domain. The \textbf{Liouville form} is the $1$-form $\lambda \coloneq \i_Z\w$.
\end{definition}

\begin{remark}
    Let $(W^{2n},\w)$ be a compact symplectic manifold with boundary, let $Z$ be a vector field, and let $\lambda \coloneq \i_Z\w$.
    Then $(W,\w, Z)$ is a Liouville domain if and only if the 1-form $\lambda$ is a primitive of $\w$, it restricts to a contact form on $\partial W$, and the orientation of $\partial W$ given by $\lambda \wedge \w^{n-1}$ agrees with the orientation on $\partial W$ as the boundary of $W$.
\end{remark}

\begin{definition}
    Let $(M, \w)$ be a symplectic manifold. A \textbf{Liouville subdomain of $\mathbf{(M, \w)}$} consists of a compact codimension $0$ submanifold with boundary $W \subset M$ and a vector field $Z\in \X(W)$ such that $(W, \w\Big\lvert_W, Z)$ is a Liouville domain.
\end{definition}

Let $(W^{2n},\w, Z)$ be a Liouville domain.

\begin{definition}\label{definition:skeleton}
    The \textbf{skeleton} of $(W, Z)$ is the compact subset
    \begin{equation*}
        \Skel(W,\w, Z) \coloneq \bigcap_{t > 0}\Phi_Z^{-t}(W)
    \end{equation*}
    of points whose forward $Z$-flow never escapes through $\partial W$.
\end{definition}

There are many definitions of Weinstein structures in the literature; we follow \cite[Section~2]{alvarez2020positive}.

\begin{definition}
    Let $h:W\to \R$ be a smooth function. The function $h$ is \textbf{Lyapunov for $\mathbf{Z}$}, or equivalently, $Z$ is \textbf{gradient-like for $\mathbf{h}$}, if
    \begin{equation}\label{condition:lyapunov}
        dh(Z) \geq \delta\left(\norm{Z}^2 + \norm{dh}^2\right)
    \end{equation}
    for some $\delta > 0$ and some Riemannian metric on $W$.
\end{definition}

\begin{remark}
    If $h:W\to \R$ is Lyapunov for $Z$, then $\Crit(h) = \{ Z = 0\}$ and $dh(Z) > 0$ away from $\Crit(h)$.
\end{remark}

\begin{proposition}\label{proposition:Lyapunov_condition_near_critical_points}
    Let $h:W\to \R$ be a smooth function such that 
    \begin{enumerate}
        \item $dh(Z) > 0$ away from $\Crit(h)$ and
        \item every $p\in \Crit(h)$ admits a neighbourhood in which the Lyapunov condition \eqref{condition:lyapunov} holds.
    \end{enumerate}
    Then $h:W \to \R$ is Lyapunov for $Z$.
\end{proposition}
\begin{proof}
    Follows from compactness of $W$.
\end{proof}

\begin{definition}\label{definition:pre_weinstein}
    A \textbf{pre-Weinstein} domain $(W, \w, Z, h)$ is a Liouville domain $(W, \w, Z)$ and a function $h:W \to \R$ that is Lyapunov for $Z$.
\end{definition}

\begin{definition}
    A pre-Weinstein domain $(W, \w, Z, h)$ is \textbf{Morse--Weinstein} if $h$ is Morse.
\end{definition}

If $(W, \w, Z, h)$ is Morse--Weinstein, then $\Crit(h)$ is discrete. This is too restrictive for our setting, in which the critical sets are submanifolds with boundary. We use the following relaxed definition of a Weinstein domain, which is a minor variation of {\cite[Definition~2.20]{alvarez2020positive}}.

\begin{definition}\label{definition:weinstein_domain}
    A pre-Weinstein domain $(W, \w, Z_0, h_0)$ is \textbf{Weinstein} if there exists a smooth homotopy ${\left(W,\w, Z_t, h_t\right)}_{t\in [0,1]}$ of pre-Weinstein domains, supported away from $\partial W$, such that $\left(W,\w, Z_t, h_t\right)$ is Morse-Weinstein for $t\in (0,1]$.

    Such a homotopy ${\left(W,\w, Z_t, h_t\right)}_{t\in [0,1]}$ is a \textbf{Weinstein domain homotopy of} $\left(W, \w, Z_0, h_0\right)$.
\end{definition}

\subsection{Adjusted functions}

Let $W$ be a compact manifold with boundary and let $Z\in \X(W)$ be a vector field that is outward transverse to the boundary.

\begin{lemma}\label{lemma:induced_collar_neighbourhood_by_Z}
    There exist $\delta>0$, a neighbourhood $U$ of $\partial W$ in $W$, and a diffeomorphism
    \begin{equation*}
        U \simeq \partial W \times (-\delta, 0]
    \end{equation*}
    identifying $\partial W$ with $\partial W \times \{0\}$ and $\del{t}$ with $Z$.
\end{lemma}
\begin{proof}
    Using compactness and the map
    \begin{equation*}
        \partial W \times (-\delta, 0] \ni (p, t) \mapsto \Phi^t_{Z}(p).
    \end{equation*}
\end{proof}

\begin{definition}
    A neighbourhood $U$ of $\partial W$ in $W$ satisfying
    \begin{equation*}
        U \simeq \partial W \times (-\delta, 0]
    \end{equation*}
    as in \Cref{lemma:induced_collar_neighbourhood_by_Z} is a \textbf{collar neighbourhood of $\mathbf{\partial W}$ induced by $\mathbf{Z}$}.
\end{definition}

\begin{lemma}\label{lemma:patching_functions_near_the_boundary}
    Let
    \begin{equation*}
        U \simeq \partial W \times (-\delta, 0]
    \end{equation*}
    be a collar neighbourhood of $\partial W$ induced by $Z$.
    Let
    \begin{equation*}
        h_{W, t}:W \to \R, \quad t\in [0,1]
    \end{equation*}
    be a smooth family such that, for each $t\in [0,1]$, we have $dh_{W,t}(Z) >0$ on $U$. Let $h_U:U \to \R$ be a smooth function that is bounded from below and has $dh_U(Z) > 0$.
    Then there exists a smooth family
    \begin{equation*}
        \widetilde{h}_t:W \to \R
    \end{equation*}
    such that the following holds.
    \begin{enumerate}
        \item There exists $c \in \R$ such that, for each $t\in [0,1]$, the function $\widetilde{h}_t$ agrees with $h_{W,t} - c$ on $W \setminus U$.
        \item There exists a smaller collar neighbourhood $V$ of $\partial W$ in $U$ such that, for each ${t\in [0,1]}$, the function $\widetilde{h}_t$ agrees with $h_U$ on $V$.
        \item For each $t\in [0,1]$, we have $d\widetilde{h}_t(Z) > 0$ on $U$.
        \item For each $t\in [0,1]$, we have $\widetilde{h}_t < \max_{\partial W} h_U$ on $W \setminus\partial W$.
    \end{enumerate}
\end{lemma}
\begin{proof}
    Let $\varphi:\R \to [0,1]$ be a smooth monotone bump function that is identically $0$ on $(-\infty, -2\delta / 3]$ and identically $1$ on $[-\delta /3, \infty)$. Since $h_U$ is bounded from below and $W\times [0,1]$ is compact, there exists $c>0$ with
    \begin{equation*}
        h_{W,t} - c < \inf_U h_U
    \end{equation*}
    for each $t\in [0,1]$ on $W$. In particular, $h_U + c - h_{W,t} > 0$ on $U$.
    For each $t\in [0,1]$, define $\widetilde{h}_t:U \simeq \partial W \times (-\delta, 0] \to \R$ by
    \begin{equation*}
        \widetilde{h}_t(p, s) = \left(1 - \varphi(s)\right)\left(h_{W,t}(p,s) - c \right) + \varphi(s)h_U(p,s).
    \end{equation*}

    Then $\widetilde{h}_t$ is a smooth family of functions that satisfies the following properties.
    \begin{enumerate}
        \item It agrees with $h_{W,t} - c$ on $\partial W \times (-\delta , -2\delta /3]$, and can therefore be smoothly extended to $W$ by setting it to $h_{W,t} - c$ on $W \setminus U$.
        \item It agrees with $h_U$ on $\partial W \times (-\delta /3, 0]$.
        \item It has
        \begin{multline*}
            d\widetilde{h}_t\left(Z(p,s)\right) \\
            = \underbrace{\left(1 - \varphi(s)\right)dh_{W,t}\left(Z(p,s)\right) + \varphi(s)dh_U \left(Z(p,s)\right)}_{>0} + \underbrace{\dot{\varphi}(s)}_{\geq 0}\underbrace{\left(h_U + c - h_{W,t}\right)(p,s)}_{> 0} > 0.
        \end{multline*}
        \item On $W\setminus U$, we have $\widetilde{h}_t = h_{W,t}-c < \inf_U h_U \leq \max_{\partial W}h_U$. On $U\setminus\partial W$, the required inequality follows from $dh_U(Z)>0$.
    \end{enumerate}
\end{proof}

\begin{lemma}\label{lemma:changing_weinstein_function_near_bdry}
    Let $\left(W, \w, Z, h\right)$ be a Weinstein domain, $U$ a collar neighbourhood of $\partial W$ induced by $Z$, and $h_U:U \to \R$ a smooth function that is bounded from below and has $dh_U(Z) > 0$. Then there exists ${\widetilde{h}:W \to \R}$ such that $(W, \w, Z, \widetilde{h})$ is a Weinstein domain, $\widetilde{h} = h_U$ on a smaller collar neighbourhood of $\partial W$, and $\widetilde{h} < \max_{\partial W}\widetilde{h}$ on $W\setminus \partial W$.
\end{lemma}
\begin{proof}
    Let ${\left\{Z_t, h_t\right\}}_{t \in [0,1]}$ be a Weinstein domain homotopy of $(W, \w, Z, h)$. Since it is supported away from $\partial W$, we may shrink $U$ such that $Z_t = Z_0$ and $h_t = h_0$ on $U$. Applying \Cref{lemma:patching_functions_near_the_boundary} yields a smooth family
    \begin{equation*}
        \widetilde{h}_t: W \to \R, \quad t\in [0,1]
    \end{equation*}
    which is a Weinstein domain homotopy of $(W, \w, Z_0, \widetilde{h}_0)$. Indeed, since $\widetilde{h}_t$ agrees with $h_{t} -c$ away from $U$ and, for $t\in (0,1]$, the function $h_t$ is Morse, the function $\widetilde{h}_t$ is Morse. By $d\widetilde{h}_t (Z_t) = d\widetilde{h}_t(Z_0) > 0$ on $U$ and \Cref{proposition:Lyapunov_condition_near_critical_points}, the function $\widetilde{h}_t$ is Lyapunov for $Z_t$.
    Finally, set $\widetilde{h} = \widetilde{h}_0$. Then, by construction, $\widetilde{h} = h_U$ on a smaller collar neighbourhood of $\partial W$ and $\widetilde{h} < \max_{\partial W}\widetilde{h}$ on $W\setminus \partial W$.
\end{proof}

\begin{definition}
    A smooth function $h:W \to \R$ is \textbf{adjusted to $\mathbf{(W, Z)}$} if
    \begin{enumerate}
        \item $\partial W = h^{-1}\left(\max_W h\right)$ and
        \item $\L_Zh = 1$ on a neighbourhood of $\partial W$.
    \end{enumerate}
\end{definition}

\begin{lemma}\label{lemma:adjusting_weinstein_domains}
    Let $\left(W, \w, Z, h\right)$ be a Weinstein domain. Then there exists ${\widetilde{h}:W \to \R}$ such that $(W, \w, Z, \widetilde{h})$ is a Weinstein domain and $\widetilde{h}$ is adjusted to $\left(W, Z\right)$.
\end{lemma}
\begin{proof}
    Let
    \begin{equation*}
        U \simeq \partial W \times (-\delta, 0]
    \end{equation*}
    be a collar neighbourhood of $\partial W$ induced by $Z$, and $h_U:U \to \R$ be the projection to the second factor. Applying \Cref{lemma:changing_weinstein_function_near_bdry} yields the required $\widetilde{h}:W \to \R$.

\end{proof}

\begin{lemma}\label{lemma:existence_of_normal_form_near_contact_bdry}
    Let $h:W \to \R$ be a smooth function that is adjusted for $(W, Z)$.
    Let
    \begin{equation*}
        U \simeq \partial W \times (-\delta, 0]
    \end{equation*}
    be a collar neighbourhood of $\partial W$ induced by $Z$. Write ${b\coloneq \max_W h}$ and let
    \begin{equation*}
        \rho:\partial W \times (-\delta, 0] \to (-\delta, 0]
    \end{equation*}
    be the projection to the second factor.
    Then, in a smaller collar neighbourhood, $h = \rho + b$. In particular, for small enough $\delta>0$, we have
    \begin{equation*}
        h^{-1}\left( (b-\delta, b]\right) \simeq \partial W \times (b-\delta, b].
    \end{equation*}
\end{lemma}
\begin{proof}
    Both $h$ and $\rho$ are constant on $\partial W$ and satisfy $dh(Z) = 1$ and $d\rho (Z) = 1$ near $\partial W$. The existence of such $\delta > 0$ follows from compactness.
\end{proof}

\begin{definition}
    Let $h:W \to \R$ be a smooth function that is adjusted for $(W, Z)$. The \textbf{collar neighbourhood of $\mathbf{\partial W}$ induced by $\mathbf{(Z, h)}$} is the diffeomorphism
    \begin{equation*}
        h^{-1}\left( (b-\delta, b]\right) \simeq \partial W \times (b-\delta, b]
    \end{equation*}
    from \Cref{lemma:existence_of_normal_form_near_contact_bdry}, where $b=\max_W h$ and $\delta >0$ is small enough.
\end{definition}
 
\section{Weighted Euler-like vector fields}\label{section:weighted_euler_like_vector_fields}
In this section we define and discuss weightings of order two along submanifolds, which will be used in \Cref{section:isotropic_weighting} for isotropic submanifolds of symplectic manifolds. Our approach is equivalent to \cite[Section~5]{MEINRENKEN2021224}, see also \cite{LOIZIDES2023109072} for weightings of arbitrary order. We begin by discussing graded bundles in the sense of Grabowski--Rotkiewicz. \cite{graded_bundles}.

\subsection{Graded bundles}

\begin{definition}[{\cite{graded_bundles}}]
    A \textbf{graded bundle} is a connected manifold $P$ and a smooth action
    \begin{equation*}
        \kappa:\R_{\geq 0} \times P \to P
    \end{equation*}
    of the multiplicative monoid $(\R_{\geq 0}, \cdot)$.

    A \textbf{graded bundle morphism} $\left(P_0, \kappa_0\right) \to \left(P_1, \kappa_1\right)$ is a smooth map $\Psi:P_0 \to P_1$ with
    \begin{equation*}
        \Psi\circ \kappa_0^t = \kappa_1^t \circ \Psi.
    \end{equation*}
    A \textbf{graded bundle isomorphism} is a graded bundle morphism such that $\Psi$ is a diffeomorphism.
\end{definition}

\begin{example}\label{example:graded_vector_bundle}
    Let $V_{[-1]}, \ldots, V_{[-r]} \to N$ be vector bundles over $N$ (allowing the zero vector bundle) and let
    \begin{equation*}
        P_{\text{lin}} = V_{[-1]} \times_N \cdots \times_N V_{[-r]}
    \end{equation*}
    be their fibered product over $N$. Define $\kappa_{\text{lin}}:\R_{\geq 0} \times P_{\text{lin}} \to P_{\text{lin}}$ by the weighted scalar multiplication
    \begin{equation}\label{equation:linearized_homothety}
        \kappa_{\text{lin}}\left(t, \left(v_1, v_2, \ldots, v_r\right)\right) = \left(tv_1, t^2v_2, \ldots, t^rv_r\right).
    \end{equation}
    Then $(P_{\text{lin}}, \kappa_{\text{lin}})$ is a graded bundle.
\end{example}

Let $(P,\kappa)$ be a graded bundle. Write $\kappa^t \coloneq \kappa(t, \cdot)$.

\begin{theorem}[{\cite[Theorems~4.1--4.2]{graded_bundles}; \cite[Proposition~2.8 and Remark~2.9]{BRUCE201671}}]
    The subset $N\coloneq \kappa^0(P)$ is a submanifold, and $P \to N$ is a smooth fiber bundle. Moreover, there exist $V_{[-1]}, \ldots, V_{[-r]}$ such that $\left(P, \kappa\right)$ is (non-canonically) isomorphic to $\left(V_{[-1]} \times_N \cdots \times_N V_{[-r]}, \kappa_{\text{lin}}\right)$ from \Cref{example:graded_vector_bundle}.
\end{theorem}
\begin{definition}
    Such an isomorphism
    \begin{equation*}
        \left(P, \kappa\right) \simeq \left(V_{[-1]} \times_N \cdots \times_N V_{[-r]}, \kappa_{\text{lin}}\right)
    \end{equation*}
    is a \textbf{linearization of $\mathbf{(P,\kappa)}$}. We say $P$ is of \textbf{order} $r$. Since we allow $V_{[-i]} = \{0\}$, if $P$ has order $r$ then it has order $s$ for all $s \geq r$.
    If $V_{[-i]}=\{0\}$ for $i\neq s$, then $P$ is of \textbf{pure order $\mathbf{s}$}.
\end{definition}

\begin{remark}[{\cite[Remark~2.7]{BRUCE201671}}]
    While the vector bundles $V_{[-i]}$ are determined by $(P, \kappa)$, the isomorphism $\left(P, \kappa\right) \simeq \left(V_{[-1]} \times_N \cdots \times_N V_{[-r]}, \kappa_{\text{lin}}\right)$ is not unique.
\end{remark}

\begin{proposition}[{\cite{graded_bundles}}]
    There exists a complete vector field ${\E_P\in \X(P)}$, called the \textbf{Euler vector field}, with
    \begin{equation*}
        \Phi_{\E_P}^t(p) = \kappa^{\exp(t)}(p).
    \end{equation*}
    In particular, $\Phi_{\E_P}^{\log(t)}:P \to P$ can be smoothly extended to $t=0$.

    If $\left(P, \kappa\right) \simeq \left(V_{[-1]} \times_N \cdots \times_N V_{[-r]}, \kappa_{\text{lin}}\right)$ is a linearization of $(P,\kappa)$, then $\E_P$ is tangent to each $V_{[-i]}$ and restricts to $i\cdot \E_{V_{[-i]}}$, where $\E_{V_{[-i]}}$ is the Euler vector field of the vector bundle $V_{[-i]}$.
\end{proposition}

\begin{definition}
    A smooth function $f:P \to \R$ is $i$-homogeneous if $\L_{\E_P}f = i\cdot f$. Equivalently,
    \begin{equation*}
        {\left(\kappa^t\right)}^*f = t^i f.
    \end{equation*}
\end{definition}

\subsection{Weightings along submanifolds}\label{subsection:weightings_along_submanifolds}

Let $M^m$ be a manifold and $N^n \subset M$ a closed submanifold. Denote by $i_N:N \to M$ the inclusion map.

\begin{definition}[{\cite[Section~5.1]{MEINRENKEN2021224}}]\label{definition:weighting_along_N}
    A \textbf{weighting} (of order two) \textbf{along $\mathbf{N}$} is a subbundle over $N$
    \begin{equation*}
        F \subset TM\Big\lvert_N \quad \text{with } TN \subset F.
    \end{equation*}

    Denote by $\mathbf{C^\infty_M}$ the sheaf of smooth functions on $M$, and by $\mathbf{\I_N}$ the sheaf of ideals consisting of functions vanishing on $N$. Let $\mathbf{\J_F} \subset \I_N$ be the sheaf of ideals consisting of functions $g$ vanishing on $N$ such that $dg\big\lvert_F = 0$.

    The \textbf{filtration induced by the weighting $\mathbf{F}$} is the filtration
    \begin{equation*}
        C^\infty_M = C^\infty_{M,(0)} \supset C^\infty_{M,(1)} \supset \cdots,
    \end{equation*}
    of the sheaf of algebras $C^\infty_M$ by the sheaves $C^\infty_{M,(i)}$ defined as follows.
    \begin{itemize}
        \item $C^\infty_{M,(1)} \coloneq \I_N$;
        \item $C^\infty_{M,(2)} \coloneq \J_F$;
        \item for $i\in \N$, the sheaf $C^\infty_{M,(2i)}$ is generated by ${\left(\J_F\right)}^i$;
        \item for $i\in \N$, the sheaf $C^\infty_{M,(2i+1)}$ is generated by $\I_N\cdot{\left(\J_F\right)}^i$.
    \end{itemize}
\end{definition}

\begin{remark}[{\cite[Remark~5.2]{MEINRENKEN2021224}\label{remark:weighted_coordinates}}]
    Let $M,N,F$ be as in \Cref{definition:weighting_along_N} and let $p\in N$.
    There exist an open neighbourhood $U$ of $p$ and local coordinates
    \begin{equation*}
        (x, y, z) = \left(x_1, \ldots, x_n,y_1, \ldots, y_l, z_1, \ldots, z_{m - n - l}\right)
    \end{equation*}
    around $p$ such that
    \begin{equation*}
        N\cap U = \{y=0\} \cap \{z=0\}
    \end{equation*}
    and
    \begin{equation*}
        F\cap TU = \left(TM\Big\lvert_{N\cap U}\right) \cap \{ dz = 0\}.
    \end{equation*}

    In these coordinates,
    \begin{equation*}
        \I_N = \left<{\{y_i\}}_{i \leq l}, {\{z_i\}}_{i\leq m - n - l}\right>
    \end{equation*}
    and
    \begin{equation*}
        \J_F = \left<{\{y_iy_j\}}_{i,j \leq l}, {\{z_i\}}_{i\leq m - n - l}\right>,
    \end{equation*}
    where $\left< A \right>$ denotes the ideal generated by a set $A$.

    The $x$ coordinates have filtration degree $0$, the $y$ coordinates have filtration degree $1$, and the $z$ coordinates have filtration degree $2$.
\end{remark}

\begin{definition}
    The coordinates $(x,y,z)$ from \Cref{remark:weighted_coordinates} are \textbf{weighted coordinates around $\mathbf{p}$} for the weighting $F$ along $N$.
\end{definition}

\begin{definition}\label{definition:filtration_of_forms_and_vector_fields}
    Let $\mathbf{\Omega_M}$ be the sheaf of differential forms (of mixed degree), $\mathbf{\Omega^k_M} \subset \Omega_M$ the subsheaf of $k$-forms, and $\mathbf{\X_M}$ the sheaf of vector fields. As in \cite[Section~5.3]{MEINRENKEN2021224}, the filtration on $C^\infty_M$ extends to a filtration
    \begin{equation*}
        \Omega_M = \Omega_{M,(0)} \supset \Omega_{M,(1)} \supset \cdots
    \end{equation*}
    defined as follows. The sheaf $\Omega^k_{M,(j)}$ is locally generated by
    \begin{equation*}
        f_0 df_1 \wedge \ldots \wedge df_k
    \end{equation*}
    where $f_i \in C^\infty_{M,(w_i)}$ for $0 \leq i \leq k$ and $w_0 + w_1 + \ldots + w_k \geq j$.

    There is also a filtration on the sheaf of vector fields
    \begin{equation*}
        \X_M = \X_{M,(-2)} \supset \X_{M,(-1)} \supset \X_{M,(0)} \supset \X_{M,(1)} \supset \cdots,
    \end{equation*}
    where $X\in \X_{M,(j)}$ if $\L_X\left(C^\infty_{M,(i)}\right) \subset C^\infty_{M,(i+ j)}$ for every $i\geq 0$. Here we set $C^\infty_{M,(q)} = C^\infty_{M,(0)}$ for $q\leq 0$.
\end{definition}

\begin{lemma}\label{lemma:forms_and_vector_field_filtration_desc}
    For a differential form $\alpha \in \Omega_M$,
    \begin{enumerate}
        \item $\alpha \in \Omega_{M, (1)}$ if and only if $i_N^*\alpha = 0$;
        \item $\alpha \in \Omega_{M, (2)}$ if and only if $i_N^*\alpha = 0$ and, for every $X\in \X_M$ with $X\Big\lvert_N \in \Gamma(F)$, we have $i_N^*\i_X\alpha = 0$ and $i_N^*\i_Xd\alpha = 0$.
    \end{enumerate}

    For a vector field $X\in \X_M$,
    \begin{enumerate}
        \setcounter{enumi}{2}
        \item $X \in \X_{M, (-1)}$ if and only if $X\Big\lvert_N \in \Gamma(F)$;
        \item $X \in \X_{M, (0)}$ if and only if it is tangent to $N$ and the differential of its flow along $N$ preserves $F$.
    \end{enumerate}
\end{lemma}
\begin{proof}
    Direct calculation in weighted coordinates.
\end{proof}

\begin{remark}
    In the weighted coordinates from \Cref{remark:weighted_coordinates}, the vector fields $\del{x_i}$ have filtration degree $0$, the vector fields $\del{y_i}$ have filtration degrees $-1$, and the vector fields $\del{z_i}$ have filtration degrees $-2$.
\end{remark}

\begin{proposition}\label{proposition:cartan_calculus_and_filtrations}
    These filtrations are compatible with the operations from Cartan's calculus:
    \begin{enumerate}
        \item $d\left(\Omega^k_{M,(j)}\right) \subset \Omega^{k+1}_{M,(j)}$.
        \item $\Omega_{M,(i)} \wedge \Omega_{M,(j)} \subset \Omega_{M,(i+j)}$.
        \item\label{property:L_preserves_filtrations} For $X\in \X_{M, (i)}$ we have $\L_X\left(\Omega_{M,(j)}\right) \subset \Omega_{M,(i+j)}$.
        \item For $X\in \X_{M, (i)}$ we have $\i_X\left(\Omega_{M,(j)}\right) \subset \Omega_{M,(i+j)}$.
        \item $[\X_{M, (i)}, \X_{M, (j)}] \subset \X_{M, (i+j)}$.
        \item $C^\infty_{M,(i)}\cdot \Omega_{M,(j)} \subset \Omega_{M,(i + j)}$ and $C^\infty_{M,(i)}\cdot \X_{M,(j)} \subset \X_{M,(i+j)}$.
    \end{enumerate}
\end{proposition}
\begin{proof}
    Follows from \Cref{definition:filtration_of_forms_and_vector_fields}.
\end{proof}

\subsection{Euler-like vector fields}
Let $N^n \subset M^m$ and let $F \subset TM\Big\lvert_N$ be a weighting of order two along $N$,with $\text{rank}{F} = n + l$.

\begin{definition}\label{definition:euler_like}
    A vector field $\E \in \X_M$, defined on a neighbourhood of $N$, is \textbf{Euler-like} for the weighting $F$ along $N$ if for all $k\in \Z_{\geq 0}$ and $f\in C^\infty_{M,(k)}$ we have
    \begin{equation}\label{condition:euler_like_condition}
        \L_{\E} f - kf \in C^\infty_{M,(k+1)}.
    \end{equation}
\end{definition}

\begin{remark}
    Since the filtration is generated by $C^\infty_{M,(0)},C^\infty_{M,(1)}$, and $C^\infty_{M,(2)}$, it is enough to check condition~\eqref{condition:euler_like_condition} for $k=0,1,2$.
\end{remark}

\begin{remark}
    There is an equivalent definition of Euler-like vector fields using \emph{weighted approximations}, see \cite[Section~5.4]{MEINRENKEN2021224}.
\end{remark}

\begin{lemma}\label{lemma:euler_plus_some_of_weight_1}
    Let $\E \in \X_M$ be an Euler-like vector field for the weighting $F$ along $N$ and let $X_{\geq 1} \in \X_{M, (1)}$. Then $\E + X_{\geq 1}$ is also Euler-like for the weighting $F$ along $N$.

    Moreover, if $\E_0$ and $\E_1$ are Euler-like vector fields for the weighting $F$ along $N$, then $\E_0 - \E_1 \in \X_{M, (1)}$.
\end{lemma}
\begin{proof}
    Let $f\in C^\infty_{M,(k)}$. By assumption, $\L_{\E}f - kf \in C^\infty_{M,(k+1)}$. By \Cref{proposition:cartan_calculus_and_filtrations}\eqref{property:L_preserves_filtrations}, we have $\L_{X_{\geq 1}}f \in C^\infty_{M,(k+1)}$. Therefore, $\L_{\E + X_{\geq 1}}f - kf = \L_{\E}f - kf + \L_{X_{\geq 1}}f \in C^\infty_{M,(k+1)}$.

    Let $\E_0$ and $\E_1$ be Euler-like vector fields for the weighting $F$ along $N$ and let $f\in C^\infty_{M,(k)}$. Then
    \begin{equation*}
        \L_{\E_0 - \E_1}f = \underbrace{\L_{\E_0}f - kf}_{\in C^\infty_{M,(k+1)}} - \underbrace{\left(\L_{\E_1}f - kf\right)}_{\in C^\infty_{M,(k+1)}}.
    \end{equation*}
    Since this holds for all $f\in C^\infty_{M,(k)}$, we have $\E_0 - \E_1 \in \X_{M, (1)}$.
\end{proof}

\begin{corollary}\label{corollary:weighted_euler_like_in_coordinates}
    Given weighted coordinates $(x,y,z)$ as in \Cref{remark:weighted_coordinates}, a vector field $\E$ is Euler-like for the weighting $F$ along $N$ if and only if
    \begin{equation*}
        \E = \sum_{i = 1}^l y_i\del{y_i} + \sum_{i=1}^{m-n-l} 2z_i \del{z_i} + X_{\geq 1},
        \quad \text{ with } X_{\geq 1} \in \X_{M, (1)}.
    \end{equation*}
\end{corollary}

\begin{lemma}[Convex combinations of Euler-like vector fields]\label{lemma:convexity_of_euler_like}
    Let
    \begin{enumerate}
        \item $U$ be a neighbourhood of $N$;
        \item ${\{U_i\}}_{i\in I}$ be an open cover of $U$;
        \item $\E_i\in \X(U_i)$ be Euler-like vector fields for the weighting $F\Big\lvert_{U_i \cap N}$ along $U_i \cap N$;
        \item ${\{\varphi_i\}}_{i\in I}$ be a partition of unity in $U$, such that $\varphi_i$ is supported in $U_i$.
    \end{enumerate}
    Then
    \begin{equation*}
        \sum_{i\in I}\varphi_i \E_i \in \X(U)
    \end{equation*}
    is Euler-like for the weighting $F$ along $N$.
\end{lemma}
\begin{proof}
    Condition \eqref{condition:euler_like_condition} from \Cref{definition:euler_like} is preserved under convex combinations.
\end{proof}

Let $\E_M \in \X_M$ be an Euler-like vector field for the weighting $F$ along $N$.
The following \Cref{theorem:euler_like_graded_bundle_nbhd} is the main reason Euler-like vector fields are useful in our setting.

\begin{definition}
    Let $\left(P, \kappa\right)$ be a graded bundle. A neighbourhood $U\subset P$ of $\kappa^0(P)$ is \textbf{star-shaped} if it is invariant under $\kappa^t$ for all $t\in [0,1]$.
\end{definition}

\begin{theorem}[{\cite[Theorem~5.10]{MEINRENKEN2021224}\label{theorem:euler_like_graded_bundle_nbhd}}]
    There exist an open neighbourhood $U$ of $N$ in $M$, a graded bundle $(P=P^m, \kappa)$, and an open embedding
    \begin{equation*}
        \Psi:U \to P
    \end{equation*}
    such that
    \begin{enumerate}
        \item $\Psi\left(N\right) = \kappa^0(P)$,
        \item $\Psi(U)$ is a star-shaped open neighbourhood of $\kappa^0(P)$, and
        \item the vector fields $\E_M$ and $\E_P$ are $\Psi$-related.
    \end{enumerate}

    In particular, the subset $U\subset M$ is invariant to the negative flow of $\E_M$, and the map $\kappa_{\E_M}:(0,1] \times U \to U$ defined by
    \begin{equation}\label{equation:induced_multiplication_by_scalars}
        \kappa_{\E_M}(t, p) = \Phi_{\E_M}^{\log(t)}(p)
    \end{equation}
    can be smoothly extended to $t=0$, with $\kappa^0_{\E_M}=\kappa_{\E_M}\left(0, \cdot\right)$ a projection from $U$ to $N$.
\end{theorem}

\begin{remark}
    The graded bundle $P$ can be described explicitly as the \emph{weighted normal bundle} of $N$ in $M$, see \cite[Theorem~5.10]{MEINRENKEN2021224}. It has order $2$.
\end{remark}

\begin{definition}
    With the notation of \Cref{theorem:euler_like_graded_bundle_nbhd}, the data $\left(U, \kappa_{\E_M}\right)$ is the \textbf{weighted tubular neighbourhood induced by $\mathbf{\E_M}$}.
    The smooth map $\kappa_{\E_M}:[0,1] \times U \to U$ is the \textbf{homothety induced by $\mathbf{\E_M}$}. The embedding $U \hookrightarrow P$ is the \textbf{weighted tubular neighbourhood embedding}.
\end{definition}

\begin{definition}
    Let $\left(U, \kappa_{\E_M}\right)$ be a weighted tubular neighbourhood of $N$. A \textbf{shrinking} of $\left(U, \kappa_{\E_M}\right)$ consists of an open star-shaped (with respect to the flow of $\E_M$) neighbourhood $V\subset U$ of $N$. It follows that $\left(V, \kappa_{\E_M}\Big\lvert_V\right)$ is a weighted tubular neighbourhood of $N$.
\end{definition}

\begin{definition}\label{definition:linearization_of_tubular}
    A \textbf{linearization of $\mathbf{(U,\kappa_{\E_M})}$} consists of vector bundles $V_{[-1]}, V_{[-2]} \to N$ and an open embedding
    \begin{equation*}
        U \hookrightarrow V_{[-1]} \times_N V_{[-2]}
    \end{equation*}
    under which $\kappa_{\E_M}^t$ restricted to $V_{[-i]} \cap U$ is the multiplication by $t^i$.
    Equivalently, $\E_M$ restricted to $V_{[-i]} \cap U$ is $i \cdot \E_{V_{[-i]}}$, where $\E_{V_{[-i]}}$ is the Euler vector field on $V_{[-i]}$.
\end{definition}

\begin{definition}
    A function $f\in C^\infty_M$ is \textbf{$\mathbf{k}$-homogeneous with respect to $\mathbf{\E_M}$} if
    \begin{equation*}
        {\L_{\E_M}f = kf}.
    \end{equation*}
    Equivalently,
    \begin{equation*}
        {\left(\kappa_{\E_M}^t\right)}^*f = t^k f.
    \end{equation*}

    Similarly, a form $\alpha \in \Omega_M$ is $k$-homogeneous with respect to $\E_M$ if $\L_{\E_M}\alpha = k \alpha$, and a vector field $X\in \X_M$ is $k$-homogeneous with respect to $\E_M$ if $[\E_M, X] = kX$.
\end{definition}

\begin{remark}
    A $k$-homogeneous function, form, or vector field has filtration degree $k$.
\end{remark}

\subsection{Conjugating Euler-like vector fields}

In this subsection we prove a technical lemma used in \Cref{section:inductive_construction}.
The non-weighted case was treated in \cite[Lemmas~5.3-5.4]{zimhony2024commutative}.

\begin{lemma}\label{lemma:conjugating_euler_likes}
    Let $M = M_0 \times (-\e, \e)$ with coordinates $(x, t)$. Let $N\subset M$ be a closed submanifold, $F\subset TM\Big\lvert_N$ a weighting along $N$, and $\E \in \X(M)$ an Euler-like vector field for the weighting $F$ along $N$. Write $\partial t \coloneq \del{t}$ and assume that
    \begin{enumerate}
        \item $\L_{\E}t = 0$ and
        \item $\partial t \in \X_{M, (0)}$, i.e., it is tangent to $N$ and the differential of its flow along $N$ preserves $F$.
    \end{enumerate}

    Then the vector field
    \begin{equation*}
        \widetilde{\E}(p) \coloneq D\Phi_{\partial t}^{t(p)}\left(\E \left(\Phi_{\partial t}^{-t(p)}(p)\right)\right)
    \end{equation*}
    has the following properties.
    \begin{enumerate}
        \item Its flow is given by
        \begin{equation*}
            \Phi_{\widetilde{\E}}^s(p) = \left(\Phi_{\partial t}^{t(p)} \circ \Phi^s_{\E} \circ \Phi_{\partial t}^{-t(p)}\right)(p),
        \end{equation*}
        \item it is Euler-like for the weighting $F$ along $N$,
        \item it commutes with $\partial t$, and
        \item its flow preserves $t$.
    \end{enumerate}
\end{lemma}
\begin{proof}
    We prove that the flow of $\widetilde{\E}$ is given by
    \begin{equation*}
        \Phi_{\widetilde{\E}}^s(p) = \left(\Phi_{\partial t}^{t(p)} \circ \Phi^s_{\E} \circ \Phi_{\partial t}^{-t(p)}\right)(p).
    \end{equation*}
    Since $\L_{\E}t = 0$ and $\L_{\partial t}t = 1$, for all $p\in M$ we have
    \begin{equation}\label{equation:flow_of_tilde_E_preserves_t}
        \left(t\circ \Phi_{\partial t}^{t(p)} \circ \Phi^{s_0}_{\E} \circ \Phi_{\partial t}^{-t(p)}\right)(p) = t(p).
    \end{equation}
    It follows that
    \begin{align*}
        \left(\widetilde{\E} \circ \Phi_{\partial t}^{t(p)} \circ \Phi^{s_0}_{\E} \circ \Phi_{\partial t}^{-t(p)}\right)(p) &= \left(D\Phi_{\partial t}^{t(p)} \circ \E \circ \Phi_{\partial t}^{-t(p)} \circ \Phi_{\partial t}^{t(p)}\circ \Phi^{s_0}_{\E} \circ \Phi_{\partial t}^{-t(p)}\right)(p) \\
        &= \left(D\Phi_{\partial t}^{t(p)} \circ \E \circ \Phi^{s_0}_{\E} \circ \Phi_{\partial t}^{-t(p)}\right)(p)
    \end{align*}
    and therefore
    \begin{align*}
        \deriveby{s}{s_0}\left(\Phi_{\partial t}^{t(p)} \circ \Phi^s_{\E} \circ \Phi_{\partial t}^{-t(p)}\right)(p)
        &= \left(D\Phi_{\partial t}^{t(p)}\circ \E \circ \Phi^{s_0}_{\E} \circ \Phi_{\partial t}^{-t(p)}\right)(p) \\
        &= \left(\widetilde{\E} \circ \Phi_{\partial t}^{t(p)} \circ \Phi^{s_0}_{\E} \circ \Phi_{\partial t}^{-t(p)}\right)(p).
    \end{align*}

    We prove that $\widetilde{\E}$ is Euler-like for the weighting $F$ along $N$. Let $k=0,1,2$ and $f\in C^\infty_{M,(k)}$, we need to show that
    \begin{equation*}
        \L_{\widetilde{\E}}f - kf \in C^\infty_{M,(k+1)}.
    \end{equation*}
    Since $\partial t \in \X_{M, (0)}$, we have $\left(f \circ \Phi_{\partial t}^s\right) \in C^\infty_{M,(k)}$ where it is defined.
    Since $\E$ is Euler-like,
    \begin{equation*}
        \L_{\E}\left(f \circ \Phi_{\partial t}^s\right) = k\cdot \left(f \circ \Phi_{\partial t}^s\right) + r_s, \quad \text{ with }r_s \in C^\infty_{M,(k+1)}.
    \end{equation*}

    Now,
    \begin{align*}
        \L_{\widetilde{\E}}f(p) &= \left(df \circ D\Phi_{\partial t}^{t(p)}\right)\E\left(\Phi_{\partial t}^{-t(p)}(p)\right) \\
        &= \L_{\E}\left(f \circ \Phi_{\partial t}^{t(p)}\right)\left(\Phi_{\partial t}^{-t(p)}(p)\right) \\
        &= k\cdot \left(f \circ \Phi_{\partial t}^{t(p)} \circ \Phi_{\partial t}^{-t(p)}\right)(p) + r_{t(p)}\left(\Phi_{\partial t}^{-t(p)}(p)\right) \\
        &= k\cdot f(p) + r_{t(p)}\left(\Phi_{\partial t}^{-t(p)}(p)\right),
    \end{align*}
    so it is left to prove $\left(p \mapsto r_{t(p)}\left(\Phi_{\partial t}^{-t(p)}(p)\right)\right) \in C^\infty_{M,(k+1)}$. Since the filtration is generated by $\I_N$ and powers of $\J_F$, it is enough to show that
    \begin{equation*}
        r_s \in \I_N \implies \left(p \mapsto r_{t(p)}\left(\Phi_{\partial t}^{-t(p)}(p)\right)\right) \in \I_N
    \end{equation*}
    and
    \begin{equation*}
        r_s \in \J_F \implies \left(p \mapsto r_{t(p)}\left(\Phi_{\partial t}^{-t(p)}(p)\right)\right) \in \J_F.
    \end{equation*}

    Assume $r_s \in \I_N$, i.e., the functions $r_s$ vanish on $N$. Since $\Phi_{\partial t}^s$ preserves $N$, the function $\left(p \mapsto r_{t(p)}\left(\Phi_{\partial t}^{-t(p)}(p)\right)\right)$ also vanishes on $N$.

    Assume $r_s \in \J_F$, i.e., the functions $r_s$ vanish on $N$ and $dr_s\Big\lvert_F = 0$. The differential of $\left(p \mapsto r_{t(p)}\left(\Phi_{\partial t}^{-t(p)}(p)\right)\right)$ at $p\in N$ is given by
    \begin{equation*}
        v \mapsto dr_{t(p)}\left(D\Phi_{\partial t}^{-t(p)}(v) - dt(v)\cdot \partial t\left(\Phi_{\partial t}^{-t(p)}(p)\right)\right) + dt(v)\cdot \deriveby{s}{t(p)}r_s\left(\Phi_{\partial t}^{-t(p)}(p)\right).
    \end{equation*}
    Since $r_s$ vanish on $N$ and $\partial t$ is tangent to $N$, we have
    \begin{equation*}
        \deriveby{s}{t(p)}r_s\left(\Phi_{\partial t}^{-t(p)}(p)\right) = 0.
    \end{equation*}
    Since $\partial t \in \X_{M, (0)}$, the differential of its flow along $N$ preserves $F$, so for $v\in F_p$ we get that
    \begin{align*}
        dr_{t(p)}\left(\underbrace{D\Phi_{\partial t}^{-t(p)}(v)}_{\in F}
        - dt(v)\cdot \underbrace{\partial t\left(\Phi_{\partial t}^{-t(p)}(p)\right)}_{\in TN}\right) + dt(v)\cdot \underbrace{\deriveby{s}{t(p)}r_s\left(\Phi_{\partial t}^{-t(p)}(p)\right)}_{=0} = 0.
    \end{align*}
    Therefore, $\left(p \mapsto r_{t(p)}\left(\Phi_{\partial t}^{-t(p)}(p)\right)\right) \in \J_F$.

    We prove that $[\widetilde{\E}, \partial t] = 0$. Let $p\in M$ and let $a,b>0$ such that both $\left(\Phi_{\widetilde{\E}}^a\circ \Phi_{\partial t}^b\right)(p)$ and $\left(\Phi_{\partial t}^b \circ \Phi_{\widetilde{\E}}^a\right)(p)$ are defined. Then
    \begin{align*}
        \left(\Phi_{\widetilde{\E}}^a\circ \Phi_{\partial t}^b\right)(p) &=
        \left(\Phi_{\partial t}^{\left(t\circ \Phi_{\partial t}^b\right)(p)} \circ \Phi^a_{\E} \circ \Phi_{\partial t}^{-\left(t\circ \Phi_{\partial t}^b\right)(p)} \circ \Phi_{\partial t}^b\right)(p) \\
        &= \left(\Phi_{\partial t}^{t(p) + b} \circ \Phi^a_{\E} \circ \Phi_{\partial t}^{-t(p) - b} \circ \Phi_{\partial t}^b\right)(p) \\
        &= \left(\Phi_{\partial t}^b \circ \Phi_{\partial t}^{t(p)} \circ \Phi^a_{\E} \circ \Phi_{\partial t}^{-t(p)}\right)(p) \\
        &= \left(\Phi_{\partial t}^b \circ \Phi_{\widetilde{\E}}^a\right)(p).
    \end{align*}

    Finally, \Cref{equation:flow_of_tilde_E_preserves_t} implies that the flow of $\widetilde{\E}$ preserves $t$.
\end{proof}
 
\section{Isotropic weightings and Weinstein subdomains}\label{section:isotropic_weighting}
Let $(M^m,\w)$ be a symplectic manifold and $N^n\subset M$ an isotropic submanifold. In this section we introduce technical tools that are used in \Cref{section:inductive_construction}, and construct a Weinstein subdomain $W\subset M$ such that $N$ is its skeleton.

\subsection{The isotropic weighting}

\begin{definition}[{\cite[Section~5.5]{MEINRENKEN2021224}}]
    The \textbf{isotropic weighting along $\mathbf{N}$} is the weighting given by the subbundle ${\left(TN\right)}^\w \to N$ of $TM\Big\lvert_N \to N$.
    The assumption that $N$ is isotropic ensures that $TN \subset {\left(TN\right)}^\w$.
\end{definition}

\begin{remark}
    The rank of ${\left(TN\right)}^\w \to N$ is $m - n$.
\end{remark}

Consider the isotropic weighting along $N$.

\begin{proposition}[{\cite[Proposition~5.11]{MEINRENKEN2021224}}]
    The $2$-form $\w$ has filtration degree $2$.
\end{proposition}

\begin{proposition}[{\cite[Section~5]{MEINRENKEN2021224}}]\label{proposition:normalized_linearization_of_isotropic_weighting}
    Let $\E$ be an Euler-like vector field for the isotropic weighting along $N$ and let $(U, \kappa_{\E})$ be the weighted tubular neighbourhood induced by $\E$. In a linearization
    \begin{equation*}
        U \hookrightarrow V_{[-1]} \times_N V_{[-2]}
    \end{equation*}
    we have
    \begin{equation*}
        V_{[-2]} \simeq T^*N
    \end{equation*}
    and
    \begin{equation*}
    V_{[-1]} \simeq \SN(N),
    \end{equation*}
    where $\SN(N) = \left.{TN}^\w \right/ TN$ denotes the symplectic normal bundle of $N$.

    Moreover, one can choose the linearization such that its differential induces the identity on $\left.{TN}^\w \right/ TN=\SN(N)$ and the canonical identification
    \begin{equation*}
        \left. TM\big\lvert_N \right/{\left(TN\right)}^\w \longrightarrow T^*N,
        \qquad [v]\longmapsto \w(v,\cdot)\big\lvert_{TN}.
    \end{equation*}
\end{proposition}

\begin{definition}
    An Euler-like vector field $\E$ for the isotropic weighting along $N$ is \textbf{symplectically expanding} if $\w$ is $2$-homogeneous with respect to $\E$.
\end{definition}

\begin{definition}\label{definition:symplectic_tubular_neighbourhood}
    A \textbf{symplectic tubular neighbourhood of $\mathbf{N}$ in $\mathbf{(M,\w)}$} is the data $\left(\E, U\right)$, where $\E$ is a symplectically expanding Euler-like vector field for the isotropic weighting along $N$ and $\left(U, \kappa_\E\right)$ is the weighted tubular neighbourhood induced by $\E$.
\end{definition}

\begin{lemma}[{\cite[Theorem~5.12]{MEINRENKEN2021224}}]\label{lemma:meinrenken_trick}
    Let $\E$ be an Euler-like vector field for the isotropic weighting along $N$ and let $\left(U, \kappa_\E\right)$ be the induced weighted tubular neighbourhood. Write
    \begin{equation*}
        \alpha \coloneq \int_0^1 \frac{1}{t}{\left(\kappa_{\E}^t\right)}^*\i_\E\w\ dt.
    \end{equation*}
    Then $\alpha$ is a smooth $1$-form, and the vector field $\widetilde{\E}\in \X\left(U\right)$ defined by $\i_{\widetilde{\E}}\w = 2\alpha$ is Euler-like for the isotropic weighting along $N$ and symplectically expanding.
\end{lemma}

\begin{lemma}\label{lemma:nice_weighted_symplectic_coordinates}
    Let $\E$ be a symplectically expanding Euler-like vector field for the isotropic weighting along $N$. For every $p\in N$, there exist a neighbourhood $U$ of $p$ in $M$ and weighted coordinates
    \begin{equation*}
        (x, y, z) = \left(x_1, \ldots, x_n,y_1, \ldots, y_{m-2n}, z_1, \ldots, z_n\right)
    \end{equation*}
    such that
    \begin{equation*}
        \w = \sum_{i=1}^n dz_i \wedge dx_i + \sum_{i=1}^{m/2 -n} dy_{2i - 1} \wedge dy_{2i}
    \end{equation*}
    and
    \begin{equation*}
        \E =  \sum_{i=1}^{m-2n} y_i \del{y_i} +\sum_{i=1}^n 2z_i \del{z_i}.
    \end{equation*}

    Moreover, if $\tilde{x} = (\tilde{x_1}, \ldots, \tilde{x_n})$ are given coordinates around $p$ in $N$, we can take $x= \tilde{x}$.
\end{lemma}
\begin{proof}
    Taking a linearization of the weighted tubular neighbourhood induced by $\E$ followed by a local trivialization, there exist a neighbourhood $U_0$ of $p$ and weighted coordinates
    \begin{equation*}
        (x,y,z):U_0 \to \R^n \times \R^{m - 2n} \times \R^n
    \end{equation*}
    as in \Cref{remark:weighted_coordinates} such that, in these coordinates,
    \begin{equation*}
        \E = \sum_{i=1}^n 2z_i \del{z_i} + \sum_{i=1}^{m-2n} y_i \del{y_i}
    \end{equation*}
    and $x=\tilde{x}$.
    In particular, with respect to $\E$, the $x$-coordinates are $0$-homogeneous, the $y$-coordinates are $1$-homogeneous, and the $z$-coordinates are $2$-homogeneous.

    By the assumption that $\E$ is symplectically expanding, $\w$ is $2$-homogeneous, so it is of the form
    \begin{equation*}
        \w = \sum_{ij}f_{ij}(x)dz_i \wedge dx_j + \sum_{ij}g_{ij}(x)dy_i \wedge dy_j + \tilde{\w}_{\text{rest}}
    \end{equation*}
    where $\tilde{\w}_{\text{rest}}$ is $2$-homogeneous and vanishes along $N\cap U_0$. After a linear change of the $y$ and $z$ coordinates, depending smoothly on $x$, we may assume that
    \begin{equation*}
        \w = \sum_{i=1}^n dz_i \wedge dx_i + \sum_{i=1}^{m/2 -n} dy_{2i - 1} \wedge dy_{2i} + \w_{\text{rest}}
    \end{equation*}
    where $\w_{\text{rest}}$ is $2$-homogeneous and vanishes along $N\cap U_0$.

    Write $\w_0 \coloneq \w$ and
    \begin{equation*}
        \w_1 = \w_0 - \w_{\text{rest}} = \sum_{i=1}^n dz_i \wedge dx_i + \sum_{i=1}^{m/2 -n} dy_{2i - 1} \wedge dy_{2i}.
    \end{equation*}
    The 1-form $\alpha \coloneq \frac{1}{2}\i_{\E}\left(\w_{\text{rest}}\right)= \frac{1}{2}\i_{\E}\left(\w_0 - \w_1\right)$ satisfies
    \begin{align*}
        d\alpha
        &= \frac{1}{2} \left( d\i_{\E}\w_0 - d\i_{\E}\w_1\right) \\
        &= \frac{1}{2} \left(\L_\E\w_0 - \L_\E\w_1\right) \\
        &= \w_0 - \w_1.
    \end{align*}
    Let
    \begin{equation*}
        \w_t \coloneq (1-t)\w_0 + t\w_1, \quad t\in[0,1],
    \end{equation*}
    which are 2-forms that are non-degenerate at $p$, and therefore non-degenerate in a neighbourhood of $p$.
    Working in this neighbourhood, let $X_t$ be the time-dependent vector field defined by $\i_{X_t}\w_t = \alpha$.
    Since $\alpha$ vanishes at $p$, the vector field $X_t$ vanishes at $p$, and thus there exists a neighbourhood $U_1 \subset U_0$ of $p$ such that $\Phi^1_{(X_t)}\left(U_1\right) \subset U_0$. Now,
    \begin{align*}
        \deriveby{s}{t_0}{\left(\Phi^s_{(X_t)}\right)}^*\w_s
        &= {\left(\Phi^{t_0}_{(X_t)}\right)}^*\left(\deriveby{s}{t_0}\w_s + \L_{X_{t_0}}\w_{t_0}\right) \\
        &= {\left(\Phi^{t_0}_{(X_t)}\right)}^*\left(\w_1 - \w_0 + d\i_{X_{t_0}}\w_{t_0}\right) \\
        &= {\left(\Phi^{t_0}_{(X_t)}\right)}^*\left(\w_1 - \w_0 + d\alpha\right) \\
        &= 0
    \end{align*}
    and therefore ${\left(\Phi^1_{(X_t)}\right)}^*\w_1 = \w_0$.

    Since both $\w_0$ and $\w_1$ are $2$-homogeneous, so is $\alpha$. Therefore,
    \begin{align*}
        2\alpha &= \L_{\E}\alpha  \\
        &= \L_{\E}\i_{X_t}\w_t \\
        &= \i_{[\E, X_t]}\w_t + \i_{X_t}\L_{\E}\w_t \\
        &= \i_{[\E, X_t]}\w_t + 2\i_{X_t}\w_t \\
        &= \i_{[\E, X_t]}\w_t + 2\alpha
    \end{align*}
    and since $\w_t$ are non-degenerate, $[\E, X_t] = 0$ for every $t\in [0,1]$. It follows that
    \begin{equation*}
        {\left(\Phi^1_{(X_t)}\right)}_*\E = \E.
    \end{equation*}

    Finally, we get that the coordinates
    \begin{equation*}
        \Phi^1_{(X_t)}\circ (x,y,z):U_1 \to \R^n \times \R^{m - 2n} \times \R^n
    \end{equation*}
    satisfy the required properties. Indeed,
    \begin{equation*}
        {\left(\Phi^1_{(X_t)}\circ (x,y,z)\right)}^*\w_1 = {\left(x,y,z\right)}^*{\left(\Phi^1_{(X_t)}\right)}^*\w_1 = {\left(x,y,z\right)}^*\w_0 = \w,
    \end{equation*}
    and
    \begin{equation*}
        \E = \sum_{i=1}^n 2z_i \del{z_i} + \sum_{i=1}^{m-2n} y_i \del{y_i}
    \end{equation*}
    by ${\left(\Phi^1_{(X_t)}\right)}_*\E = \E$. Since $X_t$ vanish along $N$, the $x$ coordinates remain the same, and therefore the $x$-coordinates of $\Phi^1_{(X_t)}\circ (x,y,z)$ agree with $\tilde{x}$.
\end{proof}

\subsection{Weinstein subdomain around an isotropic submanifold}\label{subsection:weinstein_around_isotropic}

\begin{definition}\label{definition:distance_square_like}
    A smooth function $h:U \to \R_{\geq 0}$, defined in a neighbourhood $U$ of $N$, is \textbf{distance-squared-like along $\mathbf{N}$} if it has the following properties.
    \begin{enumerate}
        \item\label{property:positive_outside_N} For every $p\in U \setminus N$, we have $h(p) > 0$.
        \item\label{property:in_I_N_2} $h\in \I_N^2$.
        \item\label{property:hessian_postive_definite} For every $p\in N$, the Hessian of $h$ at $p$ induces a positive definite quadratic form on $T_pM / T_pN$.
    \end{enumerate}
\end{definition}

\begin{lemma}\label{lemma:convex_combinations_of_distance_squared_like}
    Let $h_0:U \to \R_{\geq 0}$ and $h_1:U \to \R_{\geq 0}$ be distance-squared-like functions along $N$ and let $\rho:U \to [0,1]$ be a smooth cutoff function. Then $\rho h_0 + (1-\rho)h_1$ is also distance-squared-like along $N$.
\end{lemma}
\begin{proof}
    Properties \eqref{property:positive_outside_N} and \eqref{property:in_I_N_2} of \Cref{definition:distance_square_like} follow immediately. Property \eqref{property:hessian_postive_definite} follows from the fact the Hessian of $\rho h_0 + (1-\rho)h_1$ along $N$ is a convex combination of the Hessians of $h_0$ and $h_1$.
\end{proof}

\begin{definition}\label{definition:distance_squared_like_compatible}
    Let $(U_N, \E_N)$ be a weighted tubular neighbourhood of $N$ in $M$ and let $h:U_N \to \R_{\geq 0}$ be a distance-squared-like function along $N$. Then $h:U_N \to \R_{\geq 0}$ is \textbf{compatible with $\mathbf{\E_N}$} if $dh\left(\E_N\right):U_N \to \R_{\geq 0}$ is also distance-squared-like along $N$.
\end{definition}

\begin{example}
    Let ${U_N \hookrightarrow V_{[-1]}\times_N V_{[-2]}}$ be a linearization and let $h_{V_{[-1]}}$ and $h_{V_{[-2]}}$ be positive definite quadratic forms on $V_{[-1]}$ and $V_{[-2]}$ respectively. Then $h\coloneq h_{V_{[-1]}} + h_{V_{[-2]}}$ is a distance-squared-like function that is compatible with $\E_N$.
\end{example}

Let $(M,\w)$ be a symplectic manifold, $N\subset M$ a compact isotropic submanifold, and $\left(\E_N, U_N\right)$ a symplectic tubular neighbourhood of $N$ (\Cref{definition:symplectic_tubular_neighbourhood}).
Let $h:U_N \to \R_{\geq 0}$ be a distance-squared-like function along $N$ that is compatible with $\E_N$. Let ${W_N \subset U_N}$ be a compact neighbourhood of $N$ with a smooth boundary, such that $\E_N$ is outward transversal to $\partial W_N$.
In this subsection we prove:
\begin{theorem}\label{theorem:weinstein_around_isotropic_submanifold}
    The data $\left(W_N, \w, \frac{1}{2}\E_N, h\right)$ is Weinstein, with $N$ its skeleton.
\end{theorem}

We use the following lemmas.

\begin{lemma}\label{lemma:local_morse_bott}
    Let $M^m$ be a manifold, $N^n \subset M$ be a submanifold, $g,h\in \I_N^2$, and $p\in N$. Assume that the Hessian of $h$ induces a positive definite quadratic form on $T_pM / T_pN$. Then there exist a neighbourhood $U$ of $p$ in $M$ and $\delta>0$ such that $h \geq \delta \abs{g}$ in $U$.
\end{lemma}
\begin{proof}
    Applying the Morse--Bott Lemma \cite{BANYAGA2004365} to $h$ at $p$, we obtain a neighbourhood $U$ of $p$ in $M$ and a coordinate chart $(x,y):U \to \R^{n} \times \R^{m-n}$ centered at $p$ such that $N\cap U$ is identified with $\{y=0\}$ and $h(x,y) = \sum_{i=1}^{m-n}y_i^2$. Since $g\in \I_N^2$, the result follows from Taylor's theorem in the $y$-variables, after possibly shrinking $U$.
\end{proof}

\begin{lemma}\label{lemma:distance_squared_like_lyapunov}
    The function $h:U_N \to \R_{\geq 0}$ is Lyapunov for $\frac{1}{2}\E_N$ in $W_N$.
\end{lemma}
\begin{proof}
    Fix a Riemannian metric on $M$. Then $\norm{dh}^2 + \frac{1}{4}\norm{\E_N}^2 \in \I_N^2$. Since $h:U_N \to \R_{\geq 0}$ is compatible with $\E_N$, the function $dh\left(\E_N\right)$ is distance-squared-like along $N$. By \Cref{lemma:local_morse_bott}, every $p\in N$ admits a neighbourhood in which the Lyapunov condition \eqref{condition:lyapunov} is satisfied. Therefore, the result follows from \Cref{proposition:Lyapunov_condition_near_critical_points}.
\end{proof}

\begin{corollary}
    The data $\left(W_N, \w, \frac{1}{2}\E_N, h\right)$ is pre-Weinstein.
\end{corollary}

\begin{notation}
    For a symplectic manifold $(M, \w)$ and a function $f:M\to \R$, we denote by $\eta_f$ the Hamiltonian vector field of $f$, which satisfies $\i_{\eta_f}\w = df$.
\end{notation}

To prove \Cref{theorem:weinstein_around_isotropic_submanifold}, it remains to construct a Weinstein domain homotopy as in \Cref{definition:weinstein_domain}.

\begin{lemma}\label{lemma:eta_F_behaves_like_gradient}
    Let ${U_N \hookrightarrow \SN(N)\times_N T^*N}$ be a linearization as in \Cref{proposition:normalized_linearization_of_isotropic_weighting}, and let $\pi_{T^*N}:U_N \to T^*N$ be the induced projection to $T^*N$ and $\pi_{N}:U_N \to N$ the induced projection to $N$.
    Fix a Riemannian metric on $U_N$ such that, when $N$ is equipped with the induced metric, the map $\pi_N: U_N \to N$ is a Riemannian submersion.
    Let $f:N \to \R$ be a Morse function and let $\nabla f \in \X(N)$ be its gradient vector field in $N$.
    Define $F:U_N \to \R$ by
    \begin{equation*}
        F \coloneq -\left<\pi_{T^*N}, \nabla f \circ \pi_N\right>,
    \end{equation*}
    where $\left<\cdot, \cdot\right>:T^*N \times_N TN \to \R$ is the natural pairing. Let $\eta_F$ be the Hamiltonian vector field of $F$.
    Then $\eta_F$ is tangent to $N$ and the classes of $\norm{\eta_F}^2,\, \norm{d\left(f\circ \pi_N\right)}^2$, and $d\left(f\circ \pi_N\right)\left(\eta_F\right)$ in $C_M^{\infty}/\I_N^2$ coincide, i.e., the difference of every pair is in $\I_N^2$.
\end{lemma}
\begin{proof}
    Let $p\in N$. Applying \Cref{lemma:nice_weighted_symplectic_coordinates}, there exists a neighbourhood $U_p$ of $p$ in $U_N$ with weighted coordinates
    \begin{equation*}
        (x,y,z)=\left(x_1, \ldots, x_n,y_1, \ldots, y_{m-2n}, z_1, \ldots, z_n\right):U_p \to \R^n \times \R^{m-2n} \times \R^n
    \end{equation*}
    such that
    \begin{equation*}
        \w = \sum_{i=1}^n dz_i \wedge dx_i + \sum_{i=1}^{m/2 -n} dy_{2i - 1} \wedge dy_{2i} 
        \qquad\text{and}\qquad \E_N = \sum_{i=1}^{m-2n} y_i \del{y_i} + \sum_{i=1}^n 2z_i \del{z_i}.
    \end{equation*}

    In these coordinates, $\pi_{T^*N}$ is given by $(x,y,z) \mapsto (x, z + q^x(y))$, where $q^x(y)=\left(q^x_1, \ldots, q^x_n\right)$ are quadratic forms in the $y$-coordinates with values in $T^*N$. 
    By construction,
    \begin{align*}
        F(x,y,z)
        &= -\left< z + q^x(y), \nabla f(x)\right> \\
        &= -\sum_{i=1}^n \left(z_i + q^x_i(y)\right){\left( \nabla f \right)}_i(x)
    \end{align*}
    and therefore
    \begin{equation*}
        d_{(x,y,z)}F = -\sum_{i=1}^n {\left( \nabla f \right)}_i(x) dz_i + \zeta, \qquad \zeta\in \I_N \cdot \vectorspan\left\{dy_1, \ldots, dy_{m-2n},dx_1, \ldots, dx_n\right\}
    \end{equation*}
    and
    \begin{equation*}
        \eta_F(x,y,z) = \sum_{i=1}^n {\left( \nabla f \right)}_i(x) \del{x_i} + \xi, \qquad \xi \in \I_N \cdot \vectorspan\left\{\del{y_1}, \ldots, \del{y_{m-2n}}, \del{z_1}, \ldots, \del{z_n}\right\}.
    \end{equation*}
    The result follows by direct calculation and the choice of metrics. The choice of metrics ensures that the horizontal component of $\eta_F$ has squared norm $\norm{d\left(f\circ \pi_N\right)}^2$, while its vertical component vanishes along $N$ and hence contributes only a term in $\I_N^2$ to $\norm{\eta_F}^2$.
\end{proof}

\begin{lemma}\label{lemma:changing_morse_bott_to_morse}
    With the assumptions and notation of \Cref{lemma:eta_F_behaves_like_gradient}, every $p\in N$ admits a neighbourhood $U_p$ of $p$ in $U_N$ and $\e_p > 0$ such that the following holds. For every $0 \leq \e \leq \e_p$, the function
    \begin{equation*}
        h_{\e} \coloneq h + \e \cdot\left(f\circ \pi_N\right)
    \end{equation*}
    satisfies the Lyapunov condition \eqref{condition:lyapunov} for
    \begin{equation*}
        Z_{\e} \coloneq \frac{1}{2}\E_N + \e \eta_F
    \end{equation*}
    in $U_p$.
\end{lemma}
\begin{proof}
    For $\e \geq 0$, we have
    \begin{equation*}
        \norm{Z_\e}^2 \leq 2\norm{\frac{1}{2}\E_N}^2 + 2\e^2\norm{\eta_F}^2,
        \qquad
        \norm{dh_\e}^2 \leq 2\norm{dh}^2 + 2 \e^2 \norm{d\left(f\circ \pi_N\right)}^2,
    \end{equation*}
    and
    \begin{equation*}
        dh_{\e}\left(Z_{\e}\right) = \frac{1}{2}dh\left(\E_N\right) + \e dh\left(\eta_F\right) + \e^2 d\left(f\circ \pi_N\right)\left(\eta_F\right).
    \end{equation*}
    Let $p\in N$. To prove the Lyapunov condition \eqref{condition:lyapunov} for $h_\e$ and $Z_\e$ around $p$, we prove that there exists $\delta_p>0$ such that
    \begin{multline}\label{equation:lyapunov_condition_for_h_e_Z_e}
        \frac{1}{2}dh\left(\E_N\right) + \e dh\left(\eta_F\right) + \e^2 d\left(f\circ \pi_N\right)\left(\eta_F\right) \\
        \geq  \delta_p\left(\norm{\frac{1}{2}\E_N}^2 + \norm{dh}^2 + \e^2\norm{\eta_F}^2 + \e^2 \norm{d\left(f\circ \pi_N\right)}^2\right).
    \end{multline}
    
    Write $g_f \coloneq d\left(f\circ \pi_N\right)\left(\eta_F\right) -  \frac{1}{2}\left(\norm{\eta_F}^2 +\norm{d\left(f\circ \pi_N\right)}^2\right)$. \Cref{lemma:eta_F_behaves_like_gradient} implies that $g_f\in \I_N^2$.
    For every $\delta < 1/2$ we have
    \begin{equation}\label{equality:df_eta_F_inequality}
        d\left(f\circ \pi_N\right)\left(\eta_F\right) \geq \delta\left(\norm{\eta_F}^2 +\norm{d\left(f\circ \pi_N\right)}^2\right) + g_f.
    \end{equation}
     
    By \Cref{lemma:eta_F_behaves_like_gradient}, the vector field $\eta_F$ is tangent to $N$.
    Since $h\in \I_N^2$, this implies that $dh\left(\eta_F\right) \in \I_N^2$. Using that $\norm{\frac{1}{2}\E_N}^2 + \norm{dh}^2 \in \I_N^2$ and that $dh\left(\E_N\right)$ is distance-squared-like, we apply \Cref{lemma:local_morse_bott} to obtain a neighbourhood $U_p$ of $p$ in $U_N$ and $0<\delta_p < \frac{1}{2}$ such that in $U_p$ we have
    \begin{enumerate}
        \item $\frac{1}{2}dh\left(\E_N\right) \geq \delta_p\left(\norm{\frac{1}{2}\E_N}^2 + \norm{dh}^2\right)$,
        \item $\frac{1}{2}dh\left(\E_N\right) \geq \delta_p\abs{dh\left(\eta_F\right)}$, and
        \item $\frac{1}{2}dh\left(\E_N\right) \geq \delta_p\abs{g_f}$.
    \end{enumerate}
    Putting $\e_p = \delta_p/3$, for every $\e \leq \e_p$ we have
    \begin{equation}\label{equation:dh_E_bigger_than_leftovers}
        \frac{1}{2}dh\left(\E_N\right) + \e dh\left(\eta_F\right) \geq \frac{\delta_p}{3}\left(\norm{\frac{1}{2}\E_N}^2 +\norm{dh}^2\right) - \e^2 g_f.
    \end{equation}

    The inequality \eqref{equation:lyapunov_condition_for_h_e_Z_e} follows from the inequalities \eqref{equality:df_eta_F_inequality} and \eqref{equation:dh_E_bigger_than_leftovers}.
\end{proof}

We are now ready to prove \Cref{theorem:weinstein_around_isotropic_submanifold}. We follow the proof of \cite[Lemma~2.18]{alvarez2020positive}.

\begin{proof}[Proof of \Cref{theorem:weinstein_around_isotropic_submanifold}]
    Fix a Riemannian metric on $U_N$ as in \Cref{lemma:eta_F_behaves_like_gradient}.
    Let $f:N\to \R$ be a Morse function, $\nabla f \in \X(N)$ its gradient vector field in $N$, and $F \coloneq -\left<\pi_{T^*N}, \nabla f \circ \pi_N\right>$ as in \Cref{lemma:changing_morse_bott_to_morse}. Applying \Cref{lemma:changing_morse_bott_to_morse} and using compactness of $N$, there exist a finite subset $I\subset N$, an open cover ${\{U_p \subset U_N\}}_{p\in I}$ of $N$, and ${\{\e_p > 0\}}_{p\in I}$ such that
    $h + \e \left(f \circ \pi_N\right)$ is Lyapunov for $\frac{1}{2}\E_N + \e \eta_F$ in $U_p$ for every $0\leq \e \leq \e_p$.

    Let $\varphi:W_N \to [0,1]$ be a smooth cutoff function that is identically $0$ near $\partial W_N$ and identically $1$ on a neighbourhood $V$ of $N$ contained in $\bigcup_{p\in I}U_p$. Write
    \begin{equation*}
        h_{\varphi,s} = h + s\varphi\left(f \circ \pi_N\right)
    \end{equation*}
    and
    \begin{equation*}
        Z_{\varphi,s} = \frac{1}{2}\E_N + s \eta_{\varphi \cdot F},
    \end{equation*}
    where $\eta_{\varphi \cdot F}$ is the Hamiltonian vector field of $\varphi \cdot F$.
    Since $W_N \setminus V$ is compact and $dh \left(\E_N\right) > 0$ in $W_N \setminus V$, there exists $c>0$ with $dh \left(\E_N\right) > c$ in $W_N \setminus V$. It follows that there exists $\e_0>0$ small enough such that for every $0 \leq \e \leq \e_0$ we have $dh_{\varphi,\e}\left(Z_{\varphi,\e}\right) > 0$ in $W_N \setminus V$. In particular, for $0\leq \e \leq \e_0$, we have $\Crit{h_{\varphi,\e}} \subset V$.

    Let $\e_1 \coloneq \min\left({\e_0, {\{\e_p\}}_{p\in I}}\right) > 0$ and let $0\leq \e\leq \e_1$.
    Then, by construction, $h_{\varphi,\e}= h_{\e}$ in $V$, and by \Cref{lemma:changing_morse_bott_to_morse} it is Lyapunov for $Z_{\varphi,\e} = Z_{\e}$ in $V$.
    Since $0\leq \e \leq \e_0$, we have $dh_{\varphi,\e} \left(Z_{\varphi,\e}\right) > 0$ in $W_N \setminus V$. Applying \Cref{proposition:Lyapunov_condition_near_critical_points} we get that the function $h_{\varphi,\e}$ is Lyapunov for $Z_{\varphi,\e}$ in $W_N$.

    We claim that
    \begin{equation*}
        \left(W_N, \w,Z_{\varphi,t\e_1}, h_{\varphi,t\e_1}\right), \quad t\in [0,1]
    \end{equation*}
    is a Weinstein domain homotopy of $\left(W_N, \w,Z_{\varphi,0}, h_{\varphi,0}\right) = \left(W_N, \w, \frac{1}{2}\E_N, h\right)$. Indeed, it is a smooth homotopy of pre-Weinstein domains supported away from $\partial W_N$. The fact that $h_{\varphi,t\e_1}$ is Morse for every $t \in (0,1]$ follows from $\Crit\left(h_{\varphi, t\e_1}\right) = \Crit(f)$ and a calculation of the Hessian in local coordinates.

    Finally, $N$ is the skeleton of $\left(W_N, \w,\frac{1}{2}\E_N\right)$ because $\E_N\Big\lvert_N = 0$ and every point $p\in W_N \setminus N$ escapes through $\partial W_N$.
\end{proof}
 
\section{Lagrangian stratified subspaces}\label{section:Lagrangian_stratified_subspaces}
\subsection{Stratified subspaces}

We recall some definitions; see \cite[Sections~2.2-2.3]{karshon2025weinstein} for more details.

\begin{definition}\label{definition:stratified_space}
    Let $M$ be a manifold and $A\subset M$ be a closed subset. A \textbf{stratification} of $A$ is a decomposition
    \begin{equation*}
        A = \bigsqcup_{X\in \S}X,
    \end{equation*}
    whose elements are called \textbf{strata}, with the following properties.
    \begin{enumerate}
        \item Each $X\in \S$ is a smooth embedded submanifold.
        \item The decomposition is locally finite.
        \item \emph{Condition of the frontier} --- for $X,Y\in\S$, if $X\cap \overline{Y} \neq \emptyset$ then $X\subset \overline{Y}$. Equivalently:
        \begin{itemize}
            \item[(3')] The closure of each stratum is a union of strata.
        \end{itemize}
    \end{enumerate}
    A \textbf{stratified subspace} is the data $\left(A, \S\right)$.
\end{definition}

\begin{definition}
    For $X,Y\in\S$, define the order relation by setting $X<Y$ when $X\subset \overline{Y}$ and $X\neq Y$. The strata $X,Y$ are \textbf{comparable} when $X<Y$ or $Y<X$.
\end{definition}

\begin{definition}
    A stratified subspace $(A,\S)$ has \textbf{monotonicity of dimension} if $X<Y$ implies $\dim{X}<\dim{Y}$ for every $X,Y\in \S$.
\end{definition}

One often adds additional regularity assumptions to the definition of stratified subspaces of manifolds, such as Whitney~(B) regularity (\cite{mather2012notes}), which imply monotonicity of dimension. We use a regularity condition, given in \Cref{definition:smoothly_locally_trivial}, which is stronger than Whitney~(B) regularity.

\begin{definition}
    A subset of a vector space is \textbf{conical} if it is invariant under multiplication by $t\in (0,1]$. A subset of a vector bundle is conical if its intersection with each fiber is conical.
\end{definition}

\begin{definition}[{\cite[Definition~3.6]{zimhony2024commutative}}]\label{definition:smoothly_locally_trivial}
    Let $M^n$ be a manifold.
    A stratified subspace $(A, \S)$ of $M^n$ is \textbf{smoothly locally trivial with conical fibers} if the following holds for each $X^k\in \S$ and $p\in X$.

    There exist a neighbourhood $U_p\subset M$ of $p$, a neighbourhood $W_p\subset \R^k\times \R^{n-k}$ of the origin, and a chart
    \begin{equation*}
        \theta_p:U_p\to W_p
    \end{equation*}
    centered at $p$ such that
    \begin{enumerate}
        \item $\theta_p(X\cap U_p) = \left(\R^k\times \{0\}\right)\cap W_p$;
        \item for each $Y\in\S$ with $X < Y$ there exists a non-empty conical subset 
        \begin{equation*}
            Y^{\text{fiber}}_p\subset \R^{n-k}\setminus\{0\}
        \end{equation*}
        such that
        \begin{equation*}
            \theta_p(Y\cap U_p) = \left(\R^k \times Y^{\text{fiber}}_p\right) \cap W_p;
        \end{equation*}
        \item for each $Y\in\S$ with $X \nleq Y$ we have $Y \cap U_p = \emptyset$.
    \end{enumerate}
    A \textbf{conical chart} at $p$ is such data $(U_p, W_p, \theta_p)$.
\end{definition}

\begin{remark}
    Smooth local triviality with conical fibers implies monotonicity of dimension and Whitney~(B) regularity \cite[Proposition~2.24]{karshon2025weinstein}. Every Whitney~(B) regular stratified subspace is \emph{topologically locally trivial} \cite[Corollary~10.6]{mather2012notes}, but not necessarily smoothly locally trivial.
\end{remark}

\begin{definition}\label{definition:zariski_tangent}
    Let $M$ be a manifold and let $(A,\S) \subset M$ be a stratified subspace that is smoothly locally trivial with conical fibers. Let $X\in \S, p\in X$ and $\theta_p:U_p \to W_p$ a conical chart. Denote by $\rho:\R^n \simeq T_0W_p$ the canonical identification given by $\rho(q) = \deriveby{t}{0}tq$. The \textbf{Zariski tangent of $\mathbf{A}$ at $\mathbf{p}$} is
    \begin{align*}
        T^Z_pA & \coloneq \vectorspan\Big\{\left(D\theta_p^{-1}\circ \rho \circ \theta_p\right)(A \cap U_p)\Big\} \\
        &= \vectorspan \Biggl\{\bigcup_{\substack{Y\in \S \\ Y \geq X}}\left(D\theta_p^{-1}\circ \rho \circ \theta_p\right)(Y \cap U_p) \Biggr\} \\
        &= D\theta_p^{-1}\left(\vectorspan\Biggl\{\bigcup_{\substack{Y\in \S \\ Y \geq X}}\rho\left(\R^k \times Y^{\text{fiber}}_p\right)\Biggr\}\right),
    \end{align*}
    where $X_p^{\text{fiber}} = \{0\} \subset \R^{n-k}$.
\end{definition}

\begin{remark}
    Equivalently,
    \begin{equation*}
        T^Z_pA \coloneq \vectorspan{\Biggl\{\deriveby{t}{0}\varphi(t):\:\text{smooth }\varphi:[0,\e) \to A\text{ with }\varphi(0)=p\Biggr\}}.
    \end{equation*}
\end{remark}

\begin{remark}\label{remark:Zariski_tangent_for_more_spaces}
    There is an intrinsic definition of the Zariski tangent, which holds for more general subspaces, using smooth functions on $A$ and derivations; see \cite[Definition~3.3.2]{sniatycki_book_2013}. For a stratified subspace that is smoothly locally trivial with conical fibers, \Cref{definition:zariski_tangent} agrees with the intrinsic definition.
\end{remark}

\begin{notation}\label{notation:strata_skeleton}
    Let $M$ be a manifold and let $(A,\S)$ be a stratified subspace of it. Write
    \begin{align*}
    \S^{<d} &\coloneq \{X\in \S: \dim{X}<d\}, \\
    A^{<d} &\coloneq \bigsqcup_{X\in\S^{<d}}X \\
    \end{align*}
    and similarly for $\S^d, \S^{\geq d}$ and $A^{\geq d}$. Write
    \begin{equation*}
        M^{\geq d} = M \setminus A^{<d}.
    \end{equation*}
\end{notation}

Recall that we require a stratified subspace $A$ to be closed in $M$.

\begin{remark}\label{remark:closedness_of_strata}
    If $(A,\S)$ has monotonicity of dimension then
    \begin{enumerate}
        \item $A^{\leq d}$ are closed in $A$;
        \item $A^{\geq d}$ are open in $A$;
        \item $A^d$ and $A^{\geq d}$ are closed in $M^{\geq d}$ and in $A^{\geq d}$;
        \item $A^{\leq d}$ is closed in $M$.
    \end{enumerate}
\end{remark}

\subsection{Lagrangian stratified subspaces}

Let $(M^{2n}, \w)$ be a symplectic manifold and $(A, \S)$ a stratified subspace of it.

\begin{definition}\label{definition:isotropic_and_coisotropic}
    $(A, \S)$ is \textbf{isotropic} if every $X\in \S$ is isotropic. 
    It is \textbf{coisotropic} if for each $p\in A$, the Zariski tangent space $T^Z_pA \subset T_pM$ is coisotropic.
    It is \textbf{Lagrangian} if it is isotropic and coisotropic.
\end{definition}

Assume that $(A, \S)$ is smoothly locally trivial with conical fibers.

\begin{remark}
    The stratified subspace $(A, \S)$ is Lagrangian if and only if the union of the Lagrangian strata is dense in $A$ \cite[Lemma~2.32]{karshon2025weinstein}.
\end{remark}

\begin{lemma}\label{lemma:isotropic_symplectic_normal}
    Assume that $(A,\S)$ is isotropic. Then for all $X\in \S$ and $p\in X$ we have
    \begin{equation*}
        T^Z_pA \subset {\left(T_pX\right)}^{\w}.
    \end{equation*}
\end{lemma}
\begin{proof}
    Let $\theta_p:U_p \to W_p$ be a conical chart. It is enough to show that for every $Y\in \S$ with $X \leq Y$ we have $\left(D\theta_p^{-1}\circ \rho \circ \theta_p\right)(Y \cap U_p) \subset {\left(T_pX\right)}^{\w}$, with $\rho$ as in \Cref{definition:zariski_tangent}.

    Shrink $W_p$ to a ball, so that radial paths are contained in $W_p$. Let $q_1\in Y \cap U_p$ and write
    \begin{equation*}
        q_{t} \coloneq \theta_p^{-1}\left(t\theta_p(q_1)\right), \quad t\in [0,1],
    \end{equation*}
    and
    \begin{equation*}
        v_{t} \coloneq D\theta_p^{-1} \left(\deriveby{s}{t}s\theta_p(q_1)\right), \quad t\in [0,1].
    \end{equation*}
    For $t\in (0,1]$, conicality implies $v_t \in T_{q_{t}}Y$.
    We have $q_0 = p$ and $v_0 = \left(D\theta_p^{-1}\circ \rho \circ \theta_p\right)(q_1)$.
    
    Let $u_0 \in T_pX$. By the local form, there exist $u_t \in T_{q_{t}}Y$ with $\lim_{t\to 0}u_t = u_0$. Since $Y$ is isotropic, $\w(v_t, u_t) = 0$, and taking $t\to 0$ we obtain $\w(v_0, u_0) = 0$. It follows that ${v_0 = \left(D\theta_p^{-1}\circ \rho \circ \theta_p\right)(q_1) \in {\left(T_pX\right)}^{\w}}$.
\end{proof}

\begin{definition}\label{definition:strongly_coisotropic}
    $(A, \S)$ is \textbf{strongly coisotropic} if it is coisotropic and for each non-closed stratum $X\in \S$ and $p\in X$ we have
    \begin{equation*}
        {\left(T^Z_pA\right)}^{\w} \subset T_pX.
    \end{equation*}
\end{definition}

\begin{remark}
    Using \Cref{lemma:isotropic_symplectic_normal}, a Lagrangian $(A, \S)$ is strongly coisotropic if and only if for each non-closed stratum $X\in \S$ and $p\in X$ we have
    \begin{equation}
        {\left(T^Z_pA\right)}^{\w} = T_pX.
    \end{equation}
\end{remark}

\begin{definition}\label{definition:conical_lagrangian}
    A stratified subspace $(A, \S)$ of $(M, \w)$ is \textbf{conical Lagrangian} if it is \begin{enumerate}
        \item smoothly locally trivial with conical fibers,
        \item Lagrangian, and
        \item strongly coisotropic.
    \end{enumerate}
\end{definition}

\begin{definition}\label{definition:fit_conical_chart}
    Assume $(A, \S)$ is isotropic. Let $X^k\in \S$ and $p\in X$. A chart
    \begin{equation*}
        \theta_p:U_p \to W_p \subset \R^k \times \R^{2n-2k} \times \R^k
    \end{equation*}
    centered at $p$ is a \textbf{conical chart fit to $\mathbf{\w}$} if
    \begin{enumerate}
        \item\label{property:fit_conical_chart_X} $\theta_p(X\cap U_p) = \left(\R^k\times \{0\} \times \{0\}\right)\cap W_p$;
        \item\label{property:fit_conical_chart_symplectic_orthogonal} writing $X_W \coloneq \theta_p(X\cap U_p)$ and $\w_W \coloneq {\left(\theta_p^{-1}\right)}^*\w$, we have
        \begin{equation*}
            {\left(TX_W\right)}^{\w_W} = T\left(\R^k \times \R^{2n-2k} \times \{0\}\right)\Big\lvert_{X_W};
        \end{equation*}
        \item\label{property:fit_concial_chart_Y_fibers} for each $Y\in\S$ with $X < Y$ there exists a non-empty conical subset 
        \begin{equation*}
            Y^{\text{fiber}}_p\subset \R^{2n-2k}\setminus\{0\}
        \end{equation*}
        such that
        \begin{equation*}
            \theta_p(Y\cap U_p) = \left(\R^k \times Y^{\text{fiber}}_p \times \{0\}\right) \cap W_p;
        \end{equation*}
        \item\label{property:fit_conical_chart_distinct_Ys} for each $Y\in\S$ with $X \nleq Y$ we have $Y \cap U_p = \emptyset$.
    \end{enumerate}
\end{definition}

\begin{proposition}\label{proposition:fit_conical_chart_weighted_coordinates}
    Assume $(A, \S)$ is isotropic. Let $X^k\in \S$ and $p\in X$, and let
    \begin{equation*}
        \theta_p:U_p \to W_p \subset \R^k \times \R^{2n-2k} \times \R^k
    \end{equation*}
    be a conical chart fit to $\w$.
    Let 
    \begin{equation*}
        (x,y,z) = \left(x_1, \ldots, x_k, y_1, \ldots, y_{2n - 2k}, z_1, \ldots, z_k\right)
    \end{equation*}
    be product coordinates on $\R_x^k \times \R_y^{2n-2k} \times \R^k_z$.
    Then $(x,y,z)$ are weighted with respect to the isotropic weighting of $X_W$ (\Cref{remark:weighted_coordinates}). The $x$ coordinates have weight $0$, the $y$ coordinates have weight $1$, and the $z$ coordinates have weight $2$.
\end{proposition}
\begin{proof}
    Follows from the definitions.
\end{proof}

\begin{lemma}
    Assume $(A, \S)$ is isotropic.
    Then for every $X\in \S$ and $p\in X$ there exists a conical chart fit to $\w$.
\end{lemma}
\begin{proof}
    Let
    \begin{equation*}
        \theta_p':U_p \to W_p \subset \R^k \times \R^{2n-k}
    \end{equation*}
    be a conical chart at $p$. 
    Write $A_W \coloneq \theta_p'(A \cap U_p)$ and $X_W \coloneq \theta_p'(X\cap U_p)$. 
    By the definition of a coordinate chart, $X_W = \left( \R^k\times \{0\}\right)\cap W_p$ and there exists a conical subset $A^{\text{fiber}}_p \subset \R^{2n-k}$ such that $A_W = \left(\R^k \times A^{\text{fiber}}_p\right) \cap W_p$. Shrink $W_p$ so that $W_p = B^k \times B^{2n-k}$ is the product of two balls, and identify $X_W$ with $B^k \times \{0\}$. Consider $W_p$ with the symplectic form $\w_W \coloneq {\left({\left(\theta_p'\right)}^{-1}\right)}^*\w$.

    For each $q\in X_W$, let $O_q \subset \R^{2n-k}$ be the $(2n-2k)$-dimensional linear subspace such that
    \begin{equation*}
        \left(T_q X_W\right)^{\w_W} = T_q\left(X_W \times O_q\right).
    \end{equation*}
    Let $O_{X_W}$ be the vector subbundle of $X_W \times \R^{2n-k} \to X_W$ whose fiber over $q\in X_W$ is $\{q\}\times O_q$.
    By \Cref{lemma:isotropic_symplectic_normal}, we have $X_W \times \vectorspan\left(A^{\text{fiber}}_p\right) \subset O_{X_W}$.

    Since $X_W$ is contractible, we obtain a smooth decomposition
    \begin{equation*}
        X_W \times \R^{2n-k} \simeq \left(X_W \times \vectorspan\left(A^{\text{fiber}}_p\right)\right) \oplus \frac{O_{X_W}}{X_W \times \vectorspan\left(A^{\text{fiber}}_p\right)} \oplus \frac{X_W \times \R^{2n-k}}{O_{X_W}}
    \end{equation*}
    of the bundle $X_W \times \R^{2n-k} \to X_W$ into trivial subbundles.
    Writing $l = \dim{\vectorspan\left(A^{\text{fiber}}_p\right)}$, it follows that there exists a bundle isomorphism
    \begin{equation*}
        \Theta:X_W \times \R^{2n-k} \to X_W \times \R^l \times \R^{2n-2k - l} \times \R^{k}
    \end{equation*}
    that
    \begin{enumerate}[label=(\alph*), ref=\alph*]
        \item\label{property:big_theta_symplectic_orthogonal} restricts to an isomorphism of $O_{X_W}$ to $X_W \times \R^l \times \R^{2n-2k - l}  \times \{0\}$ and
        \item\label{property:big_theta_A_fiber}  restricts to an isomorphism of $X_W \times \vectorspan\left(A^{\text{fiber}}_p\right)$ to $X_W \times \R^l \times \{0\} \times \{0\}$ of the form $\Id_{X_W} \times F$, where $F$ is a vector space isomorphism $\vectorspan\left(A^{\text{fiber}}_p\right) \to \R^l$. 
    \end{enumerate}
    
    We claim that composing $\Theta$ with $\theta_p'$ yields the required conical chart fit to $\w$.
    Indeed, property \eqref{property:fit_conical_chart_distinct_Ys} of \Cref{definition:fit_conical_chart} follows from the same property of $\theta_p'$. Property \eqref{property:fit_conical_chart_X} follows from the fact that $\Theta$ is a bundle isomorphism. Property \eqref{property:fit_conical_chart_symplectic_orthogonal} follows from property \eqref{property:big_theta_symplectic_orthogonal} of $\Theta$. Property \eqref{property:fit_concial_chart_Y_fibers} follows from property \eqref{property:big_theta_A_fiber} of $\Theta$, where the form $\Id_{X_W}\times F$ is required for the triviality of the image of a stratum.
\end{proof}

\begin{definition}
    Let $U \subset M$ be an open subset. A vector field $Z\in \X\left(U\right)$ is \textbf{tangent to $\mathbf{\S}$} if it is tangent to $Y\cap U$ for each $Y\in \S$ with $Y\cap U \neq \emptyset$.
\end{definition}

\begin{lemma}\label{lemma:local_weighted_tangential_euler_like}
    Assume $(A, \S)$ is isotropic.
    Then for every $X\in \S$ and $p\in X$ there exist a neighbourhood $U_p$ of $p$ in $M$ and a vector field $\E_p \in \X(U_p)$ such that the following holds.
    \begin{enumerate}
        \item For each $Y\in \S$, if $X \nleq Y$ then $Y \cap U_p = \emptyset$.
        \item $\E_p$ is tangent to $\S$.
        \item $\E_p$ is Euler-like for the isotropic weighting of $X\cap U_p$.
    \end{enumerate}
\end{lemma}
\begin{proof}
    Let $\theta_p:U_p \to W_p \subset \R^k \times \R^{2n-2k} \times \R^k$ be a conical chart fit to $\w$.
    Consider $W_p$ with the symplectic form $\w_W \coloneq {\left(\theta_p^{-1}\right)}^*\w$ and write $A_W \coloneq \theta_p(A \cap U_p)$, $X_W \coloneq \theta_p(X\cap U_p)$ and $Y_W \coloneq \theta_p\left(Y \cap U_p\right)$ for $Y\in \S$ with $X<Y$. Let
    \begin{equation*}
        (x,y,z) = \left(x_1, \ldots, x_k, y_1, \ldots, y_{2n - 2k}, z_1, \ldots, z_k\right)
    \end{equation*}
    be product coordinates on $\R_x^k \times \R_y^{2n-2k} \times \R^k_z$. Then, by \Cref{proposition:fit_conical_chart_weighted_coordinates}, these coordinates are weighted with respect to the isotropic weighting of $X_W$. By the definition of a conical chart fit to $\w$, we have $A_W \subset \{ z=0\}$.

    Let $\E_W\in \X(W_p)$ be given by
    \begin{equation*}
        \E_W(x,y,z) = \sum_{i=1}^{2n - 2k} y_i \del{y_i} + \sum_{i=1}^{k} 2z_i \del{z_i}.
    \end{equation*}
    It is Euler-like for the isotropic weighting along $X_W$.
    Restricted to $\{ z=0\}$, its flow is given by $(x,y,0) \mapsto (x, \exp(t)\cdot y, 0)$. By \Cref{definition:fit_conical_chart}\eqref{property:fit_concial_chart_Y_fibers}, the vector field $\E_W$ is tangent to $Y_W$.

    Finally, $U_p$ and $\E_p \coloneq {\left(\theta_p^{-1}\right)}_*\E_W \in \X(U_p)$ have the required properties.
\end{proof}

\begin{theorem}\label{theorem:Euler_around_stratum}
    Let $(A, \S)$ be a conical Lagrangian stratified subspace (\Cref{definition:conical_lagrangian}) of $(M, \w)$. Then for every $X\in \S$ there exists a neighbourhood $U_X$ of $X$ in $M$ and a vector field $\E_X\in \X(U_X)$ such that the following holds.
    \begin{enumerate}
        \item For each $Y\in \S$, if $X \nleq Y$ then $Y \cap U_X = \emptyset$.
        \item $\E_X$ is tangent to $\S$.
        \item $\left(\E_X, U_X\right)$ is a symplectic tubular neighbourhood of $X$ in $\left(M, \w\right)$, i.e., $\E_X$ is Euler-like for the isotropic weighting and symplectically expanding.
    \end{enumerate}
\end{theorem}
\begin{proof}
    For each $p\in X$, let $U_p$ and $\E_p \in \X(U_p)$ be as in \Cref{lemma:local_weighted_tangential_euler_like}. Write
    \begin{equation*}
        U_X' \coloneq \bigcup_{p\in X} U_p.
    \end{equation*}
    By the properties of $U_p$, for each $Y\in \S$, if $X \nleq Y$ then $Y \cap U_X' = \emptyset$.

    Using paracompactness, there exists an index subset $I\subset X$ and a partition of unity ${\{\varphi_p:U_X' \to [0,1]\}}_{p\in I}$  subordinate to ${\{U_p\}}_{p\in I}$. By \Cref{lemma:convexity_of_euler_like}, the vector
    \begin{equation*}
        \E_X' \coloneq \sum_{p\in I}\varphi_p\E_p \in \X(U_X')
    \end{equation*}
    is Euler-like for the isotropic weighting along $X$. By the properties of $\E_p$, for each $Y\in \S$ with $X < Y$, the vector field $\E_X'$ is tangent to $Y\cap U_X'$.

    Applying \Cref{theorem:euler_like_graded_bundle_nbhd}, let $U_X \subset U_X'$ be the weighted tubular neighbourhood induced by $\E_X'$ and let $\kappa_{\E_X'}$ be the induced homothety. Write
    \begin{equation*}
        \alpha \coloneq \int_0^1 \frac{1}{t}{\left(\kappa_{\E_X'}^t\right)}^*\i_{\E_X'}\w\ dt,
    \end{equation*}
    and let $\E_X\in \X(U_X)$ be the vector field defined by $\i_{\E_X}\w = 2\alpha$. By \Cref{lemma:meinrenken_trick}, the vector field $\E_X$ is Euler-like for the isotropic weighting along $X$ and symplectically expanding.

    Let $Y\in \S$ with $X<Y$. We prove that $\E_X$ is tangent to $Y\cap U_X$.
    Using that $\E_X'$ is tangent to $Y$ and \Cref{lemma:isotropic_symplectic_normal}, the $1$-form $\i_{\E_X'}\w$ vanishes on $T^ZA\Big\lvert_Y$.
    Moreover, since $\E_X'$ preserves $A$, for every $t\in [0,1]$, the map $\kappa_{\E_X'}^t$ preserves $A$ and thus $D\kappa_{\E_X'}^t$ preserves $T^ZA$. 
    It follows that the $1$-form ${\left(\kappa_{\E_X'}^t\right)}^*\i_{\E_X'}\w$ vanishes on $T^ZA\Big\lvert_Y$ for every $t\in [0,1]$, and therefore so does $\alpha$. 
    Using the definition of $\E_X$ and the strongly coisotropic assumption, for every $p\in Y\cap U_X$ we have
    \begin{equation*}
        \E_X(p) \in {\left(T_p^ZA\right)}^\w \subset T_pY.
    \end{equation*}

    Finally, applying \Cref{theorem:euler_like_graded_bundle_nbhd} and shrinking $U_X$ accordingly yields the required result.
\end{proof} 
\section{Proof of Theorem \ref{thm:liouville_around_stratified}}\label{section:inductive_construction}
In this section we prove \Cref{thm:liouville_around_stratified}.
Let $(M,\w)$ be a symplectic manifold and let $(A, \S)$ be a compact conical Lagrangian stratified subspace of it.
We construct a Weinstein subdomain $\left(W, \w, Z, h\right)$ of $(M,\w)$ whose skeleton is $A$, using ascending recursion on the dimension of strata. 
Let $d_{\min} \in \Z_{\geq 0}$ be the minimal dimension of a stratum.
We use \Cref{notation:strata_skeleton}.

\underline{Assumption for construction step $d$}:
There exist a neighbourhood $W^{\leq (d-1)}$ of $A^{\leq (d-1)}$ in $M$ with a smooth boundary, a vector field $Z^{\leq (d-1)} \in \X\left(W^{\leq (d-1)}\right)$, and a smooth function $h^{\leq (d-1)}\in C^\infty\left(W^{\leq (d-1)}\right)$ such that
\begin{equation*}
    \left(W^{\leq (d-1)}, \w, Z^{\leq (d-1)}, h^{\leq (d-1)}\right)
\end{equation*}
is a Weinstein subdomain of $(M, \w)$ whose skeleton is $A^{\leq (d-1)}$, and such that $Z^{\leq (d-1)}$ is tangent to $\S$.

\underline{Construction step $d_{\min}$}:
Applying \Cref{theorem:Euler_around_stratum} for every stratum of dimension $d_{\min}$ and potentially shrinking the neighbourhoods, we obtain disjoint symplectic tubular neighbourhoods
\begin{equation*}
    {\left\{\left(\E_X, U_X\right)\right\}}_{X\in \S^{d_{\min}}}
\end{equation*}
of $X\in \S^{d_{\min}}$ such that $\E_X$ are tangent to $\S$. Let $W_X \subset U_X$ be compact neighbourhoods of $X\in \S^{d_{\min}}$ with smooth boundaries such that $\E_X$ is outward transversal to $\partial W_X$. Write
\begin{equation*}
    W^{\leq d_{\min}} \coloneq \bigsqcup_{X\in \S^{d_{\min}}}W_X,
\end{equation*}
and let $Z^{\leq d_{\min}}$ be the vector field defined by $Z^{\leq d_{\min}}(p) = \frac{1}{2}\E_X(p)$ for $p\in W_X$.
Finally, let $h^{\leq d_{\min}}:W^{\leq d_{\min}} \to \R_{\geq 0}$ be a smooth function that restricts on $W_X$ to a distance-squared-like function along $X$ that is compatible with $\E_X$ (\Cref{definition:distance_squared_like_compatible}). By \Cref{theorem:weinstein_around_isotropic_submanifold}, the data
\begin{equation*}
    \left(W^{\leq d_{\min}}, \w, Z^{\leq d_{\min}}, h^{\leq d_{\min}}\right)
\end{equation*}
is Weinstein, and $A^{\leq d_{\min}}$ is its skeleton.

\underline{Construction step $d\geq d_{\min} + 1$}:
Our strategy is the following:
\begin{enumerate}
    \item Construct disjoint symplectic tubular neighbourhoods
    \begin{equation*}
        \left(\E_X, W_X\right)\quad ,X \in \S^d
    \end{equation*}
    of $X\in \S^d$ in $(M, \w)$, such that $\E_X$ is tangent to $\S$ and near $\partial W^{\leq (d-1)}$ we have $[Z^{\leq (d-1)}, \E_X] = 0$.
    \item Possibly shrinking $W^{\leq (d-1)}$, change $h^{\leq (d-1)}:W^{\leq (d-1)} \to \R$ such that near $\partial W^{\leq (d-1)}$ we have ${dh^{\leq (d-1)}\left(\E_X\right) = 0}$ for all $X \in \S^d$.
    \item Construct a vector field $Z^{\leq d}$ on a neighbourhood of $A^{\leq d}$ in ${W^{\leq (d-1)} \cup \bigcup_{X \in \S^d}W_X}$ such that $\L_{\left(Z^{\leq d}\right)}\w = \w$ and $Z^{\leq d}$ is tangent to $\S$.
    \item For each $X \in \S^d$, construct a distance-squared-like function $h_X$ on $W_X$ with special properties ensuring $dh_X\left(Z^{\leq d}\right) > 0$ away from $X$.
    \item Use $h^{\leq (d-1)}$ and ${\{h_X\}}_{X\in \S^d}$ to construct a neighbourhood $W^{\leq d}$ of $A^{\leq d}$ with a smooth boundary, making $\left(W^{\leq d}, \w, Z^{\leq d}\right)$ a Liouville domain.
    \item Prove that $A^{\leq d}$ is the skeleton of $\left(W^{\leq d}, \w, Z^{\leq d}\right)$.
    \item Use the functions $h^{\leq (d-1)}$ and ${\{h_X\}}_{X\in \S^d}$ to construct $h^{\leq d}:W^{\leq d} \to \R$, and prove that $\left(W^{\leq d}, \w, Z^{\leq d}, h^{\leq d}\right)$ is pre-Weinstein.
    \item Prove that $\left(W^{\leq d}, \w, Z^{\leq d}, h^{\leq d}\right)$ is Weinstein.
\end{enumerate}

\subsection{Constructing \texorpdfstring{$\E_X$}{EX}}

Applying \Cref{lemma:adjusting_weinstein_domains}, we can assume that $h^{\leq (d-1)}$ is adjusted to $\left(W^{\leq (d-1)}, Z^{\leq (d-1)}\right)$.
Write $b\coloneq \max_{W^{\leq(d-1)}} h^{\leq (d-1)}$ and let
\begin{equation*}
    {\left(h^{\leq (d-1)}\right)}^{-1}(b- 2a, b] \simeq \partial W^{\leq (d-1)} \times (b- 2a, b]
\end{equation*}
be the collar neighbourhood of $\partial W^{\leq(d-1)}$ induced by $(Z^{\leq (d-1)}, h^{\leq (d-1)})$. Potentially shrinking $a$, we assume that there exists a Weinstein domain homotopy of $\left(W^{\leq (d-1)}, \w, Z^{\leq (d-1)}, h^{\leq (d-1)}\right)$ supported away from the collar $\partial W^{\leq (d-1)} \times (b-2a, b]$.
Replacing $h^{\leq (d-1)}$ with $h^{\leq (d-1)} - b + a$, we obtain a collar neighbourhood
\begin{equation*}
    {\left(h^{\leq (d-1)}\right)}^{-1}(-a, a] \simeq \partial W^{\leq (d-1)} \times (-a, a]
\end{equation*}
induced by $(Z^{\leq (d-1)}, h^{\leq (d-1)})$. 

In this subsection we prove:
\begin{proposition}\label{proposition:constructing_E_X_main_prop}
    Let $0 < \delta < a$. There exist symplectic tubular neighbourhoods
    \begin{equation*}
        \left(\E_X, W_X\right),\quad X \in \S^d
    \end{equation*}
    in $(M, \w)$ such that ${\{W_X\}}_{X\in \S^d}$ are disjoint and for every $X \in \S^d$, the vector field $\E_X$ is tangent to $\S$ and in $W_X \cap \left(\partial W^{\leq (d-1)} \times (-a + \delta, a - \delta)\right)$ we have $[Z^{\leq (d-1)}, \E_X] = 0$.
\end{proposition}

By local finiteness of $\S$ and \Cref{remark:closedness_of_strata}, there exist neighbourhoods $U_X$ of $X\in \S^d$ in $M^{\geq d} = M \setminus A^{\leq (d-1)}$ such that
\begin{equation}\label{equation:disjoint_X_nbhds}
    \forall X, Y \in \S^d:\: X\neq Y \implies \cl_{M^{\geq d}}\left(U_X\right) \cap \cl_{M^{\geq d}}\left(U_Y\right) = \emptyset,
\end{equation}
where $\cl_{A}(B)$ denotes the closure of $B$ in $A$.

Let $X \in \S^d$.

\begin{proposition}\label{proposition:Z_leq_d_1_filtration_degree}
    The vector field $Z^{\leq (d-1)}$ has filtration degree $0$ with respect to the isotropic weighting on $X \cap W^{\leq (d-1)}$.
\end{proposition}
\begin{proof}
    Since $Z^{\leq (d-1)}$ is tangent to $X$ and has $\L_{Z^{\leq (d-1)}}\w = \w$, it preserves the bundle ${\left(TX\right)}^\w\Big\lvert_{X \cap W^{\leq (d-1)}} \to X \cap W^{\leq (d-1)}$. By \Cref{lemma:forms_and_vector_field_filtration_desc}, it has filtration degree $0$.
\end{proof}

\begin{proposition}\label{proposition:euler_like_convex_construction}
    Let $0 < \delta_0 < a$.
    There exist a neighbourhood $W_X^0$ of $X$ in $U_X$ and a vector field ${\E_X^0 \in \X\left(W_X^0\right)}$ that
    \begin{enumerate}
        \item is Euler-like with respect to the isotropic weighting of $X$,
        \item is tangent to $\S$, and
        \item has $dh^{\leq (d-1)}\left(\E_X^0\right) = 0$ in $W_X^0 \cap \left(\partial W^{\leq (d-1)} \times [-a+\delta_0, a - \delta_0]\right)$.
    \end{enumerate}
\end{proposition}
\begin{proof}
    Applying \Cref{theorem:Euler_around_stratum}, there exist a neighbourhood $W_X^0$ of $X$ in $U_X$ and a vector field ${\widetilde{\E}_X^0 \in \X\left(W_X^0\right)}$ that is Euler-like with respect to the isotropic weighting of $X$ and tangent to $\S$.

    Let $\rho:W_X^0 \to [0,1]$ be a smooth cutoff function that is identically $1$ on the closed set ${W_X^0 \cap \left(\partial W^{\leq (d-1)} \times [-a+\delta_0, a - \delta_0]\right)}$ and identically $0$ outside $W_X^0 \cap \left(\partial W^{\leq (d-1)} \times (-a, a)\right)$. Then the vector field $\E_X^0 \in \X\left(W_X^0\right)$ defined by
    \begin{equation*}
        \E_X^0 \coloneq \widetilde{\E}_X^0 - \rho \cdot dh^{\leq (d-1)}\left(\widetilde{\E}_X^0\right) \cdot Z^{\leq (d-1)}
    \end{equation*}
    is well-defined, because $\rho$ vanishes outside $W^{\leq (d-1)}$.

    By \Cref{proposition:Z_leq_d_1_filtration_degree} and since the function $dh^{\leq (d-1)}\left(\widetilde{\E}_X^0\right)$ vanishes on $X$, the vector field $dh^{\leq (d-1)}\left(\widetilde{\E}_X^0\right) \cdot Z^{\leq (d-1)}$ has filtration degree $1$. Therefore, \Cref{lemma:euler_plus_some_of_weight_1} implies that $\E_X^0$ is also Euler-like with respect to the isotropic weighting of $X$.
    
    In ${W_X^0 \cap \left(\partial W^{\leq (d-1)} \times [-a+\delta_0, a - \delta_0]\right)}$, we have
    \begin{equation*}
        dh^{\leq (d-1)}\left(\E_X^0\right) = dh^{\leq (d-1)}\left(\widetilde{\E}_X^0\right) - dh^{\leq (d-1)}\left(\widetilde{\E}_X^0\right) \cdot \underbrace{dh^{\leq (d-1)}\left(Z^{\leq (d-1)}\right) }_1 = 0.
    \end{equation*}
    Lastly, since $\widetilde{\E}_X^0$ and $Z^{\leq (d-1)}$ are tangent to $\S$, so is $\E_X^0$.
\end{proof}

Denote by $\pi:\partial W^{\leq (d-1)} \times (-a, a) \to \partial W^{\leq (d-1)}$ the projection to the first coordinate. Let $X^\partial \coloneq X\cap \partial W^{\leq (d-1)}$. It is a smooth submanifold of $\partial W^{\leq (d-1)}$. Since $Z^{\leq (d-1)}$ is tangent to $X$, we have
\begin{equation*}
    X \cap {\left(h^{\leq (d-1)}\right)}^{-1}(-a, a] = X^\partial \times (-a, a].
\end{equation*}

\begin{proposition}\label{proposition:euler_like_conjugation_construction}
    Let $0 < \delta_1 < a$.
    There exist a neighbourhood $W_X^1$ of $X$ in $U_X$ and a vector field ${\E_X^1 \in \X\left(W_X^1\right)}$ that
    \begin{enumerate}
        \item is Euler-like with respect to the isotropic weighting of $X$,
        \item is tangent to $\S$, and
        \item satisfies
        \begin{enumerate}
            \item $[Z^{\leq (d-1)}, \E_X^1] = 0$ and
            \item $dh^{\leq (d-1)}\left(\E_X^1\right) =0$
        \end{enumerate}
        in $W_X^1 \cap \left(\partial W^{\leq (d-1)} \times [-a+\delta_1, a - \delta_1]\right)$.
    \end{enumerate}
\end{proposition}
\begin{proof}
    Let $\delta_0 > 0$ with $\delta_0 < \delta_1$ and apply \Cref{proposition:euler_like_convex_construction} with $\delta_0$ to obtain $W_X^0$ and $\E_X^0$.
    Write
    \begin{equation*}
        A_X \coloneq \bigcap_{s\in [-a+\delta_0, a - \delta_0]}\pi\left(W_X^0 \cap \left(\partial W^{\leq (d-1)} \times \{s\}\right)\right).
    \end{equation*}
    Since $[-a+\delta_0, a - \delta_0]$ is compact, the map $\pi\Big\lvert_{\partial W^{\leq (d-1)} \times [-a + \delta_0, a - \delta_0]}$ is closed. Therefore, the subset
    \begin{equation*}
        \pi\left(\partial W^{\leq (d-1)} \times [-a+\delta_0, a - \delta_0] \setminus W_X^0\right) = \partial W^{\leq (d-1)} \setminus A_X
    \end{equation*}
    is closed, thus $A_X$ is open. Since $Z^{\leq (d-1)}$ is tangent to $X$, the subset $A_X$ is an open neighbourhood of $X^\partial$ in $\partial W^{\leq (d-1)}$.
    In particular, using the fact that $Z^{\leq (d-1)}$ is tangent to $X$, the subset $A_X \times  (-a+\delta_0, a - \delta_0)$ is an open neighbourhood of $X^\partial \times (-a+\delta_0, a - \delta_0)$ in $\partial W^{\leq (d-1)} \times (-a+\delta_0, a - \delta_0)$, and is contained in $W_X^0$ by construction.

    Using \Cref{proposition:Z_leq_d_1_filtration_degree} and $dh^{\leq (d-1)}\left(\E_X^0\right) = 0$ in $A_X \times (-a+\delta_0, a - \delta_0)$, apply \Cref{lemma:conjugating_euler_likes} to obtain a vector field
    \begin{equation*}
        \widetilde{\E}_X^1\in \X\left(A_X \times (-a+\delta_0, a - \delta_0)\right)
    \end{equation*}
    that is Euler-like for the isotropic weighting along $X^\partial \times (-a+\delta_0, a - \delta_0)$ and satisfies $[Z^{\leq (d-1)}, \widetilde{\E}_X^1] = 0$ and $dh^{\leq (d-1)}\left(\widetilde{\E}_X^1\right) =0$. Moreover, since both $Z^{\leq (d-1)}$ and $\E_X^0$ are tangent to $\S$, so is $\widetilde{\E}_X^1$.

    Let $\delta_0 < \delta_{1/2} <\delta_1 < a$ and write
    \begin{equation*}
        W_X^1 \coloneq \left(A_X \times (-a+\delta_0, a - \delta_0)\right) \cup \left(W_X^0 \setminus \left(\partial W^{\leq (d-1)} \times [-a+\delta_{1/2}, a - \delta_{1/2}]\right)\right),
    \end{equation*}
    which is a neighbourhood of $X$ in $W_X^0$ such that $A_X \times [-a+\delta_1, a - \delta_1]$ is a closed subset of $W_X^1$.
    Let $\rho:W_X^1 \to [0,1]$ be a smooth cutoff function that is identically $1$ on $A_X \times [-a+\delta_1, a - \delta_1]$ and identically $0$ outside $A_X \times (-a+\delta_0, a - \delta_0)$. Then the vector field $\E_X^1 \in \X\left(W_X^1\right)$ defined by
    \begin{equation*}
        \E_X^1 \coloneq \rho \cdot \widetilde{\E}_X^1 + (1-\rho)\cdot \E_X^0
    \end{equation*}
    is well-defined and satisfies the required properties.
\end{proof}

\begin{proposition}\label{proposition:final_euler_construction}
    Let $0 < \delta < a$.
    There exist a neighbourhood $W_X$ of $X$ in $U_X$ and a vector field $\E_X\in \X\left(W_X\right)$ such that
    \begin{enumerate}
        \item $\left(\E_X, W_X\right)$ is a symplectic tubular neighbourhood,
        \item $\E_X$ is tangent to $\S$, and
        \item $[Z^{\leq (d-1)}, \E_X] = 0$ in $W_X \cap \left(\partial W^{\leq (d-1)} \times [-a+\delta, a - \delta]\right)$.
    \end{enumerate}
\end{proposition}
\begin{proof}
    Let $W_X^1,\E_X^1$, and $\delta_1 = \delta$ be as in \Cref{proposition:euler_like_conjugation_construction}. Potentially shrinking $W_X^1$, we assume that $W_X^1$ is star-shaped with respect to $\E_X^1$.

    Applying \Cref{lemma:meinrenken_trick}, we obtain a vector field $\E_X\in \X\left(W_X^1\right)$ defined by
    \begin{equation}\label{equation:E_X_def}
        \i_{\E_X}\w \coloneq 2\int_0^1 \frac{1}{t}{\left(\kappa_{\E_X^1}^t\right)}^*\i_{\E_X^1}\w\ dt
    \end{equation}
    which is Euler-like for the isotropic weighting along $X$ and symplectically expanding. Let $W_X \subset W_X^1$ be the weighted tubular neighbourhood induced by $\E_X$.

    The vector field $\E_X$ is tangent to $\S$. Indeed, this follows as in the proof of \Cref{theorem:Euler_around_stratum}, using \Cref{equation:E_X_def} and the strongly coisotropic assumption.

    It remains to prove that $[Z^{\leq (d-1)}, \E_X] = 0$ in $W_X \cap \left(\partial W^{\leq (d-1)} \times [-a+\delta, a - \delta]\right)$. Note that by
    \begin{equation*}
        \L_{Z^{\leq (d-1)}}\i_{\E_X}\w = \i_{[Z^{\leq (d-1)}, \E_X]}\w + \i_{\E_X}\L_{Z^{\leq (d-1)}}\w= \i_{[Z^{\leq (d-1)}, \E_X]}\w + \i_{\E_X}\w
    \end{equation*}
    and the fact that $\w$ is non-degenerate, it is enough to prove that $\L_{Z^{\leq (d-1)}}\i_{\E_X}\w = \i_{\E_X}\w$ in $W_X \cap \left(\partial W^{\leq (d-1)} \times [-a+\delta, a - \delta]\right)$.

    Let $p \in W_X \cap \left(\partial W^{\leq (d-1)} \times [-a+\delta, a - \delta]\right)$. By construction, for all ${t \in (0,1]}$, we have 
    \begin{equation*}
        \kappa^t_{\E_X^1}(p) \in W^1_X \cap \left(\partial W^{\leq (d-1)} \times [-a+\delta, a - \delta]\right).
    \end{equation*}
    Moreover, since $[Z^{\leq (d-1)}, \E_X^1] = 0$ in $W^1_X \cap \left(\partial W^{\leq (d-1)} \times [-a+\delta, a - \delta]\right)$, for every form $\alpha$ we have
    \begin{equation*}
        \left(\L_{Z^{\leq (d-1)}}{\left(\kappa_{\E_X^1}^t\right)}^*\alpha\right)(p) = \left({\left(\kappa_{\E_X^1}^t\right)}^*\L_{Z^{\leq (d-1)}}\alpha\right)(p).
    \end{equation*}
    It follows that
    \begin{align*}
        \left(\L_{Z^{\leq (d-1)}}\i_{\E_X}\w\right)(p)
        &= 2 \int_0^1 \frac{1}{t}\left(\L_{Z^{\leq (d-1)}}{\left(\kappa_{\E_X^1}^t\right)}^*\i_{\E_X^1}\w\right)(p)\ dt \\
        &= 2 \int_0^1 \frac{1}{t}\left({\left(\kappa_{\E_X^1}^t\right)}^*\L_{Z^{\leq (d-1)}}\i_{\E_X^1}\w\right)(p)\ dt \\
        &= 2 \int_0^1 \frac{1}{t}{\left(\kappa_{\E_X^1}^t\right)}^*\left(\i_{[Z^{\leq (d-1)},\E_X^1]}\w + \i_{\E_X^1}\L_{Z^{\leq (d-1)}}\w\right)(p)\ dt \\
        &= 2 \int_0^1 \frac{1}{t}\left({\left(\kappa_{\E_X^1}^t\right)}^*\i_{\E_X^1}\w\right)(p)\ dt \\
        &= \i_{\E_X}\w(p).
    \end{align*}
\end{proof}
\begin{remark}
    The vector field $\E_X$ may no longer preserve $h^{\leq (d-1)}$.
\end{remark}

\begin{proof}[Proof of \Cref{proposition:constructing_E_X_main_prop}]
    Apply \Cref{proposition:final_euler_construction} for all $X\in\S^d$. These neighbourhoods are disjoint by \Cref{equation:disjoint_X_nbhds}.
\end{proof}

\subsection{Changing \texorpdfstring{$h^{\leq (d-1)}$}{h}}

Let $0< \delta < a$ and let ${\left\{\left(\E_X, W_X\right)\right\}}_{X\in \S^d}$ be as in \Cref{proposition:constructing_E_X_main_prop}.

In this subsection we prove:
\begin{proposition}\label{proposition:changing_h_main_prop}
    There exist $\widetilde{W}^{\leq (d-1)} \subset W^{\leq (d-1)}$, a function $\widetilde{h}^{\leq (d-1)}:\widetilde{W}^{\leq (d-1)} \to \R$, and shrinkings $\widetilde{W}_X \subset W_X$ of ${\left\{\left(\E_X, W_X\right)\right\}}_{X\in \S^d}$ such that the following holds.
    \begin{enumerate}
        \item $\left(\widetilde{W}^{\leq (d-1)}, \w, Z^{\leq (d-1)}, \widetilde{h}^{\leq (d-1)}\right)$ is a Weinstein domain whose skeleton is $A^{\leq (d-1)}$.
        \item $\widetilde{h}^{\leq (d-1)}$ is adjusted to $\left(\widetilde{W}^{\leq (d-1)}, Z^{\leq (d-1)}\right)$.
        \item There exists a collar neighbourhood $V$ of $\partial \widetilde{W}^{\leq (d-1)}$ such that for every $X\in \S^d$, in $\widetilde{W}_X \cap V$ we have
        \begin{enumerate}
            \item $[Z^{\leq (d-1)}, \E_X] = 0$ and
            \item $d\widetilde{h}^{\leq (d-1)}\left(\E_X\right) = 0$.
        \end{enumerate}
    \end{enumerate}
\end{proposition}

Our strategy to prove \Cref{proposition:changing_h_main_prop} is to construct $\widetilde{h}^{\leq (d-1)}$ near $\partial W^{\leq (d-1)}$ and then apply \Cref{lemma:patching_functions_near_the_boundary}.
Let $X\in \S^d$. Recall $X^\partial = X\cap \partial W^{\leq (d-1)}$.

\begin{proposition}\label{proposition:O_X_construction_of_h}
    Let $0 < \e < a$.
    There exists a neighbourhood $O_X$ of $X^\partial$ in $\partial W^{\leq (d-1)}$ such that, for all $p\in O_X \times [-a + \e, a-\e] \subset \partial W^{\leq (d-1)} \times (-a, a]$ and $t\in [0,1]$, the following holds.
    \begin{enumerate}
        \item\label{property:p_in_W_X} $p\in W_X$. In particular, $\kappa_{\E_X}^t(p)$ is well-defined.
        \item\label{property:flow_in_W} $\kappa_{\E_X}^t(p) \in W^{\leq (d-1)} \setminus \partial W^{\leq (d-1)}$. In particular, $\left(h^{\leq (d-1)}\circ \kappa^t_{\E_X}\right)(p)$ is well-defined.
        \item\label{property:distance_betweem_hs} $\abs{\left(h^{\leq (d-1)}\circ \kappa^t_{\E_X}\right)(p) - h^{\leq (d-1)}(p)} < \e$.
    \end{enumerate}
\end{proposition}
\begin{proof}
    The subset of points satisfying these conditions is open, and contains the compact subset $X^\partial \times [-a+\e, a-\e]$. By the tube lemma, there exists a neighbourhood $O_X$ of $X^\partial$ in $\partial W^{\leq (d-1)}$ such that every point in $O_X \times [-a+\e, a-\e]$ satisfies these conditions.
\end{proof}

\begin{proposition}\label{proposition:existence_of_h_near_bdry}
    Let $0 < \e < a - \delta$. There exists a function
    \begin{equation*}
        \widetilde{h}^{\leq (d-1)}:\partial W^{\leq (d-1)}  \times (-a + \delta + \e, a - \delta -\e) \to \R
    \end{equation*}
    and shrinkings $\widetilde{W}_X \subset W_X$ of ${\left\{\left(\E_X, W_X\right)\right\}}_{X\in \S^d}$ such that
    \begin{enumerate}
        \item $d\widetilde{h}^{\leq (d-1)}\left(Z^{\leq (d-1)}\right) = 1$,
        \item $\abs{\widetilde{h}^{\leq (d-1)} - h^{\leq (d-1)}} < \e$, and
        \item for every $X \in \S^d$, in the intersection ${\widetilde{W}_X \cap \left(\partial W^{\leq (d-1)}  \times (-a + \delta + \e, a - \delta -\e)\right)}$ we have ${d\widetilde{h}^{\leq (d-1)}\left(\E_X\right) = 0}$.
    \end{enumerate}
\end{proposition}
\begin{proof}
    For every $X\in \S^d$, let $O_X$ be a neighbourhood of $X^\partial$ in $\partial W^{\leq (d-1)}$ as in \Cref{proposition:O_X_construction_of_h} and let $P_X\subset \partial W^{\leq (d-1)}$ be an open subset with
    \begin{equation*}
        X^\partial \subset P_X \subset \overline{P_X} \subset O_X.
    \end{equation*}
    Let $\varphi_X:\partial W^{\leq (d-1)} \to [0,1]$ be a smooth cutoff function that is identically $1$ outside $O_X$ and identically $0$ on $P_X$.
    Recall the projection $\pi:\partial W^{\leq (d-1)} \times (-a, a) \to \partial W^{\leq (d-1)}$ and that ${\{O_X\}}_{X\in \S^d}$ are disjoint. Define $\widetilde{h}^{\leq (d-1)}:\partial W^{\leq (d-1)}  \times (-a + \delta + \e, a - \delta -\e) \to \R$ by
    \begin{equation*}
        \widetilde{h}^{\leq (d-1)}(p) = \begin{cases}
            h^{\leq (d-1)}(p)  & \pi(p)\notin O_X\text{ for all }X\in \S^d \\
            \left(h^{\leq (d-1)}\circ \kappa^{(\varphi_X\circ \pi)(p)}_{\E_X}\right)(p) & \pi(p)\in O_X.
        \end{cases}
    \end{equation*}
    By properties \eqref{property:p_in_W_X} and \eqref{property:flow_in_W} of $O_X$, the function $\widetilde{h}^{\leq (d-1)}$ is well-defined. Since $\kappa^1_{\E_X}$ is the identity and by the properties of $\varphi_X$, the function $\widetilde{h}^{\leq (d-1)}$ is smooth. For $p$ with $\pi(p)\in O_X$, by property \eqref{property:distance_betweem_hs} of $O_X$ we have $\left(h^{\leq (d-1)}\circ \kappa^t_{\E_X}\right)(p) \in (-a + \delta, a -\delta)$ for all $t\in [0,1]$. Since $[Z^{\leq (d-1)}, \E_X] =0$ in $W_X \cap \left(\partial W^{\leq (d-1)} \times [-a+\delta, a - \delta]\right)$, we have
    \begin{equation*}
        D\kappa^{(\varphi_X\circ \pi)(p)}_{\E_X}\left(Z^{\leq (d-1)}\right)(p) = Z^{\leq (d-1)}\left(\kappa^{(\varphi_X\circ \pi)(p)}_{\E_X}(p)\right).
    \end{equation*}
    Therefore, using $d\pi Z^{\leq (d-1)} = 0$, we obtain
    \begin{align*}
        d\widetilde{h}^{\leq (d-1)}\left(Z^{\leq (d-1)}\right)(p)
        &= dh^{\leq (d-1)} \circ D\kappa^{(\varphi_X\circ \pi)(p)}_{\E_X}\left(Z^{\leq (d-1)}(p)\right) \\
        &= dh^{\leq (d-1)} \left(Z^{\leq (d-1)}\right)\left(\kappa^{(\varphi_X\circ \pi)(p)}_{\E_X}(p)\right) \\
        &= 1.
    \end{align*}

    Now let $\widetilde{W}_X \subset W_X$ be shrinkings of ${\left\{\left(\E_X, W_X\right)\right\}}_{X\in \S^d}$ such that
    \begin{equation*}
        \pi\left(\widetilde{W}_X \cap \left(\partial W^{\leq (d-1)}  \times (-a, a)\right)\right) \subset P_X.
    \end{equation*}
    Then in ${\widetilde{W}_X \cap \left(\partial W^{\leq (d-1)}  \times (-a + \delta + \e, a - \delta -\e)\right)}$ we have $\varphi_X \circ \pi \equiv 0$, and therefore
    \begin{equation*}
        \widetilde{h}^{\leq (d-1)} = h^{\leq (d-1)}\circ \kappa^0_{\E_X}.
    \end{equation*}
    It follows that $d\widetilde{h}^{\leq (d-1)}\left(\E_X\right) = 0$.
\end{proof}

\begin{proof}[Proof of \Cref{proposition:changing_h_main_prop}]
    Let $0 < \e < (a - \delta) / 4$ and let
    \begin{equation*}
        \widetilde{h}^{\leq (d-1)}:\partial W^{\leq (d-1)}  \times (-a + \delta + \e, a - \delta -\e) \to \R
    \end{equation*}
    and ${\{\widetilde{W}_X \subset W_X\}}_{X\in \S^d}$ be as in \Cref{proposition:existence_of_h_near_bdry}. Let $\widetilde{a} > 0$ satisfy $(a - \delta) / 2 <\widetilde{a} < a - \delta - 2\e$ and define
    \begin{equation*}
        \widetilde{W}^{\leq (d-1)} = {\left(h^{\leq (d-1)}\right)}^{-1}(-\infty, 0) \cup {\left(\widetilde{h}^{\leq (d-1)}\right)}^{-1}(-\widetilde{a}, \widetilde{a}].
    \end{equation*}
    Then, by $\abs{\widetilde{h}^{\leq (d-1)} - h^{\leq (d-1)}} < \e$ and $\widetilde{a} - \e > 0$, we have
    \begin{equation*}
        {\left(h^{\leq (d-1)}\right)}^{-1}(0) \subset {\left(\widetilde{h}^{\leq (d-1)}\right)}^{-1}(-\widetilde{a}, \widetilde{a}]
    \end{equation*}
    and therefore
    \begin{equation*}
        \partial \widetilde{W}^{\leq (d-1)} = {\left(\widetilde{h}^{\leq (d-1)}\right)}^{-1}(\widetilde{a}),
    \end{equation*}
    which is a regular level set since $d\widetilde{h}^{\leq (d-1)}\left(Z^{\leq (d-1)}\right) = 1$.
    By the choice of the initial collar $\partial W^{\leq (d-1)} \times (-a, a]$, there exists a Weinstein domain homotopy supported away from ${\left(\widetilde{h}^{\leq (d-1)}\right)}^{-1}(-\widetilde{a}, \widetilde{a}]$, so that $\left(\widetilde{W}^{\leq (d-1)}, \w, Z^{\leq (d-1)}, h^{\leq (d-1)}\right)$ is a Weinstein domain.

    Using \Cref{lemma:changing_weinstein_function_near_bdry}, construct a smooth function on $\widetilde{W}^{\leq (d-1)}$, still denoted $\widetilde{h}^{\leq (d-1)}$, agreeing with the previously constructed function on a smaller collar neighbourhood $V$ of $\partial\widetilde{W}^{\leq (d-1)}$, such that $\left(\widetilde{W}^{\leq (d-1)}, \w, Z^{\leq (d-1)}, \widetilde{h}^{\leq (d-1)}\right)$ is a Weinstein domain.
    Since the image of the flow of $Z^{\leq (d-1)}$ at time $-2a$ sends $\widetilde{W}^{\leq (d-1)}$ into ${\left(h^{\leq (d-1)}\right)}^{-1}(-\infty, 0)$, the skeleton of $\widetilde{W}^{\leq (d-1)}$ is $A^{\leq (d-1)}$. By construction, $\widetilde{h}^{\leq (d-1)}$ is adjusted to $\left(\widetilde{W}^{\leq (d-1)}, Z^{\leq (d-1)}\right)$.

    It remains to check that near $\partial \widetilde{W}^{\leq (d-1)}$ we have $d\widetilde{h}^{\leq (d-1)}\left(\E_X\right) = 0$ and $[Z^{\leq (d-1)}, \E_X] = 0$ for every $X\in \S^d$. The equality $d\widetilde{h}^{\leq (d-1)}\left(\E_X\right) = 0$ follows from construction, and the equality $[Z^{\leq (d-1)}, \E_X] = 0$ follows from
    \begin{equation*}
        V \subset {\left(h^{\leq (d-1)}\right)}^{-1}(-a + \delta, a - \delta)
    \end{equation*}
    and $[Z^{\leq (d-1)}, \E_X] = 0$ in $W_X \cap {\left(h^{\leq (d-1)}\right)}^{-1}(-a + \delta, a - \delta)$.
\end{proof}

\subsection{Constructing \texorpdfstring{$Z^{\leq d}$}{Z}}

Applying \Cref{proposition:changing_h_main_prop} and replacing $W^{\leq (d-1)}$ with $\widetilde{W}^{\leq (d-1)}$, the symplectic tubular neighbourhoods $W_X$ with $\widetilde{W}_X$, and the function $h^{\leq (d-1)}$ with a shift of $\widetilde{h}^{\leq (d-1)}$, there exists $c>0$ and a collar neighbourhood
\begin{equation*}
    {\left(h^{\leq (d-1)}\right)}^{-1}(-c, 4c] = \partial W^{\leq (d-1)} \times (-c, 4c]
\end{equation*}
of $\partial W^{\leq(d-1)}$ induced by $(Z^{\leq (d-1)}, h^{\leq (d-1)})$, such that in $W_X \cap \left(\partial W^{\leq (d-1)} \times (-c, 4c]\right)$ we have $dh^{\leq (d-1)}\left(\E_X\right) = 0$ and $[Z^{\leq (d-1)}, \E_X] = 0$.

\begin{lemma}\label{lemma:commuting_liouville_difference}
    Let $(U, \w)$ be a symplectic manifold and let $Z_1, Z_2 \in \X(U)$ be commuting vector fields with $\L_{Z_1}\w = \w$ and $\L_{Z_2}\w = \w$. Write $\beta_i = \i_{Z_i}\w$ for $i=1,2$. Then
    \begin{equation*}
        \beta_1 - \beta_2 = d\left(\w\left(Z_1, Z_2\right)\right).
    \end{equation*}
    In particular, $Z_1 - Z_2 = \eta_{\w\left(Z_1, Z_2\right)}$, where $\eta_{\w\left(Z_1, Z_2\right)}$ is the Hamiltonian vector field of $\w\left(Z_1, Z_2\right)$.
\end{lemma}
\begin{proof}
    \begin{align*}
        d\left(\w\left(Z_1, Z_2\right)\right) &= d\i_{Z_2}\i_{Z_1}\w \\
        &= \L_{Z_2}\i_{Z_1}\w - \i_{Z_2}d\i_{Z_1}\w \\
        &= \underbrace{\i_{[Z_2, Z_1]}\w}_0+ \i_{Z_1}\L_{Z_2}\w - \i_{Z_2}\w \\
        &= \beta_1 - \beta_2.
    \end{align*}
\end{proof}

Let $\rho:\R \to [0,1]$ be a monotonically increasing cutoff function with
\begin{equation}\label{equation:rho_def}
    \begin{aligned}
        &\rho \equiv 0            & \text{ on }&(-\infty, 0], \\
        &\rho \equiv \frac{1}{2}  & \text{ on }&[c, 2c], \\
        \frac{1}{2}\leq &\rho < 1 & \text{ on }&[2c, 3c), \\
        &\rho \equiv 1            & \text{ on }&[3c, \infty),
    \end{aligned}
\end{equation}
let $\rho_h \coloneq \rho \circ h^{\leq (d-1)}$, and extend $\rho_h$ to
\begin{equation*}
    {\left(h^{\leq (d-1)}\right)}^{-1}(-\infty, 0] \cup \bigcup_{X \in \S^d}W_X
\end{equation*}
by setting it to $1$ outside ${\left(h^{\leq (d-1)}\right)}^{-1}(-\infty,3c]$. Let $\eta_{\rho_h}$ be the Hamiltonian vector field of $\rho_h$. Define
\begin{equation*}
    Z^{\leq d} \in \X\left({\left(h^{\leq (d-1)}\right)}^{-1}(-\infty, 0] \cup \bigcup_{X \in \S^d}W_X\right)
\end{equation*}
by
\begin{equation}\label{equation:Z_leq_d_definition}
    Z^{\leq d} = 
    \left(1 - \rho_h\right) Z^{\leq (d-1)} + \rho_h\frac{1}{2}\E_X+ \w\left(\frac{1}{2}\E_X, Z^{\leq (d-1)}\right)\eta_{\rho_h}.
\end{equation}
By \Cref{equation:rho_def}, it is well-defined and smooth even where only one of $Z^{\leq (d-1)}$ or $\E_X$ is defined.
Note that 
\begin{enumerate}
    \item $Z^{\leq d}(p) = Z^{\leq (d-1)}(p)$ for $h^{\leq (d-1)}(p) \leq 0$ and
    \item $Z^{\leq d}(p) = \frac{1}{2}\E_X(p)$ for $p\in W_X \setminus {\left(h^{\leq (d-1)}\right)}^{-1}(-\infty,3c]$.
\end{enumerate}

\begin{proposition}\label{proposition:Z_leq_d_is_Liouville}
    $\L_{Z^{\leq d}}\w = \w$.
\end{proposition}
\begin{proof}
    Since $\L_{Z^{\leq (d-1)}}\w = \w$ and $\L_{\frac{1}{2}\E_X}\w = \w$, it is left to consider the domain
    \begin{equation*}
        W_X\cap {\left(h^{\leq (d-1)}\right)}^{-1}[0, 3c].
    \end{equation*}
    Since $[Z^{\leq (d-1)}, \E_X] = 0$ in this subset, \Cref{lemma:commuting_liouville_difference} implies that
    \begin{equation*}
        \eta_{\w\left(\frac{1}{2}\E_X, Z^{\leq (d-1)}\right)} = \frac{1}{2}\E_X - Z^{\leq (d-1)}.
    \end{equation*}
    It follows that the Hamiltonian vector field $\eta_{\rho_h \w\left(\frac{1}{2}\E_X, Z^{\leq (d-1)}\right)}$ of $\rho_h \w\left(\frac{1}{2}\E_X, Z^{\leq (d-1)}\right)$ is
    \begin{equation*}
        \eta_{\rho_h \w\left(\frac{1}{2}\E_X, Z^{\leq (d-1)}\right)} = \rho_h\left(\frac{1}{2}\E_X - Z^{\leq (d-1)}\right) + \w\left(\frac{1}{2}\E_X, Z^{\leq (d-1)}\right)\eta_{\rho_h}.
    \end{equation*}
    Therefore, in ${\left(h^{\leq (d-1)}\right)}^{-1}[0, 3c] \cap W_X$ we have
    \begin{equation*}
        Z^{\leq d} = Z^{\leq (d-1)} + \eta_{\rho_h \w\left(\frac{1}{2}\E_X, Z^{\leq (d-1)}\right)},
    \end{equation*}
    and in particular $\L_{Z^{\leq d}}\w = \w$.
\end{proof}

\begin{proposition}\label{proposition:Z_leq_d_tangent_to_S}
    The vector field $Z^{\leq d}$ is tangent to $\S$.
\end{proposition}
\begin{proof}
    Let $Y\in \S$ and let $p\in Y \cap \left({\left(h^{\leq (d-1)}\right)}^{-1}(-\infty, 0] \cup \bigcup_{X \in \S^d}W_X\right)$. Since both $Z^{\leq (d-1)}$ and $\E_X$ are tangent to $\S$ and $Y$ is isotropic,
    \begin{equation*}
        \w\left(\frac{1}{2}\E_X,Z^{\leq (d-1)}\right)(p) = 0.
    \end{equation*}
    Therefore, $Z^{\leq d}(p)$ is a convex combination of $\frac{1}{2}\E_X(p)$ and $Z^{\leq (d-1)}(p)$, and thus is tangent to $Y$ at $p$.
\end{proof}

\begin{remark}
    The subset ${\left(h^{\leq (d-1)}\right)}^{-1}(-\infty, 0] \cup \bigcup_{X \in \S^d}W_X$ does not necessarily have a smooth boundary.
\end{remark}

\subsection{Constructing \texorpdfstring{$h_X$}{hX}}

Let $X\in \S^d$. In this subsection we prove:

\begin{proposition}\label{proposition:good_distance_like_construction}
    There exists a distance-squared-like function
    \begin{equation*}
        h_X:W_X \to \R_{\geq 0}
    \end{equation*}
    that is compatible with $\E_X$ (\Cref{definition:distance_squared_like_compatible}) and such that, in $W_X\cap {\left(h^{\leq (d-1)}\right)}^{-1}[0, 3c]$, we have
    \begin{enumerate}
        \item\label{property:h_X_with_Z_leq_d_minus_one} $dh_X \left(Z^{\leq (d-1)}\right) = 2h_X$ and
        \item\label{property:h_X_with_eta_h} $dh_X \left(\eta_{h^{\leq (d-1)}}\right) = \w\left(\frac{1}{2}\E_X, Z^{\leq (d-1)}\right)$.
    \end{enumerate}
\end{proposition}

Such a function is useful for the following reason:

\begin{proposition}\label{proposition:Z_leq_d_h_X_relation}
    Let $h_X:W_X \to \R_{\geq 0}$ be a distance-squared-like function as in \Cref{proposition:good_distance_like_construction}.
    Then, in $W_X \setminus {\left(h^{\leq (d-1)}\right)}^{-1}(-\infty,0]$, the function $dh_X \left(Z^{\leq d}\right)$ is distance-squared-like along $X\setminus {\left(h^{\leq (d-1)}\right)}^{-1}(-\infty,0]$.
\end{proposition}
\begin{proof}
    Outside $W_X\cap(h^{\leq(d-1)})^{-1}[0,3c]$, the claim follows from $Z^{\leq d}=\frac12\mathcal E_X$ and compatibility with $\E_X$. Therefore, we work in $W_X\cap(h^{\leq(d-1)})^{-1}[0,3c]$.

    By \Cref{equation:Z_leq_d_definition},
    \begin{equation*}
        dh_X\left(Z^{\leq d}\right) = (1 -\rho_h)dh_X\left(Z^{\leq (d-1)}\right) + \frac{\rho_h}{2} dh_X\left(\E_X\right) + \w\left(\frac{1}{2}\E_X, Z^{\leq (d-1)}\right)dh_X\left(\eta_{\rho_h}\right).
    \end{equation*}

    By the compatibility of $h_X$ with $\E_X$, the function $\frac{1}{2}dh_X\left(\E_X\right)$ is distance-squared-like. By \Cref{proposition:good_distance_like_construction}\eqref{property:h_X_with_Z_leq_d_minus_one} the function $dh_X\left(Z^{\leq (d-1)}\right)=2h_X$ is distance-squared-like.
    Therefore, by \Cref{lemma:convex_combinations_of_distance_squared_like}, the function $(1 -\rho_h)dh_X\left(Z^{\leq (d-1)}\right) + \frac{\rho_h}{2} dh_X\left(\E_X\right)$ is distance-squared-like.
    
    We claim that it remains to prove
    \begin{equation*}
        \w\left(\frac{1}{2}\E_X, Z^{\leq (d-1)}\right)dh_X\left(\eta_{\rho_h}\right) \geq 0
        \qquad \text{and} \qquad
        \w\left(\frac{1}{2}\E_X, Z^{\leq (d-1)}\right)dh_X\left(\eta_{\rho_h}\right) \in \I_X^2.
    \end{equation*}
    Indeed, if this holds, then properties \eqref{property:positive_outside_N} and \eqref{property:in_I_N_2} of \Cref{definition:distance_square_like} for $dh_X\left(Z^{\leq d}\right)$ follow immediately, and the Hessian of $\w\left(\frac{1}{2}\E_X, Z^{\leq (d-1)}\right)dh_X\left(\eta_{\rho_h}\right)$ induces a positive semidefinite quadratic form on the normal bundle to $X\setminus {\left(h^{\leq (d-1)}\right)}^{-1}(-\infty,0]$. Since a sum of a positive definite form and a positive semidefinite form is positive definite, property \eqref{property:hessian_postive_definite} of \Cref{definition:distance_square_like} follows.

    By $\rho_h = \rho \circ h^{\leq (d-1)}$, we have
    \begin{equation*}
        d\rho_h = d\left(\rho\circ h^{\leq (d-1)}\right) = \dot{\rho}\left(h^{\leq (d-1)}\right)\cdot dh^{\leq (d-1)},
    \end{equation*}
    and thus
    \begin{equation*}
        \eta_{\rho_h} = \dot{\rho}\left(h^{\leq (d-1)}\right)\eta_{h^{\leq (d-1)}}.
    \end{equation*}
    Using \Cref{proposition:good_distance_like_construction}\eqref{property:h_X_with_eta_h},
    \begin{align*}
        \w\left(\frac{1}{2}\E_X, Z^{\leq (d-1)}\right) dh_X\left(\eta_{\rho_h}\right)
        &= \w\left(\frac{1}{2}\E_X, Z^{\leq (d-1)}\right)\dot{\rho}\left(h^{\leq (d-1)}\right) dh_X\left(\eta_{h^{\leq (d-1)}}\right) \\
        &= {\w\left(\frac{1}{2}\E_X, Z^{\leq (d-1)}\right)}^2\dot{\rho}\left(h^{\leq (d-1)}\right).
    \end{align*}
    Since $\w\left(\frac{1}{2}\E_X, Z^{\leq (d-1)}\right)$ vanishes on $X$, we have $\w\left(\frac{1}{2}\E_X, Z^{\leq (d-1)}\right)dh_X\left(\eta_{\rho_h}\right) \in \I_X^2$.
    Since $\dot{\rho}\left(h^{\leq (d-1)}\right)$ is non-negative, $\w\left(\frac{1}{2}\E_X, Z^{\leq (d-1)}\right)dh_X\left(\eta_{\rho_h}\right) \geq 0$.
\end{proof}

Let
\begin{equation*}
    W_X \hookrightarrow P_X
\end{equation*}
be the weighted tubular neighbourhood embedding induced by $\E_X$.
Since $W_X \subset P_X$ is open, we can extend homogeneous (with respect to $\E_X$) functions, forms, and vector fields defined on $W_X$ to $P_X$. For example, in $W_X \cap {\left(h^{\leq (d-1)}\right)}^{-1}(-c, 4c)$, the function $\w\left(\frac{1}{2}\E_X, Z^{\leq (d-1)}\right)$ is $2$-homogeneous and can therefore be extended to $P_X \cap {\left(h^{\leq (d-1)}\right)}^{-1}(-c, 4c)$. 
We use the same notation for the homogeneous extensions, with $h^{\leq(d-1)}$ extended constantly along the fibers.

\begin{proposition}\label{proposition:eta_h_w_E_Z_relation}
    In $P_X \cap {\left(h^{\leq (d-1)}\right)}^{-1}(-c, 4c)$, we have
    \begin{equation*}
        d\left(\w\left(\frac{1}{2}\E_X, Z^{\leq (d-1)}\right)\right)\left(\eta_{h^{\leq (d-1)}}\right) = 1.
    \end{equation*}
\end{proposition}
\begin{proof}
    Using \Cref{lemma:commuting_liouville_difference} and the properties of $h^{\leq (d-1)}, Z^{\leq (d-1)}$, and $\E_X$, we get
    \begin{align*}
        d\left(\w\left(\frac{1}{2}\E_X, Z^{\leq (d-1)}\right)\right)\left(\eta_{h^{\leq (d-1)}}\right)
        &= \left(\i_{\frac{1}{2}\E_X}\w - \i_{Z^{\leq (d-1)}}\w\right)\left(\eta_{h^{\leq (d-1)}}\right) \\
        &= -\frac{1}{2}\underbrace{dh^{\leq (d-1)}\left(\E_X\right)}_0 + \underbrace{dh^{\leq (d-1)}\left(Z^{\leq (d-1)}\right)}_1 \\
        &= 1.
    \end{align*}
\end{proof}

Let $X^\partial \coloneq X\cap {\left(h^{\leq (d-1)}\right)}^{-1}(0)$. Note that $\partial W^{\leq (d-1)} = {\left(h^{\leq (d-1)}\right)}^{-1}(4c)$.

\begin{proposition}\label{proposition:h_X_local_construction}
    Let $p\in X^\partial$. There exist a neighbourhood $U^X_p$ of $p$ in $X$ and a distance-squared-like function $h_p:P_X\Big\lvert_{U^X_p} \to \R_{\geq 0}$ that is compatible with $\E_X$ and satisfies 
    \begin{equation*}
        dh_p\left(\eta_{h^{\leq (d-1)}}\right) = \w\left(\frac{1}{2}\E_X, Z^{\leq (d-1)}\right).
    \end{equation*}
\end{proposition}
\begin{proof}
    Write $\dim(M) = m$ and $\dim{X} = n$. Applying \Cref{lemma:nice_weighted_symplectic_coordinates}, there exist a neighbourhood $U_p$ of $p$ in $M$ and weighted coordinates
    \begin{equation*}
        \left(x_1, \ldots, x_n, y_1, \ldots, y_{m-2n}, z_1, \ldots, z_n\right):U_p \to \R^n \times \R^{m-2n} \times \R^n
    \end{equation*}
    such that, in these coordinates,
    \begin{enumerate}
        \item $h^{\leq (d-1)} = x_1$,
        \item $\w = \sum_{i}dz_i \wedge dx_i + \sum_i dy_{2i-1} \wedge dy_{2i}$, and
        \item $\E_X =  \sum_i y_i \del{y_i} +\sum_i 2z_i \del{z_i}$.
    \end{enumerate}
    Let $U_p^X$ be a neighbourhood of $p$ in $X$ such that these coordinates extend to a local trivialization
    \begin{equation*}
        (x, y, z):P_X\Big\lvert_{U_p^X} \to \R^n \times \R^{m-2n} \times \R^n
    \end{equation*}
    of $P_X$ over $U^X_p$.
    Since $Z^{\leq (d-1)}$ is $0$-homogeneous, it is of the form
    \begin{equation*}
        Z^{\leq (d-1)} = \sum_i f_{x_i}\del{x_i} + \sum_i f_{y_i} \del{y_i} + \sum_i f_{z_i} \del{z_i}
    \end{equation*}
    where, with respect to $\E_X$, the $f_{x_i}$ functions are $0$-homogeneous, the $f_{y_i}$ functions are $1$-homogeneous, and the $f_{z_i}$ functions are $2$-homogeneous. Thus,
    \begin{equation*}
        \w\left(\frac{1}{2}\E_X, Z^{\leq (d-1)}\right) = \sum_i f_{x_i} z_i + \frac{1}{2}\sum_i \left(f_{y_{2i}}y_{2i -1} - f_{y_{2i -1}}y_{2i}\right).
    \end{equation*}
    Since $\eta_{h^{\leq (d-1)}} = \del{z_1}$, \Cref{proposition:eta_h_w_E_Z_relation} implies $f_{x_1} = 1$.
    
    Define $h_p:P_X\Big\lvert_{U_p^X} \to \R_{\geq 0}$ by
    \begin{equation*}
        h_p(x,y,z) = \frac{1}{2}\left({\w\left(\frac{1}{2}\E_X, Z^{\leq (d-1)}\right)}^2 + \sum_{i=1}^{m-2n}y_i^2 + \sum_{i=2}^n z_i^2\right).
    \end{equation*}
    A direct calculation, using $f_{x_1} = 1$, shows that it is distance-squared-like along $X$ and compatible with $\E_X$. By \Cref{proposition:eta_h_w_E_Z_relation}, we have
    \begin{equation*}
        dh_p\left(\eta_{h^{\leq (d-1)}}\right) = \w\left(\frac{1}{2}\E_X, Z^{\leq (d-1)}\right)\cdot d\left(\w\left(\frac{1}{2}\E_X, Z^{\leq (d-1)}\right)\right)\left(\eta_{h^{\leq (d-1)}}\right) = \w\left(\frac{1}{2}\E_X, Z^{\leq (d-1)}\right).
    \end{equation*}
\end{proof}

\begin{proposition}\label{proposition:eta_h_flow_of_Z_relation}
    For $p\in {\left(h^{\leq (d-1)}\right)}^{-1}(-c, 4c)$ and $t\in \R$ such that $t + h^{\leq (d-1)}(p) \in (-c, 4c)$, we have
    \begin{equation*}
        D\Phi_{Z^{\leq (d-1)}}^t \eta_{h^{\leq (d-1)}}(p) = \exp(t)\cdot \left(\eta_{h^{\leq (d-1)}} \circ \Phi_{Z^{\leq (d-1)}}^t \right)(p).
    \end{equation*}
\end{proposition}
\begin{proof}
    Since in ${\left(h^{\leq (d-1)}\right)}^{-1}(-c, 4c)$ we have $\L_{Z^{\leq (d-1)}}h^{\leq (d-1)} = 1$, it follows that
    \begin{equation*}
        \L_{Z^{\leq (d-1)}}dh^{\leq (d-1)} = d\L_{Z^{\leq (d-1)}}h^{\leq (d-1)} = 0.
    \end{equation*}
    Now,
    \begin{align*}
        0 &= \L_{Z^{\leq (d-1)}}dh^{\leq (d-1)} \\
        &= \i_{[Z^{\leq (d-1)}, \eta_{h^{\leq (d-1)}}]}\w + \i_{\eta_{h^{\leq (d-1)}}}\L_{Z^{\leq (d-1)}}\w \\
        &= \i_{[Z^{\leq (d-1)}, \eta_{h^{\leq (d-1)}}]}\w + \i_{\eta_{h^{\leq (d-1)}}}\w,
    \end{align*}
    so non-degeneracy of $\w$ implies $[Z^{\leq (d-1)}, \eta_{h^{\leq (d-1)}}] = -\eta_{h^{\leq (d-1)}}$. Solving the differential equation, using that $t + h^{\leq (d-1)}(p) \in (-c, 4c)$, we obtain
    \begin{equation*}
        D\Phi_{Z^{\leq (d-1)}}^{-t} \left( \eta_{h^{\leq (d-1)}} \circ \Phi_{Z^{\leq (d-1)}}^t\right) = \exp(-t)\cdot \eta_{h^{\leq (d-1)}},
    \end{equation*}
    which implies the required equality.
\end{proof}

We are now ready to prove \Cref{proposition:good_distance_like_construction}.

\begin{proof}[Proof of \Cref{proposition:good_distance_like_construction}]
    For each $p\in X^\partial$, let $U_p^X$ and $h_p:P_X\Big\lvert_{U^X_p} \to \R_{\geq 0}$ be as in \Cref{proposition:h_X_local_construction}. By compactness, there exists a finite subset $J \subset X^\partial$ such that $\bigcup_{p\in J}U_p^X$ is an open cover of $X^\partial$ in $X$. Let ${\{\varphi_p: X \to [0,1]\}}_{p\in J}$ be smooth functions such that $\supp\left(\varphi_p\right) \subset U_p^X$ and $\sum_{p\in J} \varphi_p \equiv 1$ in a neighbourhood of $X^\partial$ in $X$. 
    
    Let $\pi_X:P_X \to X$ be the projection to $X$. Define $h_{X^\partial}:P_X\Big\lvert_{X^\partial} \to \R_{\geq 0}$ by
    \begin{equation*}
        h_{X^\partial}(q) = \sum_{p\in J}\left(\varphi_p\circ \pi_X\right)(q)\cdot h_p(q).
    \end{equation*}
    By \Cref{lemma:convex_combinations_of_distance_squared_like}, it is distance-squared-like along $X^\partial$. By the properties of $h_p$ and since $D\pi_X\left(\eta_{h^{\leq (d-1)}}\right) = 0$, we have $dh_{X^\partial}\left(\eta_{h^{\leq (d-1)}}\right) = \w\left(\frac{1}{2}\E_X, Z^{\leq (d-1)}\right)$. Since $h_p$ is compatible with $\E_X$ and $D\pi_X\left(\E_X\right) = 0$, the function $h_{X^\partial}$ is compatible with $\E_X$.

    Define $\widetilde{h}:P_X \cap {\left(h^{\leq (d-1)}\right)}^{-1}(-c, 4c) \to \R_{\geq 0}$ by
    \begin{equation*}
        \widetilde{h}(p) = \exp\left(2h^{\leq (d-1)}(p)\right)\left(h_{X^\partial}\circ \Phi^{-h^{\leq (d-1)}(p)}_{Z^{\leq (d-1)}}\right)(p).
    \end{equation*}

    Write $F(p)\coloneq \Phi_{Z^{\leq (d-1)}}^{-h^{\leq (d-1)}(p)}(p)$. To verify that the function $\widetilde{h}$ is distance-squared-like along $X\cap {\left(h^{\leq (d-1)}\right)}^{-1}(-c, 4c)$, note that $DF$ induces an isomorphism between the normal spaces of $X\cap {\left(h^{\leq (d-1)}\right)}^{-1}(-c, 4c)$ in ${\left(h^{\leq (d-1)}\right)}^{-1}(-c, 4c)$ and the normal spaces of $X^\partial$ in ${\left(h^{\leq (d-1)}\right)}^{-1}(0)$, and for $p\in X\cap {\left(h^{\leq (d-1)}\right)}^{-1}(-c, 4c)$ we have
    \begin{equation*}
        \Hess_p\left(\widetilde{h}\right) = \exp\left(2h^{\leq (d-1)}(p)\right) \cdot {\left(D_pF\right)}^T \Hess_{F(p)}h_{X^\partial} D_pF.
    \end{equation*}
     
    The compatibility of $\widetilde{h}$ with $\E_X$ follows from $[\E_X,Z^{\leq (d-1)}] = 0$.
    By $dh^{\leq (d-1)}\left(Z^{\leq (d-1)}\right) =1$, for small enough $t>0$ we have
    \begin{align*}
        \left(\widetilde{h} \circ \Phi^t_{Z^{\leq (d-1)}}\right)(p)
        &= \exp\left(2h^{\leq (d-1)}(p) + 2t\right)\left(h_{X^\partial}\circ \Phi^{-h^{\leq (d-1)}(p) - t}_{Z^{\leq (d-1)}} \circ \Phi^t_{Z^{\leq (d-1)}}\right)(p) \\
        &= \exp(2t)\widetilde{h}(p),
    \end{align*}
    and therefore $\L_{Z^{\leq (d-1)}}\widetilde{h} = 2\widetilde{h}$.
    
    We prove that $d\widetilde{h}\left(\eta_{h^{\leq (d-1)}}\right)(p)
    = \w\left(\frac{1}{2}\E_X, Z^{\leq (d-1)}\right)(p)$. By \Cref{proposition:eta_h_flow_of_Z_relation},
    \begin{align*}
        d\widetilde{h}\left(\eta_{h^{\leq (d-1)}}\right)(p)
        &= \exp\left(2h^{\leq (d-1)}(p)\right)\left(dh_{X^\partial} \circ D\Phi^{-h^{\leq (d-1)}(p)}_{Z^{\leq (d-1)}}\right)\eta_{h^{\leq (d-1)}}(p) \\
        &= \exp\left(h^{\leq (d-1)}(p)\right)dh_{X^\partial}\left(\left(\eta_{h^{\leq (d-1)}} \circ \Phi_{Z^{\leq (d-1)}}^{-h^{\leq (d-1)}(p)} \right)(p)\right).
    \end{align*}
    By $dh_{X^\partial}\left(\eta_{h^{\leq (d-1)}}\right) = \w\left(\frac{1}{2}\E_X, Z^{\leq (d-1)}\right)$, we get
    \begin{equation*}
        d\widetilde{h}\left(\eta_{h^{\leq (d-1)}}\right)(p)
        = \exp\left(h^{\leq (d-1)}(p)\right)\w\left(\frac{1}{2}\E_X, Z^{\leq (d-1)}\right)\left(\Phi_{Z^{\leq (d-1)}}^{-h^{\leq (d-1)}(p)}(p)\right).
    \end{equation*}
    Using $[\E_X, Z^{\leq (d-1)}] = 0$ and $\L_{Z^{\leq (d-1)}}\w = \w$, we have
    \begin{equation*}
        \w\left(\frac{1}{2}\E_X, Z^{\leq (d-1)}\right) \left(\Phi^{-h^{\leq (d-1)}(p)}_{Z^{\leq (d-1)}}(p)\right) = \exp\left({-h^{\leq (d-1)}(p)}\right)\cdot \w\left(\frac{1}{2}\E_X, Z^{\leq (d-1)}\right)(p),
    \end{equation*}
    and thus
    \begin{equation*}
        d\widetilde{h}\left(\eta_{h^{\leq (d-1)}}\right)(p)
        = \w\left(\frac{1}{2}\E_X, Z^{\leq (d-1)}\right)(p).
    \end{equation*}

    Finally, using a cutoff function pulled back from $X$, construct a distance-squared-like function $h_X:P_X \to \R_{\geq 0}$ compatible with $\E_X$ that agrees with $\widetilde{h}$ on $P_X \cap {\left(h^{\leq (d-1)}\right)}^{-1}[0, 3c]$. Its restriction to $W_X \subset P_X$ satisfies the required properties.
\end{proof}

\subsection{Patching the boundaries}
Let ${\{h_X:W_X \to \R_{\geq 0}\}}_{X\in \S^d}$ be distance-squared-like functions as in \Cref{proposition:good_distance_like_construction}. Potentially multiplying each $h_X$ by the pullback under $\kappa_{\E_X}^0$ of a smooth positive function on $X$ that is identically $1$ on $X\cap {\left(h^{\leq (d-1)}\right)}^{-1}[0, 3c]$, we can assume that for every $X\in\S^d$ there exists $c_X > 0$ such that 
\begin{equation*}
    \widetilde{W}_X \coloneq h_X^{-1}\left([0,c_X]\right)
\end{equation*}
is a closed subset of $M^{\geq d}$ (\Cref{notation:strata_skeleton}) contained in $W_X$, and $\widetilde{W}_X \setminus \interior\left(W^{\leq(d-1)}\right)$ is compact.

Write
\begin{equation*}
    \widetilde{W}^{\leq (d-1)} = {\left(h^{\leq (d-1)}\right)}^{-1}(-\infty, 0],
\end{equation*}
and consider the subset
\begin{equation*}
    \widetilde{W}^{\leq (d-1)} \cup \bigcup_{X \in \S^d}\widetilde{W}_X.
\end{equation*}
It is a neighbourhood of $A^{\leq d}$ in $M$, and its boundary is given by
\begin{equation*}
    \left({\left(h^{\leq (d-1)}\right)}^{-1}(0) \setminus \bigcup_{X\in \S^d}h_X^{-1}\left([0,c_X)\right)\right) \cup \bigcup_{X\in \S^d}\left(h_X^{-1}(c_X) \setminus {\left(h^{\leq (d-1)}\right)}^{-1}(-\infty, 0)\right).
\end{equation*}
Thus, away from
\begin{equation*}
    \bigcup_{X\in \S^d}h_X^{-1}(c_X) \cap {\left(h^{\leq (d-1)}\right)}^{-1}(0),
\end{equation*}
the boundary is a smooth codimension-$1$ submanifold. In this subsection we smooth it.

The following lemma is an analog of the smoothing of the boundary of $\{x \leq 0\} \cup \{y \leq 0\}$ in $\R^2$, supported in a neighbourhood of $0$.

\begin{lemma}\label{lemma:smoothing_boundaries}
    Let $U$ be a manifold and let $f,g\in C^\infty(U)$ and $Z\in \X(U)$. Assume that
    \begin{enumerate}
        \item on $\{f=0\} \cap \{g\geq 0\}$ we have $df(Z) > 0$,
        \item on $\{g=0\} \cap \{f\geq 0\}$ we have $dg(Z) > 0$, and
        \item $\{ f=0 \} \cap \{ g=0\}$ is compact.
    \end{enumerate}
    Then for every relatively compact neighbourhood $V$ of $\{f=0\} \cap \{g= 0\}$, there exists a codimension-$0$ submanifold with boundary $W\subset U$ such that the following holds, writing $D\coloneq \{f \leq 0\} \cup \{g \leq 0\}$.
    \begin{enumerate}
        \item $D \subset W$.
        \item $\cl_U(W\setminus D)\subset V$;
        \item $Z$ is outward transversal to $\partial W$.
    \end{enumerate}
\end{lemma}

\begin{proof}
    Potentially shrinking $V$, there exists $\delta >0$ such that
    \begin{enumerate}
        \item $V \subset \{-\delta < f < \delta \} \cap \{-\delta < g < \delta \}$,
        \item $\left(f^2 + g^2\right) > {\left(2\delta / 3\right)}^2$ on $\partial V$, and
        \item in $V$ we have $df(Z) > 0$ and $dg(Z) > 0$.
    \end{enumerate}

    Let $\varphi:\R_{\geq 0} \to \R_{\geq 0}$ be a nonincreasing cutoff function that is supported in $x \leq {\left(2\delta / 3\right)}^2$ and is identically $1$ on $x \leq {\left(\delta /3\right)}^2$.
    Define the smooth function $\alpha:U \to \R_{\geq 0}$ by $\alpha \coloneq \varphi \circ \left(f^2 + g^2\right)$ on $V$ and $0$ elsewhere. Let
    \begin{equation*}
        h = fg -\alpha
    \end{equation*}
    and
    \begin{equation*}
        W = \{f \leq 0\} \cup \{g \leq 0\} \cup \{ h\leq 0\}.
    \end{equation*}

    We claim that the boundary of $W$ is $\{f \geq 0\} \cap \{g \geq 0\} \cap \{h=0\}$. Indeed, $p\in \partial W$ implies that $f(p),g(p),h(p) \geq 0$, and at least one of these inequalities is an equality. If $h(p) >0$ then necessarily $f(p)g(p)> 0$, which is impossible. Therefore, $h(p)=0$. For the other direction, let $p\in \{f \geq 0\} \cap \{g \geq 0\} \cap \{h=0\}$. Since $\alpha > 0$ near $\{ f=0 \} \cap \{ g=0\}$, either $f(p) > 0$ or $g(p) > 0$. Therefore, near $p$ we have $W = \{ h \leq 0\}$, and to prove $p\in \partial W$ it remains to prove that $dh(Z)(p)>0$. This will also prove that $\partial W$ is smooth.

    We divide the proof that $dh(Z)>0$ along $\{f \geq 0\} \cap \{g \geq 0\} \cap \{h=0\}$ into cases.
    \begin{enumerate}
        \item Assume $\alpha(p) = 0$. Then, by $\alpha \geq 0$, we have $d\alpha(p) = 0$. The fact that either $f(p)=0$ and $g(p)>0$ or $f(p)>0$ and $g(p)=0$ then implies
        \begin{equation*}
            dh(Z)(p) = f(p)dg(Z)(p) + g(p)df(Z)(p) > 0.
        \end{equation*}
        \item Assume $\alpha(p) > 0$. Then $f,g>0$ and thus
        \begin{align*}
            dh(Z)(p) =& 
            \underbrace{f(p)dg(Z)(p)}_{>0} + 
            \underbrace{g(p)df(Z)(p)}_{>0} - \\ 
            & 2\underbrace{\dot{\varphi}(f^2(p) + g^2(p))}_{\leq 0}\underbrace{\left(f(p) df(Z)(p) + g(p) dg(Z)(p)\right)}_{>0} \\
            >& 0.
        \end{align*}
    \end{enumerate}

    Therefore, $W$ is a codimension-$0$ submanifold with boundary of $U$. It satisfies the required properties.
\end{proof}

Let $X\in \S^d$. Consider the subset $U =\left(W_X \setminus X\right) \cap {\left(h^{\leq (d-1)}\right)}^{-1}(-c, 2c)$, the vector field $Z = Z^{\leq d}$, and the functions $f=h_X - c_X$ and $g = h^{\leq (d-1)}$.

\begin{proposition}
    The data $(U,Z,f,g)$ satisfy the assumptions of \Cref{lemma:smoothing_boundaries}.
\end{proposition}
\begin{proof}
    By the choice of $\widetilde{W}_X$, the set $\{ f=0\} \cap \{g=0\} = \{h_X = c_X\} \cap \{h^{\leq (d-1)} = 0\}$ is a closed subset of a compact set $W^{\leq (d-1)}$, therefore it is compact. 
    
    By \Cref{proposition:Z_leq_d_h_X_relation}, on $\{f=0\} \cap \{g > 0\}$ we have $df (Z) >0$. By \Cref{equation:rho_def}, on $\{f=0\} \cap \{g = 0\}$ we have $Z= Z^{\leq d} = Z^{\leq (d-1)}$, and thus
    \begin{equation*}
        df (Z) = dh_X\left(Z^{\leq (d-1)}\right) = 2h_X = 2c_X > 0.
    \end{equation*}
    
    Using \Cref{equation:Z_leq_d_definition} and $dh^{\leq (d-1)}\left(\E_X\right) = 0$ we get
    \begin{equation*}
        dg(Z) = dh^{\leq (d-1)}\left(Z^{\leq d}\right) = (1-\rho_h)dh^{\leq (d-1)}\left(Z^{\leq (d-1)}\right) = 1 -\rho_h,
    \end{equation*}
    and by \Cref{equation:rho_def}, we have $1-\rho_h > 0$ on ${\left(h^{\leq (d-1)}\right)}^{-1}(-c, 2c)$.
\end{proof}

Applying \Cref{lemma:smoothing_boundaries} in a relatively compact neighbourhood of $\{ f=0\} \cap \{g=0\}$ in $U$, we obtain a smoothing of the corner $h_X^{-1}(c_X) \cap {\left(h^{\leq (d-1)}\right)}^{-1}(0)$ supported in this neighbourhood. Repeating this construction for every $X\in \S^d$, we obtain a neighbourhood $W^{\leq d}$ of $A^{\leq d}$ with a smooth boundary, such that $Z^{\leq d}$ is outward transversal to the boundary. Since $\widetilde{W}^{\leq (d-1)} \cup \bigcup_{X \in \S^d}\widetilde{W}_X$ is compact and the smoothing was supported in a compact subset, $W^{\leq d}$ is compact. By \Cref{proposition:Z_leq_d_is_Liouville}, the data $\left(W^{\leq d}, \w, Z^{\leq d}\right)$ is Liouville.

\subsection{Calculating the skeleton}

\begin{proposition}
     $\Skel\left(W^{\leq d}, \w, Z^{\leq d}\right)=A^{\leq d}$.
\end{proposition}
\begin{proof}
    Let $p\in A^{\leq d}$ and let $Y\in \S^{\leq d}$ with $p\in Y$. By \Cref{proposition:Z_leq_d_tangent_to_S}, the forward $Z^{\leq d}$-flow of $p$ remains in $Y$. Since $Y$ is disjoint from $\partial W^{\leq d}$, we get that $p\in \Skel\left(W^{\leq d}, \w, Z^{\leq d}\right)$.

    Let $p \in W^{\leq d} \setminus A^{\leq d}$. 
    First, assume there exists some $X\in \S^d$ with 
    \begin{equation*}
        p \in W_X \setminus {\left(h^{\leq (d-1)}\right)}^{-1}(-\infty, 2c].
    \end{equation*}
    Then, since the smoothing of the boundaries is supported in ${\left(h^{\leq (d-1)}\right)}^{-1}(-\infty, 2c)$ and the forward flow of $Z^{\leq d}$ starting at $p$ cannot enter ${\left(h^{\leq (d-1)}\right)}^{-1}(-\infty, 2c]$, we get that $p$ escapes through $\partial W^{\leq d}$ if and only if there exists $t_0 \geq 0$ such that $h_X\left(\Phi^{t_0}_{Z^{\leq d}}(p)\right) = c_X$.
    The existence of such $t_0$ follows from \Cref{proposition:Z_leq_d_h_X_relation} and compactness: indeed, until escape, by $dh_X\left(Z^{\leq d}\right) > 0$ along the forward flow of $Z^{\leq d}$ starting at $p$, we have 
    \begin{equation*}
        h_X(p) \leq h_X\left(\Phi^{t}_{Z^{\leq d}}(p)\right) \leq c_X.
    \end{equation*} 
    By construction, the subsets $h_X^{-1}\left([0,c_X]\right) \setminus \interior\left(W^{\leq(d-1)}\right)$ and ${\left(h^{\leq (d-1)}\right)}^{-1}\left([2c, 4c]\right)$ are compact, and therefore so is $h_X^{-1}\left([h_X(p),c_X]\right) \setminus {\left(h^{\leq (d-1)}\right)}^{-1}(-\infty, 2c)$. It follows that there exists $\e >0$ with $dh_X\left(Z^{\leq d}\right) > \e$ on $h_X^{-1}\left([h_X(p),c_X]\right) \setminus {\left(h^{\leq (d-1)}\right)}^{-1}(-\infty, 2c)$. Since $\Phi^{t}_{Z^{\leq d}}(p)$ is contained in that subset, $h_X\left(\Phi^{t}_{Z^{\leq d}}(p)\right) \geq h_X(p) + \e t$ and escape in finite time follows.
    
    Assume there exists some $X\in \S^d$ with 
    \begin{equation*}
        p \in W_X \cap {\left(h^{\leq (d-1)}\right)}^{-1}[0, 2c].
    \end{equation*}
    Using \Cref{equation:rho_def} and $dh^{\leq (d-1)}\left(Z^{\leq d}\right) = 1-\rho_h$, there exists $t_0<4c$ such that the forward $Z^{\leq d}$-flow of $p$ at time $t_0$ either escapes through $\partial W^{\leq d}$ or satisfies $h^{\leq (d-1)}\left(\Phi_{Z^{\leq d}}^{t_0}(p)\right) > 2c$. In the latter case, we have
    \begin{equation*}
        \Phi_{Z^{\leq d}}^{t_0}(p) \in W_{X} \setminus {\left(h^{\leq (d-1)}\right)}^{-1}(-\infty, 2c]
    \end{equation*}
    and by the previous case, $p\notin \Skel\left(W^{\leq d}, \w, Z^{\leq d}\right)$.
    
    Assume $p\in {\left(h^{\leq (d-1)}\right)}^{-1}(-\infty, 0]$. Since $p\notin A^{\leq (d-1)}$ and, by the inductive hypothesis, $\Skel\left(W^{\leq (d-1)}, \w, Z^{\leq (d-1)}\right) = A^{\leq (d-1)}$, there exists some $t_0\geq 0$ such that 
    \begin{equation*}
        h^{\leq (d-1)}\left(\Phi_{Z^{\leq (d-1)}}^{t_0}(p)\right) = 0.
    \end{equation*} 
    Since $Z^{\leq d} = Z^{\leq (d-1)}$ in ${\left(h^{\leq (d-1)}\right)}^{-1}(-\infty, 0]$,
     \begin{equation*}
        h^{\leq (d-1)}\left(\Phi_{Z^{\leq d}}^{t_0}(p)\right) = 0.
    \end{equation*} 
    If there exists no $X\in \S^d$ with $\Phi_{Z^{\leq d}}^{t_0}(p) \in W_X$, then $\Phi_{Z^{\leq d}}^{t_0}(p) \in \partial W^{\leq d}$, and therefore $p \notin \Skel\left(W^{\leq d}, \w, Z^{\leq d}\right)$.
    Otherwise, the result follows from the previous case.
\end{proof}

\subsection{Constructing \texorpdfstring{$h^{\leq d}$}{hleqd}}

Consider the smooth function $\widetilde{h}_{1 - \rho}^{\leq (d-1)}:W^{\leq (d-1)} \to \R$ defined by
\begin{equation}\label{equation:tilde_h_leq_d_minus_one_def}
    \widetilde{h}_{1 - \rho}^{\leq (d-1)}(p) = \min_{W^{\leq (d-1)}}h^{\leq (d-1)} + \int_{\min_{W^{\leq (d-1)}}h^{\leq (d-1)}}^{h^{\leq (d-1)}(p)}\left(1 - \rho(t)\right)\ dt.
\end{equation}
Since $\rho$ is identically $1$ on $[3c, \infty)$ (\Cref{equation:rho_def}), we can smoothly extend $\widetilde{h}_{1 - \rho}^{\leq (d-1)}$ to $W^{\leq d}$ by setting it to a constant outside ${\left(h^{\leq (d-1)}\right)}^{-1}(-\infty, 3c]$. 
Since $\rho$ is identically $0$ on $(-\infty, 0]$, for $p \in {\left(h^{\leq (d-1)}\right)}^{-1}(-\infty,0]$ we have $\widetilde{h}_{1 - \rho}^{\leq (d-1)}(p) = h^{\leq (d-1)}(p)$.

Let $\sigma:\R \to [0,1]$ be a monotonically increasing cutoff function that is identically $0$ on $(-\infty, c]$ and identically $1$ on $[2c, \infty)$. Write $\sigma_h \coloneq \sigma \circ h^{\leq (d-1)}$ and extend $\sigma_h$ to $W^{\leq d}$ by setting it to $1$ outside ${\left(h^{\leq (d-1)}\right)}^{-1}(-\infty, 2c]$. 
Define $\widetilde{h}_\S^\sigma:W^{\leq d} \to \R$ by
\begin{equation}\label{equation:tilde_h_S_def}
    \widetilde{h}_\S^\sigma(p) = \begin{cases}
        \sigma_h(p) h_X(p), & p\in W_X \text{ for }X\in\S^d, \\
        0, & \text{else}.
    \end{cases}
\end{equation}
Since $\sigma$ is identically $0$ on $(-\infty, c]$, the function $\widetilde{h}_\S^\sigma$ is smooth.

Define $h^{\leq d}:W^{\leq d} \to \R$ by
\begin{equation}\label{equation:h_leq_d_def}
    h^{\leq d} = \widetilde{h}_{1 - \rho}^{\leq (d-1)} + \widetilde{h}_\S^\sigma.
\end{equation}

In this subsection we prove:
\begin{proposition}\label{proposition:h_leq_d_lyapunov_for_Z_leq_d}
    The function $h^{\leq d}$ is Lyapunov for $Z^{\leq d}$.
\end{proposition}

\begin{proposition}\label{proposition:h_leq_d_differential}
    Let $p\in W^{\leq d} \cap W_X$ for some $X\in \S^d$. Then near $p$, the differential of $h^{\leq d}:W^{\leq d} \to \R$ is given by
    \begin{equation*}
        dh^{\leq d} = \left(1- \rho_h + h_X \dot{\sigma}\left(h^{\leq (d-1)}\right)\right)dh^{\leq (d-1)} + \sigma_h dh_X
    \end{equation*}
\end{proposition}
\begin{proof}
    Follows from direct calculation.
\end{proof}

\begin{proposition}\label{proposition:one_side_of_crit_set_prop}
    Let $p\in W^{\leq d}$ such that
    \begin{equation*}
        p \notin \Crit\left(h^{\leq (d-1)}\right) \cup \bigcup_{X\in \S^d}\left(X \setminus {\left(h^{\leq (d-1)}\right)}^{-1}(-\infty, 3c)\right).
    \end{equation*}
    Then $dh^{\leq d}\left(Z^{\leq d}\right)(p) > 0$.
\end{proposition}
\begin{proof}
    Assume $p\in W_X$ for some $X\in \S^d$. Using \Cref{proposition:h_leq_d_differential}, \Cref{equation:Z_leq_d_definition}, and $dh^{\leq (d-1)}\left(\E_X\right) = 0$, we have
    \begin{equation}\label{equation:dh_leq_d_Z_leq_d_in_W_X}
        dh^{\leq d}\left(Z^{\leq d}\right)
        = \left(1- \rho_h + h_X \dot{\sigma}\left(h^{\leq (d-1)}\right)\right)\left(1 - \rho_h\right)dh^{\leq (d-1)}\left(Z^{\leq (d-1)}\right) + \sigma_h dh_X\left(Z^{\leq d}\right).
    \end{equation}
    We claim that every summand is non-negative, and $dh^{\leq d}\left(Z^{\leq d}\right) > 0$ whenever one of the summands is positive. 
    Indeed, if $p\in W^{\leq (d-1)}$, then since $p\notin \Crit\left(h^{\leq (d-1)}\right)$ and $h^{\leq (d-1)}$ is Lyapunov for $Z^{\leq (d-1)}$, we have $dh^{\leq (d-1)}\left(Z^{\leq (d-1)}\right)(p)>0$.
    By \Cref{proposition:Z_leq_d_h_X_relation}, the function $dh_X\left(Z^{\leq d}\right)$ is distance-squared-like along the submanifold $X\setminus {\left(h^{\leq (d-1)}\right)}^{-1}(-\infty,0]$, and in particular $\sigma_h dh_X\left(Z^{\leq d}\right) \geq 0$.
    
    By \Cref{equation:rho_def}, if $p\in {\left(h^{\leq (d-1)}\right)}^{-1}(-\infty,3c)$ then $1- \rho_h(p) > 0$ and thus $dh^{\leq d}\left(Z^{\leq d}\right) > 0$.
    Otherwise, $p \notin {\left(h^{\leq (d-1)}\right)}^{-1}(-\infty, 3c)$, and therefore $\sigma_h(p) = 1$ and, by assumption, $p\notin X$. By \Cref{proposition:Z_leq_d_h_X_relation}, we have $dh_X(Z^{\leq d})(p)>0$, and hence $dh^{\leq d}(Z^{\leq d})(p)>0$.

    If $p\notin W_X$ for every $X\in \S^d$, then by construction, we have $p\in {\left(h^{\leq (d-1)}\right)}^{-1}(-\infty, 0]$. It follows that near $p$ we have $h^{\leq d} = h^{\leq (d-1)}$ and $Z^{\leq d} = Z^{\leq (d-1)}$. Since $p\notin \Crit\left(h^{\leq (d-1)}\right)$ and $h^{\leq (d-1)}$ is Lyapunov for $Z^{\leq (d-1)}$, we have $dh^{\leq d}\left(Z^{\leq d}\right)(p) > 0$.
\end{proof}

\begin{proposition}\label{proposition:critical_set_of_h_leq_d}
    The critical sets $\Crit\left(h^{\leq d}\right)$ and $\{Z^{\leq d} = 0\}$ coincide, and both are equal to
    \begin{equation*}
        \Crit\left(h^{\leq (d-1)}\right) \cup \bigcup_{X\in \S^d}\left(X \setminus {\left(h^{\leq (d-1)}\right)}^{-1}(-\infty, 3c)\right)
    \end{equation*}
\end{proposition}
\begin{proof}
    By \Cref{proposition:one_side_of_crit_set_prop}, it remains to prove that 
    \begin{equation*}
        \Crit\left(h^{\leq (d-1)}\right) \cup \bigcup_{X\in \S^d}\left(X \setminus {\left(h^{\leq (d-1)}\right)}^{-1}(-\infty, 3c)\right) \subset \Crit\left(h^{\leq d}\right) \cap \{Z^{\leq d} = 0\}.
    \end{equation*}

    Let $p\in \Crit\left(h^{\leq (d-1)}\right)$. Then $p\in {\left(h^{\leq (d-1)}\right)}^{-1}(-\infty, 0]$, and therefore $h^{\leq d} = h^{\leq (d-1)}$ and $Z^{\leq d} = Z^{\leq (d-1)}$. Since $h^{\leq (d-1)}$ is Lyapunov for $Z^{\leq (d-1)}$, we have $p\in  \Crit\left(h^{\leq d}\right) \cap \{Z^{\leq d} = 0\}$.

    Let $X\in \S^d$ and let $p\in X \setminus {\left(h^{\leq (d-1)}\right)}^{-1}(-\infty, 3c)$. By \Cref{equation:rho_def,equation:Z_leq_d_definition}, we have $Z^{\leq d}(p) = \frac{1}{2}\E_X(p)$. 
    Since $\E_X$ is Euler-like along $X$ and $p\in X$, we get that $\frac{1}{2}\E_X(p) = 0$.
    By \Cref{proposition:h_leq_d_differential}, we have $dh^{\leq d}(p) = dh_X(p)$. 
    Since $h_X$ is distance-squared-like, we have $dh_X(p)=0$.
\end{proof}

We are now ready to prove \Cref{proposition:h_leq_d_lyapunov_for_Z_leq_d}.

\begin{proof}[Proof of \Cref{proposition:h_leq_d_lyapunov_for_Z_leq_d}]
    By \Cref{proposition:one_side_of_crit_set_prop} and \Cref{proposition:Lyapunov_condition_near_critical_points}, it suffices to show that every $p \in \Crit\left(h^{\leq d}\right)$ has a neighbourhood $U_p$ in which the Lyapunov condition~\eqref{condition:lyapunov} holds. By \Cref{proposition:critical_set_of_h_leq_d}, we consider the following three cases:
    \begin{enumerate}
        \item $p\in \Crit\left(h^{\leq (d-1)}\right)$;
        \item $p\in X \setminus {\left(h^{\leq (d-1)}\right)}^{-1}(-\infty, 3c]$ for some $X\in \S^d$;
        \item $p\in X \cap {\left(h^{\leq (d-1)}\right)}^{-1}(3c)$ for some $X\in \S^d$.
    \end{enumerate}

    If $p\in \Crit\left(h^{\leq (d-1)}\right)$, then near $p$ we have $h^{\leq d} = h^{\leq (d-1)}$ and $Z^{\leq d} = Z^{\leq (d-1)}$. Since $h^{\leq (d-1)}$ is Lyapunov for $Z^{\leq (d-1)}$, such a neighbourhood exists.

    If $p\in X \setminus {\left(h^{\leq (d-1)}\right)}^{-1}(-\infty, 3c]$ for some $X\in \S^d$, then in a neighbourhood of $p$ we have $Z^{\leq d} = \frac{1}{2}\E_X$ and $dh^{\leq d}= dh_X$. By \Cref{lemma:distance_squared_like_lyapunov}, such a neighbourhood exists.

    Let $p\in X \cap {\left(h^{\leq (d-1)}\right)}^{-1}(3c)$ for some $X\in \S^d$. Then near $p$ the function $\sigma_h$ is identically $1$ and $dh^{\leq (d-1)}\left(Z^{\leq (d-1)}\right) =1$. By \Cref{equation:dh_leq_d_Z_leq_d_in_W_X},
    \begin{equation*}
        dh^{\leq d}\left(Z^{\leq d}\right)
        = {\left(1 - \rho_h\right)}^2 + dh_X\left(Z^{\leq d}\right).
    \end{equation*}
    Fix a Riemannian metric on $M$. By \Cref{proposition:h_leq_d_differential},
    \begin{equation*}
        \norm{dh^{\leq d}}^2 \leq 2{\left(1 - \rho_h\right)}^2 \norm{dh^{\leq (d-1)}}^2 + 2\norm{dh_X}^2.
    \end{equation*}
    After possibly shrinking the neighbourhood so that $\abs{\dot{\rho}\left(h^{\leq (d-1)}\right)}<1$, \Cref{equation:Z_leq_d_definition} gives
    \begin{equation*}
        \norm{Z^{\leq d}}^2 \leq 3{\left(1 - \rho_h\right)}^2 \norm{Z^{\leq (d-1)}}^2 + \frac{3}{4}\rho_h^2\norm{\E_X}^2 + 3{\w\left(\frac{1}{2}\E_X, Z^{\leq (d-1)}\right)}^2\norm{\eta_{h^{\leq (d-1)}}}^2.
    \end{equation*}
    
    By \Cref{proposition:Z_leq_d_h_X_relation}, the function $dh_X\left(Z^{\leq d}\right)$ is distance-squared-like along $X$ near $p$. Since $\norm{dh_X}^2,\,\norm{\E_X}^2,\,{\w\left(\frac{1}{2}\E_X, Z^{\leq (d-1)}\right)}^2\in \I_X^2$, \Cref{lemma:local_morse_bott} yields a neighbourhood of $p$ and $\delta_p > 0$ such that
    \begin{equation*}
        dh_X\left(Z^{\leq d}\right) \geq \delta_p\left(
        2\norm{dh_X}^2 +
        \frac{3}{4}\rho_h^2\norm{\E_X}^2 + 3{\w\left(\frac{1}{2}\E_X, Z^{\leq (d-1)}\right)}^2\norm{\eta_{h^{\leq (d-1)}}}^2
        \right).
    \end{equation*}
    Potentially shrinking $U_p$ and $\delta_p$, in $U_p$ we have
    \begin{equation*}
        {\left(1 - \rho_h\right)}^2 \geq  \delta_p\left(2{\left(1 - \rho_h\right)}^2 \norm{dh^{\leq (d-1)}}^2 + 3{\left(1 - \rho_h\right)}^2 \norm{Z^{\leq (d-1)}}^2\right).
    \end{equation*}
    It follows that the Lyapunov condition \eqref{condition:lyapunov} holds in $U_p$.
\end{proof}

\subsection{Constructing a Weinstein domain homotopy}

In this subsection we prove:
\begin{proposition}\label{proposition:weinstein_proof}
    The data $\left(W^{\leq d}, \w, Z^{\leq d}, h^{\leq d}\right)$ is Weinstein.
\end{proposition}

By \Cref{proposition:h_leq_d_lyapunov_for_Z_leq_d}, the data $\left(W^{\leq d}, \w, Z^{\leq d}, h^{\leq d}\right)$ is pre-Weinstein, so it remains to construct a Weinstein domain homotopy. We follow the proof of \cite[Lemma~2.18]{alvarez2020positive}, with the same strategy as in \Cref{subsection:weinstein_around_isotropic}.

For every $X\in \S^d$, let
\begin{equation*}
    f_X:X \setminus {\left(h^{\leq (d-1)}\right)}^{-1}(-\infty, 2c] \to \R
\end{equation*}
be a Morse function that agrees with $h^{\leq (d-1)}$ on $X\cap {\left(h^{\leq (d-1)}\right)}^{-1}(2c, 4c]$. In particular, $\Crit\left(f_X\right) \subset X \setminus {\left(h^{\leq (d-1)}\right)}^{-1}(-\infty, 4c]$ since $dh^{\leq (d-1)}\left(Z^{\leq (d-1)}\right) = 1$.

For every $X\in \S^d$, let ${W_X \hookrightarrow \SN(X)\times_X T^*X}$ be a linearization as in \Cref{proposition:normalized_linearization_of_isotropic_weighting}, let $\pi_{T^*X}:W_X \to T^*X$ be the induced projection to $T^*X$, and let $\pi_X:W_X \to X$ be the induced projection to $X$.
Fix a Riemannian metric on $W_X$ such that, when $X$ is equipped with the induced metric, $\pi_X:W_X \to X$ is a Riemannian submersion. Redefine $W_X$ as $W_X\cap W^{\leq d}$. In particular, $h^{\leq d}$ and $Z^{\leq d}$ are defined on $W_X$.

Let 
\begin{equation*}
    \nabla f_X \in \X\left(X \setminus {\left(h^{\leq (d-1)}\right)}^{-1}(-\infty, 2c]\right)
\end{equation*}
be the gradient vector field of $f_X$ in $X \setminus {\left(h^{\leq (d-1)}\right)}^{-1}(-\infty, 2c]$. Define the smooth function $F_X:W_X \setminus {\left(h^{\leq (d-1)}\right)}^{-1}(-\infty, 2c] \to \R$ by
\begin{equation*}
    F_X \coloneq -\left<\pi_{T^*X}, \nabla f_X \circ \pi_X\right>,
\end{equation*}
where $\left<\cdot, \cdot\right>:T^*X \times_X TX \to \R$ is the natural pairing. Let $\eta_{F_X}$ be the Hamiltonian vector field of $F_X$. For $\e \geq 0$, let
\begin{equation*}
    h^{\leq d}_\e:W_X \setminus {\left(h^{\leq (d-1)}\right)}^{-1}(-\infty, 2c] \to \R, \quad h^{\leq d}_\e \coloneq h^{\leq d} + \e \cdot \left(f_X \circ \pi_X\right)
\end{equation*}
and
\begin{equation*}
    Z^{\leq d}_\e\in \X\left(W_X \setminus {\left(h^{\leq (d-1)}\right)}^{-1}(-\infty, 2c]\right), \quad Z^{\leq d}_\e \coloneq Z^{\leq d} + \e \eta_{F_X}.
\end{equation*}

\begin{proposition}\label{proposition:local_lyapunov_for_boundary}
    Let $X\in \S^d$ and $p\in X \cap {\left(h^{\leq (d-1)}\right)}^{-1}(3c)$. Then there exist a neighbourhood $U_p$ of $p$ in $W_X$ and $\e_p > 0$ such that for every $0\leq \e \leq \e_p$, the function $h^{\leq d}_\e$ satisfies the Lyapunov condition \eqref{condition:lyapunov} for $Z^{\leq d}_\e$ in $U_p$.
\end{proposition}
\begin{proof}
    We continue as in the proof of \Cref{lemma:changing_morse_bott_to_morse}.
    
    Let $\e \geq 0$. 
    Since near $p$ the function $\sigma_h$ is identically $1$, we have
    \begin{equation*}
        dh^{\leq d} = dh_X + \left(1 - \rho_h\right)dh^{\leq (d-1)}.
    \end{equation*}
    Thus,
    \begin{equation*}
        \norm{dh^{\leq d}_\e}^2 \leq 3{\left(1 - \rho_h\right)}^2 \norm{dh^{\leq (d-1)}}^2 + 3\norm{dh_X}^2 + 3\e^2 \norm{d\left(f_X \circ \pi_X\right)}^2
    \end{equation*}
    and
    \begin{equation*}
        \norm{Z^{\leq d}_\e}^2 \leq 4{\left(1 - \rho_h\right)}^2 \norm{Z^{\leq (d-1)}}^2 + \rho_h^2\norm{\E_X}^2 + 4{\w\left(\frac{1}{2}\E_X, Z^{\leq (d-1)}\right)}^2\norm{\eta_{\rho_h}}^2 + 4\e^2 \norm{\eta_{F_X}}^2.
    \end{equation*}
    
    The fact that $\rho_h$ is constant on fibers of $\pi_X$ implies $D\pi_X\left(\eta_{\rho_h}\right) = 0$. Together with $D\pi_X \left(\E_X\right)=0$, near $p$ we have
    \begin{equation*}
        d\left(f_X \circ \pi_X\right)\left(Z^{\leq d}\right) =\left(1 -\rho_h\right)d\left(f_X \circ \pi_X\right)\left(Z^{\leq (d-1)}\right).
    \end{equation*}
    By \Cref{proposition:h_leq_d_differential} and $dh^{\leq (d-1)}\left(Z^{\leq (d-1)}\right) =1$,
    \begin{equation*}
        dh^{\leq d}\left(Z^{\leq d}\right) = dh_X\left(Z^{\leq d}\right) + {\left(1 -\rho_h\right)}^2.
    \end{equation*}
    Thus,
    \begin{align*}
        dh^{\leq d}_\e \left(Z^{\leq d}_\e\right) =& dh_X\left(Z^{\leq d}\right)+ {\left(1 -\rho_h\right)}^2 \\
        &+ \e \cdot dh_X\left(\eta_{F_X}\right) \\
        & + \e \left(1 - \rho_h\right)\left(dh^{\leq (d-1)}\left(\eta_{F_X}\right) + d\left(f_X \circ \pi_X\right)\left(Z^{\leq (d-1)}\right)\right) \\
        &+ \e^2 \cdot d\left(f_X \circ \pi_X\right)\left(\eta_{F_X}\right).
    \end{align*}
        
    Write $g_{f_X} \coloneq d\left(f_X\circ \pi_X\right)\left(\eta_{F_X}\right) -  \frac{1}{7}\left(4\norm{\eta_{F_X}}^2 +3\norm{d\left(f_X\circ \pi_X\right)}^2\right)$. \Cref{lemma:eta_F_behaves_like_gradient} implies that $g_{f_X}\in \I_X^2$.
    Therefore, near $p$, for every $\delta < 1/7$ we have
    \begin{equation}\label{equality:df_X_eta_F_X_inequality}
        d\left(f_X \circ \pi_X\right)\left(\eta_{F_X}\right) \geq \delta\left(4\norm{\eta_{F_X}}^2 +3\norm{d\left(f_X\circ \pi_X\right)}^2\right) + g_{f_X}.
    \end{equation}

    By \Cref{lemma:eta_F_behaves_like_gradient}, the vector field $\eta_{F_X}$ is tangent to $X$. Since $h_X\in \I_X^2$, this implies that $dh_X\left(\eta_{F_X}\right) \in \I_X^2$.
    Using \Cref{proposition:Z_leq_d_h_X_relation} and $\norm{\frac{1}{2}\E_X}^2,\, \norm{dh_X}^2,\,{\w\left(\frac{1}{2}\E_X, Z^{\leq (d-1)}\right)}^2 \in \I_X^2$, \Cref{lemma:local_morse_bott} yields a neighbourhood $U_p$ of $p$ in $W_X$ and $0<\delta_p < \frac{1}{7}$ such that in $U_p$ we have
    \begin{enumerate}
        \item $dh_X\left(Z^{\leq d}\right) \geq \delta_p\left(\rho_h^2\norm{\E_X}^2 + 4{\w\left(\frac{1}{2}\E_X, Z^{\leq (d-1)}\right)}^2\norm{\eta_{\rho_h}}^2 + 3\norm{dh_X}^2 \right)$,
        \item $dh_X\left(Z^{\leq d}\right) \geq \delta_p\abs{dh_X\left(\eta_{F_X}\right)}$, and
        \item $dh_X\left(Z^{\leq d}\right) \geq \delta_p\abs{g_{f_X}}$.
    \end{enumerate}
    Putting $\e_p = \delta_p/3$, for every $0\leq \e \leq \e_p$ we have
    \begin{multline}\label{equation:dh_X_Z_leq_d_bigger_than_leftovers}
        dh_X\left(Z^{\leq d}\right) + \e dh_X\left(\eta_{F_X}\right) \\
        \geq \frac{\delta_p}{3}\left(\rho_h^2\norm{\E_X}^2 + 4{\w\left(\frac{1}{2}\E_X, Z^{\leq (d-1)}\right)}^2\norm{\eta_{\rho_h}}^2 + 3\norm{dh_X}^2\right) - \e^2 g_{f_X}.
    \end{multline}

    Potentially shrinking $U_p$ and $\delta_p$, in $U_p$ we have
    \begin{equation}\label{equation:one_minus_rho_h_inequality}
        {\left(1 - \rho_h\right)}^2 \geq  \delta_p\left(3{\left(1 - \rho_h\right)}^2 \norm{dh^{\leq (d-1)}}^2 + 4{\left(1 - \rho_h\right)}^2 \norm{Z^{\leq (d-1)}}^2\right).
    \end{equation}
    
    By the properties of $f_X$, \Cref{lemma:eta_F_behaves_like_gradient}, and $dh^{\leq (d-1)}\left(\E_X\right)=0$, after potentially shrinking $U_p$, in $U_p$ we have
    \begin{equation}\label{equation:h_leq_d_eta_F_X_non_negative}
        dh^{\leq (d-1)}\left(\eta_{F_X}\right) = d\left(f_X \circ \pi_X\right)\left(\eta_{F_X}\right) > 0.
    \end{equation}
    
    Similarly, the fact that $Z^{\leq (d-1)}$ is tangent to $X$ implies 
    \begin{equation*}
        d\left(f_X \circ \pi_X\right)\left(Z^{\leq (d-1)}\right)(p) = dh^{\leq (d-1)}\left(Z^{\leq (d-1)}\right)(p) = 1.
    \end{equation*}
    Thus, after potentially shrinking $U_p$, in $U_p$ we have
    \begin{equation}\label{equation:df_X_Z_leq_d_minus_1_non_negative}
        d\left(f_X \circ \pi_X\right)\left(Z^{\leq (d-1)}\right) > 0.
    \end{equation}

    Finally, for every $0\leq \e \leq \e_p$, the Lyapunov condition \eqref{condition:lyapunov} for $h^{\leq d}_\e$ and $Z^{\leq d}_\e$ in $U_p$ follows from \Cref{equality:df_X_eta_F_X_inequality,equation:dh_X_Z_leq_d_bigger_than_leftovers,equation:one_minus_rho_h_inequality,equation:h_leq_d_eta_F_X_non_negative,equation:df_X_Z_leq_d_minus_1_non_negative}.
\end{proof}

\begin{proposition}\label{proposition:weinstein_homotopy_near_stratum}
    Let $X\in \S^d$. There exists a smooth homotopy
    \begin{equation*}
        \left(Z^X_t \in \X \left(W_X\right), \, h^X_t:W_X \to \R\right), \qquad t\in [0,1],
    \end{equation*}
    with $Z^X_0 = Z^{\leq d}\Big\lvert_{W_X}$ and $h^X_0 = h^{\leq d}\Big\lvert_{W_X}$ such that the following holds.
    \begin{enumerate}
        \item For every $t\in [0,1]$, the function $h^X_t$ is Lyapunov for $Z^X_t$ and $\L_{Z^X_t}\w = \w$.
        \item For every $t\in (0,1]$, the function $h^X_t$ is Morse.
        \item\label{property:stratum_homotopy_support} The homotopy ${\left(Z^X_t, h^X_t\right)}_{t\in [0,1]}$ is supported away from $W_X \cap {\left(h^{\leq (d-1)}\right)}^{-1}(-\infty, c]$ and ${\left(h_X\right)}^{-1}\left([c_X, \infty)\right)$, i.e., $\left(Z^X_t, h^X_t\right) = \left(Z^{\leq d}, h^{\leq d}\right)$ for every $t\in [0,1]$ near these subsets.
    \end{enumerate}
\end{proposition}
\begin{proof}
    For every $p\in X\setminus {\left(h^{\leq (d-1)}\right)}^{-1}(-\infty, 3c]$, near $p$ we have $Z^{\leq d} = \frac{1}{2}\E_X$ and $dh^{\leq d} = dh_X$. Therefore, by \Cref{lemma:changing_morse_bott_to_morse}, there exist a neighbourhood $U_p$ of $p$ in $W_X$ and $\e_p > 0$ such that $h^{\leq d}_\e$ is Lyapunov for $Z^{\leq d}_\e$ in $U_p$ for every $0\leq \e \leq \e_p$. 
    By \Cref{proposition:local_lyapunov_for_boundary}, the same holds for every $p\in X \cap {\left(h^{\leq (d-1)}\right)}^{-1}(3c)$. By compactness of $X\setminus {\left(h^{\leq (d-1)}\right)}^{-1}(-\infty, 3c)$, there exists a finite
    $I\subset X \setminus {\left(h^{\leq (d-1)}\right)}^{-1}(-\infty, 3c)$
    such that ${\{U_p \subset W_X\}}_{p\in I}$ is an open cover of $X \setminus {\left(h^{\leq (d-1)}\right)}^{-1}(-\infty, 3c)$ in $W_X$.

    Let $\varphi:W_X \to [0,1]$ be a smooth cutoff function that has compact support away from ${\left(h_X\right)}^{-1}\left([c_X, \infty)\right)$ and $W_X \cap {\left(h^{\leq (d-1)}\right)}^{-1}(-\infty, 2c]$, and is identically $1$ on a neighbourhood $V$ of $X \setminus {\left(h^{\leq (d-1)}\right)}^{-1}(-\infty, 3c)$ contained in $\bigcup_{p\in I}U_p$. Write
    \begin{equation*}
        h_{\varphi,s} = h^{\leq d} + s\cdot \varphi\cdot \left(f_X \circ \pi_X\right)
    \end{equation*}
    and
    \begin{equation*}
        Z_{\varphi,s} = Z^{\leq d} + s \eta_{\varphi \cdot F_X},
    \end{equation*}
    where $\eta_{\varphi \cdot F_X}$ is the Hamiltonian vector field of $\varphi \cdot F_X$.
    Since $\supp(\varphi) \setminus V$ is compact and $dh^{\leq d} \left(Z^{\leq d}\right) > 0$ in that subset, there exists $\delta>0$ with $dh^{\leq d} \left(Z^{\leq d}\right) > \delta$ in $\supp(\varphi) \setminus V$. Therefore, there exists $\e_0>0$ small enough such that for every $0 \leq \e \leq \e_0$ we have $dh_{\varphi,\e}\left(Z_{\varphi,\e}\right) > 0$ in $\supp(\varphi) \setminus V$. In particular, for $0 \leq \e \leq \e_0$, we have $\Crit{h_{\varphi,\e}} \subset V$.

    Let $\e_1 \coloneq \min\left({\e_0, {\{\e_p\}}_{p\in I}}\right) > 0$ and let $0\leq \e\leq \e_1$.
    By construction, $h_{\varphi,\e}= h^{\leq d}_\e$ and $Z_{\varphi,\e} = Z^{\leq d}_\e$ in $V$, and therefore $h_{\varphi,\e}$ is Lyapunov for $Z_{\varphi,\e}$ in $V$.
    Since $0\leq \e \leq \e_0$, we have $dh_{\varphi,\e} \left(Z_{\varphi,\e}\right) > 0$ in $\supp(\varphi) \setminus V$. Using the same arguments as in the proof of \Cref{proposition:Lyapunov_condition_near_critical_points}, we get that the function $h_{\varphi,\e}$ is Lyapunov for $Z_{\varphi,\e}$ in $\supp(\varphi)$. Since $h^{\leq d}$ is Lyapunov for $Z^{\leq d}$, the function $h_{\varphi,\e}$ is Lyapunov for $Z_{\varphi,\e}$ in $W_X$.

    Finally, the homotopy
    \begin{equation*}
        \left(Z^X_t, \, h^X_t\right) \coloneq \left(Z_{\varphi,t\e_1}, h_{\varphi,t\e_1}\right), \quad t\in [0,1]
    \end{equation*}
    satisfies the required properties. The fact that $h_{\varphi,t\e_1}$ is Morse for every $t \in (0,1]$ follows from $\Crit\left(h_{\varphi, t\e_1}\right) = \Crit(f_X)$ and a calculation of the Hessian in local coordinates.
\end{proof}

\begin{proof}[Proof of \Cref{proposition:weinstein_proof}]
    Let ${\left\{\left(Z^{\leq (d-1)}_t, h^{\leq (d-1)}_t\right)\right\}}_{t\in [0,1]}$ be a Weinstein domain homotopy of $\left(W^{\leq (d-1)}, \w, Z^{\leq (d-1)}, h^{\leq (d-1)}\right)$ supported in ${\left(h^{\leq (d-1)}\right)}^{-1}(-\infty, 0)$.
    For every $X\in \S^d$, let $\left(Z^X_t, h^X_t\right)$ be the homotopy from \Cref{proposition:weinstein_homotopy_near_stratum}. Then the smooth homotopy
    \begin{equation*}
        \left(Z_t\in \X\left(W^{\leq d}\right), h_t:W^{\leq d} \to \R\right), \qquad t\in [0,1]
    \end{equation*}
    defined by
    \begin{equation*}
        \left(Z_t, h_t\right)(p) = \begin{cases}
            \left(Z^{\leq (d-1)}_t, h^{\leq (d-1)}_t\right)(p), & p\in {\left(h^{\leq (d-1)}\right)}^{-1}(-\infty, 0], \\
            \left(Z^X_t, h^X_t\right)(p), & p\in W_X \setminus {\left(h^{\leq (d-1)}\right)}^{-1}(-\infty, 0]
        \end{cases}
    \end{equation*}
    is well-defined and smooth by \Cref{proposition:weinstein_homotopy_near_stratum}\eqref{property:stratum_homotopy_support}, and is a Weinstein domain homotopy of $\left(W^{\leq d}, \w, Z^{\leq d}, h^{\leq d}\right)$.
\end{proof} 
\section{Uniqueness around stratified Lagrangian skeleta}\label{section:uniqueness_around_skeleta}
\subsection{Proof of Theorem \ref{thm:liouville_uniqueness}}
In this subsection we prove \Cref{thm:liouville_uniqueness}, using \Cref{lemma:whitney_b_zero_on_strata_exactness} and \Cref{proposition:A_exactness_for_skeleton}.

\begin{lemma}\label{lemma:whitney_b_zero_on_strata_exactness}
    Let $M$ be a manifold and let $(A, \S)$ be a Whitney~(B) stratified subspace of it. Let $\lambda$ be a closed $1$-form such that for every $X\in \S$ we have $\lambda\Big\lvert_{TX}=0$.
    Then there exists a neighbourhood of $A$ in $M$ in which $\lambda$ is exact. Moreover, the primitive can be chosen such that it vanishes on $A$.
\end{lemma}
\begin{proof}
    For every $p\in A$, let $B_p$ be a ball around $p$ in $M$. The Poincar\'e Lemma yields a primitive $f_p\in C^\infty\left(B_p\right)$ of $\lambda\Big\lvert_{B_p}$.
    Since a Whitney~(B) stratified subspace is locally connected, there exists a neighbourhood $U_p$ of $p$ in $B_p$ such that $A\cap U_p$ is connected. Let ${\{U_p\}}_{p\in A}$ be a collection of such neighbourhoods.
    
    Since the stratification is locally finite and $f_p$ is constant on connected components of $X\cap U_p$ for every stratum $X$, the subset $f_p\left(A\cap U_p\right)\subset \R$ is countable. Connectivity of $A\cap U_p$ implies that $f_p\left(A\cap U_p\right)$ is connected, hence it is a singleton. It follows that we can shift $f_p$ so that $f_p \equiv 0$ on $A\cap U_p$.
    
    Write $O\coloneq \bigcup_{p\in A}U_p$, and let ${\{\rho_p\}}_{p\in A}$ be a partition of unity on $O$ subordinate to the cover ${\{U_p\}}_{p\in A}$. Let
    \begin{equation*}
        F \coloneq \sum_{p\in A}\rho_p f_p.
    \end{equation*}
    It is a smooth function that vanishes on $A$.

    We prove that $dF = \lambda$ near $A$. Indeed, for $q\in A$, let $I_q\subset A$ be the set of $p\in A$ with $q \in \supp(\rho_p)$. 
    By the definition of a partition of unity, $I_q$ is finite. 
    For $p_1, p_2 \in I_q$, we have $d\left(f_{p_1} - f_{p_2}\right) = 0$ and $f_{p_1}(q) - f_{p_2}(q) = 0$, and thus there is a neighbourhood of $q$ in which $f_{p_1}$ and $f_{p_2}$ agree. It follows that there exists a neighbourhood $V_q$ of $q$ in $M$, contained in $U_p$ for every $p\in I_q$ and disjoint from $\supp(\rho_p)$ for every $p\notin I_q$, and in which all the $f_p,\,p\in I_q$ agree. Taking some $p_0\in I_q$, in $V_q$ we have $dF = df_{p_0} = \lambda$. The union $\bigcup_{q\in A}V_q$ is a neighbourhood of $A$ in which $dF = \lambda$.
\end{proof}

\begin{remark}\label{remark:alternate_proof_of_exact_swhitney_b}
    In the case when the stratified subspace admits a smooth weak neighbourhood deformation retraction, in particular when the stratified subspace is smoothly locally trivial with conical fibers (\cite[Theorems 4.2, 5.2, and 6.1]{zimhony2024commutative}), \Cref{lemma:whitney_b_zero_on_strata_exactness} has another proof using the homotopy property of the fiber integration operator \cite[Lemma~17.9]{lee_smooth_manifolds}. See \cite[Section~6]{karshon2025weinstein} for more details.
    The proof of \Cref{lemma:whitney_b_zero_on_strata_exactness} allows for more general stratified subspaces, but it is limited to $1$-forms, as is evident in its use of locally constant functions. The proof using a smooth weak deformation retraction holds for forms of general degree.
\end{remark}

\begin{definition}
    Let $M$ be a manifold, $\lambda$ be a 1-form, and $(A, \S)$ be a stratified subspace of $M$. Then $A$ is \textbf{$\mathbf{\lambda}$-exact} if there exist a neighbourhood $U$ of $A$ and $f\in C^\infty(U)$ such that for every $X\in \S$, we have $df\Big\lvert_{TX} = \lambda\Big\lvert_{TX}$.
\end{definition}

\begin{lemma}\label{lemma:whitney_b_exact_on_strata}
    Let $M$ be a manifold and let $(A, \S)$ be a Whitney~(B) stratified subspace of it. Let $\lambda$ be a closed $1$-form such that $A$ is $\lambda$-exact.
    Then there exists a neighbourhood of $A$ in $M$ in which $\lambda$ is exact.
\end{lemma}
\begin{proof}
    Let $U$ be a neighbourhood of $A$ in $M$ and let $f\in C^\infty(U)$ with $df\Big\lvert_{TX} = \lambda\Big\lvert_{TX}$ for every $X\in \S$. Then $\lambda - df$ is closed, and $\left(\lambda - df\right)\Big\lvert_{TX} = 0$ for every $X\in \S$. The result follows from \Cref{lemma:whitney_b_zero_on_strata_exactness} applied to $\lambda - df$.
\end{proof}

\begin{proposition}\label{proposition:A_exactness_for_skeleton}
    Let $(W, \w)$ be an exact symplectic manifold and let $\lambda$ be a primitive of $\w$. 
    Let $(A, \S)$ be an isotropic Whitney~(B) stratified subspace of $W$. 
    Let $Z\in \X(W)$ with $\i_Z\w = \lambda$, and assume that the local flow of $Z$ preserves $A$.
    Then $\lambda\Big\lvert_{TX} = 0$ for every $X\in \S$, and in particular $A$ is $\lambda$-exact.
\end{proposition}
\begin{proof}
    Since the local flow of $Z$ preserves $A$, it is tangent to the open strata of $A$. Since the strata are isotropic, $\lambda\Big\lvert_{TX} = 0$ for every stratum $X\in \S$ that is open in $A$.
    
    Let $X\in \S$ be a non-open stratum and choose an open stratum $Y\in \S$ with $X<Y$. Let $x\in X$ and $v\in T_xX$. Since Whitney~(B) implies Whitney (A) (\cite[Proposition~2.4]{mather2012notes}), there exist a sequence of points ${\{y_i\}}_{i\in \N} \subset Y$ that converges to $x$, and a sequence ${\{v_i \in T_{y_i}Y\}}_{i\in \N}$ that converges to $v$. Since $\lambda(v_i) = 0$ for all $i\in \N$, we have $\lambda(v) = 0$. Thus, $\lambda\Big\lvert_{TX} = 0$ for every $X\in \S$.
\end{proof}

\begin{remark}\label{remark:Liouvile_domain_skeleton_is_exact}
    In particular, if $(W,\w, Z)$ is a Liouville domain with Liouville form $\lambda=\i_Z\w$ and skeleton $A$, and $A$ admits an isotropic Whitney~(B) stratification, then $A$ is $\lambda$-exact.
\end{remark}

\begin{proof}[Proof of \Cref{thm:liouville_uniqueness}]
    Let $(M,\w)$ be a symplectic manifold and let $(A, \S)$ be an isotropic Whitney~(B) stratified subspace of it. Let $W$ be a neighbourhood of $A$ and let $Z_1, Z_2\in \X\left(W\right)$ be vector fields whose local flows preserve $A$ and which satisfy $\L_{Z_1}\w = \L_{Z_2}\w = \w$.

    Let $\beta \coloneq \i_{Z_1 - Z_2}\w$. Then $d\beta = \L_{Z_1}\w - \L_{Z_2}\w = 0$, and by \Cref{proposition:A_exactness_for_skeleton} we have $\beta\Big\lvert_{TX} = 0$ for every $X\in \S$. The result now follows from \Cref{lemma:whitney_b_zero_on_strata_exactness} applied to $\beta$.
\end{proof}

\subsection{Skeleton equivalence of Liouville domains}

\begin{definition}[{\cite{embedding_complexity_liouville}}]\label{definition:Liouvile_embedding}
    For $i=1,2$, let $\left(W_i, \w_i, Z_i\right)$ be Liouville domains of the same dimension with Liouville forms $\lambda_i$. A \textbf{Liouville embedding} of $W_1$ into $W_2$ is a smooth embedding $\phi:W_1 \to W_2$ such that 
    \begin{equation*}
        \phi^*\lambda_2 = c\cdot \lambda_1 + df
    \end{equation*}
    for some smooth $f:W_1 \to \R$ and $c>0$. 
\end{definition}

\begin{proposition}\label{proposition:exact_skeleton_liouville_embedding}
    For $i=1,2$, let $\left(W_i, \w_i, Z_i\right)$ be Liouville domains of the same dimension with Liouville forms $\lambda_i$ and skeleta $A_i$.
    Let $\phi:W_1 \to W_2$ be a smooth embedding with $\phi^*\w_2 = c\cdot \w_1$ for some $c>0$. 
    Assume that $A_1$ admits an isotropic Whitney~(B) stratification.
    Then $\phi$ is a Liouville embedding if and only if $A_1$ is $\phi^*\lambda_2$-exact.
\end{proposition}
\begin{proof}
    We prove that $A_1$ being $\phi^*\lambda_2$-exact implies that $\phi$ is a Liouville embedding. The other direction follows from \Cref{remark:Liouvile_domain_skeleton_is_exact}.

    Write $\beta = c\cdot \lambda_1 - \phi^*\lambda_2$. It is a closed $1$-form, and by \Cref{remark:Liouvile_domain_skeleton_is_exact} and the assumption, the stratified subspace $A_1$ is $\beta$-exact. By \Cref{lemma:whitney_b_exact_on_strata}, there exists an open neighbourhood $V_1$ of $A_1$ in $W_1$ in which $\beta$ is exact. By the definition of a skeleton, there exists $t_0 > 0$ such that $\Phi^{-t_0}_{Z_1}\left(W_1\right) \subset V_1$. It follows that ${\left(\Phi^{-t_0}_{Z_1}\right)}^*\beta$ is exact in $W_1$, and since $\Phi^{-t_0}_{Z_1}$ is homotopic to $\Phi^{0}_{Z_1}=\Id_{W_1}$, so is $\beta$. 
\end{proof}

\begin{definition}[{\cite[Definition~6.2]{embedding_complexity_liouville}}]
    Two Liouville domains $\left(W_1, \w_1, Z_1\right)$ and $\left(W_2, \w_2, Z_2\right)$ are \textbf{Liouville embedding equivalent} if there are Liouville embeddings of $W_1$ into $W_2$ and of $W_2$ into $W_1$. 
\end{definition}

\begin{definition}
    A Liouville embedding is \textbf{skeleton-preserving} if it sends $\Skel\left(W_1, \w_1, Z_1\right)$ onto $\Skel\left(W_2, \w_2, Z_2\right)$.
\end{definition}
\begin{definition}
    Two Liouville domains $\left(W_1, \w_1, Z_1\right)$ and $\left(W_2, \w_2, Z_2\right)$ of the same dimension are \textbf{skeleton equivalent} if there exists a skeleton-preserving Liouville embedding of $W_1$ into $W_2$.
\end{definition}

\begin{remark}
    Skeleton equivalence is an equivalence relation, and skeleton equivalence implies Liouville embedding equivalence.
    Indeed, let ${\phi:W_1 \to W_2}$ be a skeleton-preserving Liouville embedding. Then $\phi\left(W_1\right)$ is a neighbourhood of $\Skel\left(W_2, \w_2, Z_2\right)$, and thus there exists $t_0 > 0$ such that $\Phi_{Z_2}^{-t_0}\left(W_2\right) \subset \phi\left(\interior W_1\right)$. The map $\phi^{-1}\circ \Phi_{Z_2}^{-t_0}$ is a skeleton-preserving Liouville embedding of $W_2$ into $W_1$.
\end{remark}

\begin{proposition}\label{proposition:liouville_embedding_equivalent}
    Let $(M,\w)$ be a symplectic manifold and let $(A, \S)$ be an isotropic Whitney~(B) stratified subspace of it. Let $W_1$ and $W_2$ be neighbourhoods of $A$ with smooth boundaries, and let $Z_1$ and $Z_2$ be vector fields such that $(W_1, \w, Z_1)$ and $(W_2, \w, Z_2)$ are Liouville subdomains of $M$ with a shared skeleton $A$.
    Then the Liouville domains $(W_1, \w, Z_1)$ and $(W_2, \w, Z_2)$ are skeleton equivalent.
\end{proposition}
\begin{proof}
    Write $\beta \coloneq \i_{Z_1 - Z_2}\w$. Since local flows of Liouville vector fields preserve the skeleta, \Cref{thm:liouville_uniqueness} implies that there exists an open neighbourhood $V$ of $A$ in $W_1 \cap W_2$ in which $\i_{Z_1 - Z_2}\w$ is exact.
    By the definition of a skeleton, there exists $t_1 > 0$ such that $\Phi_{Z_1}^{-t_1}(W_1) \subset V$. The map $\Phi_{Z_1}^{-t_1}:W_1 \to W_2$ is the required skeleton-preserving Liouville embedding.
\end{proof}

\begin{theorem}\label{theorem:skeleton_preserving_embeding_equivalence}
    Let $\left(W_1, \w_1, Z_1\right)$ and $\left(W_2, \w_2, Z_2\right)$ be Liouville domains of the same dimension, and let $A_1 \coloneq \Skel\left(W_1, \w_1, Z_1\right)$ and $A_2 \coloneq \Skel\left(W_2, \w_2, Z_2\right)$. Assume that $A_i$ are conical Lagrangian stratified subspaces.
    Assume that there exists a stratified diffeomorphism (\cite[Definition~2.18]{karshon2025weinstein}) $g:A_1 \to A_2$ with $g^*{\w_2} = \w_1$ as Zariski forms (\cite[Definition~2.13]{karshon2025weinstein}) on $A_1$. Then $\left(W_1, \w_1, Z_1\right)$ and $\left(W_2, \w_2, Z_2\right)$ are skeleton equivalent.
\end{theorem}
\begin{proof}
    Applying \cite[Theorem~A]{karshon2025weinstein}, there exist a neighbourhood $U_1$ of $A_1$ in $W_1$, a neighbourhood $U_2$ of $A_2$ in $W_2$, and a symplectomorphism $\mathcal{G}:U_1 \to U_2$ sending $A_1$ onto $A_2$. Since conical Lagrangian stratified subspaces are isotropic and Whitney~(B) regular (\cite[Proposition~2.24]{karshon2025weinstein}), the result now follows as in the proof of \Cref{proposition:liouville_embedding_equivalent}.
\end{proof}

\begin{remark}\label{remark:no_liouville_isomorphism}
    We do not know whether skeleton equivalence implies \emph{Liouville isomorphism} in the sense of \cite[Section~2(a)]{biased_view_of_symplectic_cohomology}. 

    Let $\left(W_1, \w_1, Z_1\right)$ and $\left(W_2, \w_2, Z_2\right)$ be skeleton equivalent Liouville domains with skeleta $A_1$ and $A_2$  respectively. Normalizing the conformal factor using the completed Liouville flow and applying \cite[Lemma~3]{MR2182703}, there exist exact symplectic embeddings 
    \begin{equation*}
        \widehat{W_1} \to \widehat{W_2}, \qquad \widehat{W_2} \to \widehat{W_1}
    \end{equation*}
    relating $A_1$ and $A_2$, where $\widehat{W_1}$ and $\widehat{W_2}$ are the completions (\cite[Section~2(a)]{biased_view_of_symplectic_cohomology}) of $W_1$ and $W_2$ respectively. However, these maps might not be surjective.
    A sufficient condition for the domains to be Liouville isomorphic is the existence of a compactly supported $F \in C^\infty_c\left(\widehat{W_2}\right)$ such that, after identifying $W_1 \subset \widehat{W_2}$, we have $Z_2 + \eta_F = Z_1$ near $A_2$ and $\Skel\left(\widehat{W_2}, \w_2, Z_2 + \eta_F\right) = A_2$.
\end{remark}

\begin{proposition}\label{proposition:skel_equiv_same_exact_lag}
    Let $\left(W_1, \w_1, Z_1\right)$ and $\left(W_2, \w_2, Z_2\right)$ be Liouville domains of the same dimension. For $i=1,2$, denote by $\mathbb{L}_{\text{ex}}\left(W_i, \w_i, Z_i\right)$ the set of Hamiltonian isotopy classes of closed exact Lagrangian submanifolds of the interior of $W_i$.
    Then any skeleton-equivalence induces a bijection
    \begin{equation*}
        \mathbb{L}_{\text{ex}}\left(W_1, \w_1, Z_1\right) \simeq \mathbb{L}_{\text{ex}}\left(W_2, \w_2, Z_2\right).
    \end{equation*}
\end{proposition}
\begin{proof}
    Let $\phi:W_1 \to W_2$ be a skeleton-preserving Liouville embedding. Then for every closed exact Lagrangian submanifold $L_1$ of $W_1$, its image $\phi\left(L_1\right)$ is exact in $W_2$. If $L_1$ and $L_1'$ are Hamiltonian isotopic in $W_1$, then their images are Hamiltonian isotopic in $W_2$. Therefore the map $\phi_*:\mathbb{L}_{\text{ex}}\left(W_1, \w_1, Z_1\right) \to \mathbb{L}_{\text{ex}}\left(W_2, \w_2, Z_2\right)$ is well-defined.
    It remains to prove that it is surjective and injective. 
    
    Fix a $t_0 > 0$ such that $\Phi_{Z_2}^{-t_0}\left(W_2\right) \subset \phi\left(W_1\right)$. The existence of such $t_0$ follows from the fact that $\phi\left(W_1\right)$ is a neighbourhood of $\Skel\left(W_2, \w_2, Z_2\right)$.

    For surjectivity, we prove that for every closed exact Lagrangian submanifold $L_2$ in $W_2$, there exists a closed exact Lagrangian submanifold $L_2' \subset\phi\left(W_1\right)$ that is Hamiltonian isotopic to $L_2$ in $W_2$.
    Indeed, since $L_2$ is exact, the Lagrangian isotopy $[0, t_0] \times L_2 \to W_2$ defined by $(t, p) \mapsto \Phi_{Z_2}^{-t}(p)$ extends to a Hamiltonian isotopy of $W_2$ relating $L_2$ and $L_2'\coloneq \Phi_{Z_2}^{-t_0}\left(L_2\right)$. In particular, $L_2'$ is exact.

    For injectivity, set $\psi\coloneq \phi^{-1}\circ \Phi_{Z_2}^{-t_0}:W_2 \to W_1$. Then $\psi$ is a skeleton-preserving Liouville embedding, and by the previous arguments, $\psi_*:\mathbb{L}_{\text{ex}}\left(W_2, \w_2, Z_2\right) \to \mathbb{L}_{\text{ex}}\left(W_1, \w_1, Z_1\right)$ is surjective. One can check that
    \begin{equation*}
        \phi_* \circ \psi_*  ={\left(\Phi_{Z_2}^{-t_0}\right)}_* = \mathrm{id},
    \end{equation*}
    and thus $\phi_*$ is injective.
\end{proof}

\begin{remark}\label{remark:fukaya_category_quasi_equivalence}
    Let $(W_i, \w_i, Z_i)$ be Liouville domains, and denote by $\mathcal{F}_c\left(W_i\right)$ the Fukaya category consisting of Lagrangian branes supported on compact exact Lagrangian submanifolds of the interior of $W_i$, with $\Z / 2\Z$ grading. Then every skeleton equivalence induces an $A_\infty$ quasi-equivalence
    \begin{equation*}
        \mathcal{F}_c\left(W_1\right) \to \mathcal{F}_c\left(W_2\right).
    \end{equation*}
    Indeed, this functor is cohomologically full and faithful by \cite[Theorem~3.1]{PASCALEFF2020106850}, and essentially surjective by \Cref{proposition:skel_equiv_same_exact_lag}.
\end{remark} 
\bibliographystyle{plain}
\bibliography{main}

\end{document}